\documentclass[11pt]{amsart}
\usepackage[T1]{fontenc}
\usepackage{lmodern}
\usepackage{amsmath,amssymb,amsthm,mathtools}
\usepackage[margin=1.08in]{geometry}
\usepackage{longtable}
\usepackage{microtype}
\usepackage{xcolor}
\usepackage[colorlinks=true,linkcolor=blue!55!black,citecolor=blue!55!black,urlcolor=blue!55!black]{hyperref}
\hypersetup{pdftitle={The Seiberg--Witten simple type conjecture},pdfauthor={Siqi He, Zhenkun Li, Jian Wang}}
\numberwithin{equation}{section}
\newtheorem{theorem}{Theorem}[section]
\newtheorem{proposition}[theorem]{Proposition}
\newtheorem{lemma}[theorem]{Lemma}
\newtheorem{corollary}[theorem]{Corollary}
\newtheorem{conjecture}[theorem]{Conjecture}
\theoremstyle{definition}
\newtheorem{definition}[theorem]{Definition}
\theoremstyle{remark}
\newtheorem{remark}[theorem]{Remark}
\newcommand{\Z}{\mathbb Z}
\newcommand{\R}{\mathbb R}
\newcommand{\C}{\mathbb C}
\newcommand{\Q}{\mathbb Q}

\newcommand{\SW}{\operatorname{SW}}

\newcommand{\Tor}{\operatorname{Tor}}
\newcommand{\ind}{\operatorname{ind}}
\newcommand{\im}{\operatorname{im}}
\newcommand{\rank}{\operatorname{rank}}
\newcommand{\Hom}{\operatorname{Hom}}
\newcommand{\SU}{\operatorname{SU}}
\newcommand{\U}{\operatorname{U}}
\newcommand{\su}{\mathfrak{su}}
\newcommand{\s}{\mathfrak s}
\newcommand{\cG}{\mathcal G}
\newcommand{\cM}{\mathcal M}
\newcommand{\cA}{\mathcal A}
\newcommand{\cB}{\mathcal B}

\newcommand{\eps}{\varepsilon}

\newcommand{\id}{\operatorname{id}}
\newcommand{\tr}{\operatorname{tr}}

\usepackage{comment}
\title[The Seiberg--Witten simple type conjecture]{The Seiberg--Witten simple type conjecture}
\author{Siqi He}
\address{Academy of Mathematics and Systems Science\\Chinese Academy of Sciences\\
Beijing 100190, China}
\email{sqhe@amss.ac.cn}
\author{Zhenkun Li}
\address{Academy of Mathematics and Systems Science\\Chinese Academy of Sciences\\
Beijing 100190, China}
\email{zhenkun@amss.ac.cn}
\author{Jian Wang}
\address{Academy of Mathematics and Systems Science\\Chinese Academy of Sciences\\
Beijing 100190, China}
\email{jian.wang.4@amss.ac.cn}

\begin{document}
\begin{abstract}
On a closed oriented smooth four-manifold $X$ with $b^+(X)>1$, we
consider the $\SU(2)\times\U(1)$ Seiberg--Witten equations with two
spinors, whose moduli space carries an $S^1$ action. Through a family
of $\U(1)\times\U(1)$ Seiberg--Witten equations, we relate the fixed
locus of this action to the Seiberg--Witten invariants of $X$. As an
application, we prove the Seiberg--Witten simple type conjecture.
\end{abstract}

\maketitle

\section{Introduction}
Let $X$ be a closed, connected, oriented smooth four-manifold with $b^+(X)>1$, and fix a homology orientation of $H^1(X;\R)\oplus H^+(X;\R)$. For a spin$^c$ structure $\s$, the Seiberg--Witten invariant \cite{Witten} is a homomorphism
\[
 \SW_{X,\s}\colon\mathbb A(X)\longrightarrow\Z,\qquad
 \mathbb A(X):=\Z[U]\otimes\Lambda^*\bigl(H_1(X;\Z)/\Tor\bigr),
\]
where $U$ is the two-dimensional generator and $H_1(X;\Z)/\Tor$ has degree one. The virtual dimension of the Seiberg--Witten moduli space of $\s$ is
\begin{equation}\label{eq:dimension-standard}
 d(\s):=\frac{c_1(\s)^2-(2\chi(X)+3\sigma(X))}{4},
\end{equation}
and $\SW_{X,\s}$ vanishes on homogeneous elements of $\mathbb A(X)$ whose degree differs from $d(\s)$.

When $d(\s)$ is even and nonnegative, the integer-valued Seiberg--Witten invariant is
\[
 \SW_X(\s):=\SW_{X,\s}\bigl(U^{d(\s)/2}\bigr),
\]
and $\SW_X(\s)=0$ otherwise. The manifold $X$ has \emph{Seiberg--Witten simple type} if every spin$^c$ structure $\s$ with $\SW_X(\s)\ne0$ satisfies $d(\s)=0$. Since $c_1(\s)$ is characteristic, a theorem of Wu \cite{Wu} shows that $d(\s)=0$ if and only if $c_1(\s)$ is the first Chern class of an almost complex structure on $X$. All known four-manifolds with $b^+(X)>1$ have Seiberg--Witten simple type; see \cite[Section~1.6]{KM}.

\begin{conjecture}[Simple type conjecture, K3 list {\cite[Problem 4.62(b)]{BKR}}]\label{conj:simple}
Every closed, connected, oriented smooth four-manifold $X$ with $b^+(X)>1$ has Seiberg--Witten simple type.
\end{conjecture}

The conjecture was first posed for $b_1(X)=0$, in connection with Witten's conjecture \cite{Witten,FL15} on the relation between the Donaldson and Seiberg--Witten invariants. It was later stated for arbitrary $b_1(X)$; see \cite[Conjecture 1.6.2]{KM} and \cite[Remark 2.4]{KNY}. See also \cite{MW}. Taubes \cite{Taubes96} proved Conjecture~\ref{conj:simple} for symplectic four-manifolds, and Morgan, Mrowka and Szab\'o \cite[Corollary 1.6]{MMS} proved it when $X$ contains an embedded torus of square zero representing a non-torsion class. For such $X$, the adjunction inequality \cite[Theorem 1.4]{OS} also gives $\SW_{X,\s}(Ua)=0$ for every $a\in\mathbb A(X)$. Since $d(\s)\equiv1-b_1(X)+b^+(X)\pmod2$, the integer $d(\s)$ is odd when $b^+(X)-b_1(X)$ is even, and Conjecture~\ref{conj:simple} is straightforward in this case.

Conjecture~\ref{conj:simple} concerns only the values of $\SW_{X,\s}$ on powers of $U$. We prove the following stronger theorem, which also concerns the products of $U$ with one-cycles when $b_1(X)>0$.

\begin{theorem}\label{thm:main}
Let $X$ be a closed, connected, oriented smooth four-manifold with $b^+(X)>1$. For every spin$^c$ structure $\s$ and every $a\in\mathbb A(X)$,
\begin{equation}\label{eq:main}
 \SW_{X,\s}(Ua)=0.
\end{equation}
\end{theorem}

\begin{corollary}\label{cor:simple}
Every closed, connected, oriented smooth four-manifold $X$ with $b^+(X)>1$ has Seiberg--Witten simple type. That is, the simple type conjecture is true.
\end{corollary}
\begin{proof}
Let $\s$ be a spin$^c$ structure with $\SW_X(\s)\ne0$. Then $d(\s)=2n$ with $n\ge0$, and $\SW_X(\s)=\SW_{X,\s}(U^n)$. By Theorem~\ref{thm:main}, we have $n=0$.
\end{proof}

\begin{remark}
The factor $U$ in \eqref{eq:main} cannot be removed. Let $Y:=K3\#(S^1\times S^3),$ let $\gamma$ be a generator of $H_1(Y;\Z)\cong\Z$, and let $\s$ be the spin$^c$ structure on $Y$ with $c_1(\s)=0$. Since $\chi(Y)=22$ and $\sigma(Y)=-16$, \eqref{eq:dimension-standard} gives $d(\s)=1$. The manifold $Y$ is obtained from $K3$ by surgery on an embedded two-sphere that bounds a ball, and the spin$^c$ structure on $K3$ with $c_1=0$ has Seiberg--Witten invariant $\pm1$. Hence, by \cite{OS}, we have $\SW_{Y,\s}(\gamma)=\pm1.$
\end{remark}

For invariants with finite coefficients, Kato, Nakamura and Yasui \cite[Theorem 1.2]{KNY} proved the mod-two version of Conjecture~\ref{conj:simple} under conditions on $b_1(X)$, $b^+(X)$ and the cup product on $H^1(X;\Z)$. For spin structures, Baraglia \cite[Corollary 1.5]{Baraglia} proved, without such conditions, that the mod-two invariants vanish on positive powers of $U$, including the families invariant over the Picard torus. Kato, Kishimoto, Nakamura and Yasui \cite{KKNY} bounded the virtual dimension of spin$^c$ structures with nonzero mod $p^r$ invariants. In contrast, Theorem~\ref{thm:main} concerns integer-valued invariants and holds for every spin$^c$ structure and every value of $b_1(X)$.

Generalized Seiberg--Witten equations have been studied extensively. We refer to Walpuski's lecture notes \cite{Walpuski} for an introduction. Moduli spaces of $\mathrm{PU}(2)$ monopoles were studied by Pidstrigach and Tyurin \cite{PT} and by Feehan and Leness \cite{FL98,FL}. Seiberg--Witten equations with multiple spinors and their compactness were studied by Haydys and Walpuski \cite{HW} and Taubes \cite{Taubes16}, and their deformation theory by Doan and Walpuski \cite{DW}.
OpenAI used generalized Seiberg--Witten equations to study exotic smooth structures on $S^4$. The effective gauge group is a finite central quotient of $\SU(2)^4$ in the paper \cite{OpenAI} and of $\SU(2)^3\times\U(1)$ in the Lean proof \cite{OpenAILean}.
In this paper, we use the $\SU(2)\times\U(1)$ Seiberg--Witten equations with two spinors, together with an $S^1$ action that rotates one spinor, whose fixed points are governed by $\U(1)\times\U(1)$ Seiberg--Witten equations.

\textbf{Idea of the proof.} The proof is by contradiction. Suppose that $\SW_{X,\s}(U^n)\ne0$ for some spin$^c$ structure $\s$ and some $n>0$, and choose $n$ maximal. We compare two cobordisms: one given by a family of $\U(1)\times\U(1)$ Seiberg--Witten equations, and one given by the $\SU(2)\times\U(1)$ Seiberg--Witten equations with two spinors. First, we assume that $b_1(X)=0$ and that $H^2(X;\Z)$ has no torsion, and we ignore perturbations and transversality.

\emph{The abelian cobordism (Sections~\ref{sec:deformation} and~\ref{sec:finite}).} From a family of $\U(1)\times\U(1)$ Seiberg--Witten equations parametrized by $\lambda\in[0,1]$, we construct finite sets $M^{\mathrm{ab}}_\lambda$ with the following properties.
\begin{enumerate}
\item $M^{\mathrm{ab}}_0$ can be understood as the fixed locus of the $S^1$ action on the moduli space of the $\SU(2)\times\U(1)$ Seiberg--Witten equations with two spinors.
\item $M^{\mathrm{ab}}_1\subset\cM_\s\times\cM_{\bar\s}$, where $\cM_\s$ and $\cM_{\bar\s}$ are the Seiberg--Witten moduli spaces of the spin$^c$ structure $\s$ and of its conjugate $\bar\s$. By Lemma~\ref{lem:cap},
\[
 \#M^{\mathrm{ab}}_1=\pm\binom{2n}{n}\SW_{X,\s}(U^n)^2\ne0.
\]
\item The parametrized space $M^{\mathrm{ab}}_{[0,1]}:=\{(\lambda,x):\lambda\in[0,1],\ x\in M^{\mathrm{ab}}_\lambda\}$ is a compact one-dimensional cobordism from $M^{\mathrm{ab}}_0$ to $M^{\mathrm{ab}}_1$.
\end{enumerate}
Hence $\#M^{\mathrm{ab}}_0\ne0$.

\emph{Two-dimensional moduli space $\cM_0$ with $S^1$ action (Sections~\ref{sec:equations}, \ref{sec:perturb} and~\ref{sec:assembly}).} The $\SU(2)\times\U(1)$ Seiberg--Witten equations with two spinors carry an $S^1$ action rotating the second spinor. Their moduli space, defined using reduction, $\cM_0$ is a closed oriented surface with a semifree $S^1$ action. The fixed locus of the $S^1$ action is exactly $M^{\mathrm{ab}}_0$, which implies $\#M^{\mathrm{ab}}_0=0$ and leads to a contradiction.

When $b_1(X)>0$, a surgery formula reduces the problem to the case $b_1(X)=0$. The main difficulty comes from the torsion of $H^2(X;\Z)$. Spin$^c$ structures that differ by a torsion class have the same real first Chern class. Hence their contributions to the fixed-point count cannot be separated, and they may cancel. The main technical complications of the paper come from dealing with this.

\textbf{AI disclosure.} We developed the argument presented here with substantial assistance from OpenAI’s GPT-6 Astra. We also used AI extensively in reviewing the literature and in preparing and proofreading the manuscript. We have worked through the details and take full responsibility for the contents of the paper.

\section{Seiberg--Witten invariants and reduction by surgery}\label{sec:ordinary}
In this section, we introduce backgrounds on the Seiberg-Witten invariants and a classical surgery formula.

\subsection{The Seiberg--Witten equations and moduli spaces}
Let $g$ be a Riemannian metric on $X$, and fix a spin$^c$ structure
$\s_0$ with spinor bundles $S^\pm$. Set $K:=c_1(\s_0)$. Every spin$^c$
structure on $X$ is isomorphic to
\[
 \s_z:=\s_0\otimes L_z,\qquad W_z^\pm:=S^\pm\otimes L_z,
\]
for a unique $z\in H^2(X;\Z)$, where $L_z$ is a Hermitian line bundle
with $c_1(L_z)=z$. Since $\det(\s_z)=\det(\s_0)\otimes L_z^{\otimes2}$,
we have $c_1(\s_z)=K+2z$, and charge conjugation sends $\s_z$ to
$\s_{-K-z}$.
Products of classes in $H^2(X;\Z)$, such as $K^2$ and $Kz$, are
evaluated on $[X]$.

Fix a unitary connection $a_0$ on $\det(\s_0)$, and let $\nabla_0$ be
the spin$^c$ connection on $S^\pm$ determined by $a_0$ and the
Levi-Civita connection. Every spin$^c$ connection on $\s_z$ has the form
$\nabla_0\otimes\nabla$ for a unique unitary connection $\nabla$ on
$L_z$, and the induced connection $a_0\otimes\nabla^{\otimes2}$ on
$\det(\s_z)$ has curvature $F_{a_0}+2F_\nabla$. Let
\[
 D_\nabla\colon\Gamma(W_z^+)\longrightarrow\Gamma(W_z^-)
\]
be the Dirac operator of $\nabla_0\otimes\nabla$. Clifford
multiplication $\rho$ identifies $\Lambda^+$ with $\su(S^+)$, and hence
$i\Lambda^+$ with the bundle $\operatorname{Herm}_0(S^+)$ of trace-free
Hermitian endomorphisms. For $\Phi\in\Gamma(W_z^+)$, the quadratic map is
\[
 q(\Phi):=\rho^{-1}\bigl((\Phi\Phi^*)_0\bigr)\in\Omega^+(X;i\R),\qquad
 (\Phi\Phi^*)_0=\Phi\Phi^*-\tfrac12|\Phi|^2\id_{W_z^+}.
\]
For $\eta\in\Omega^+(X;\R)$, the Seiberg--Witten
equations are
\begin{equation}\label{eq:sw}
 D_\nabla\Phi=0,\qquad
 F_\nabla^+=q(\Phi)+\tfrac12\bigl(i\eta-F_{a_0}^+\bigr).
\end{equation}
This is the normalization of \cite{KM}.

The complex index of $D_\nabla$ does not depend on $\nabla$, and we
denote it by $\ind_\C D_z$. By the index theorem and
\eqref{eq:dimension-standard}, we have
\begin{equation}\label{eq:ordinary-index}
 \ind_\C D_z=r+\frac{z^2+Kz}{2},\qquad
 d_z:=d(\s_z)=2\ind_\C D_z-h=2r-h+z^2+Kz,
\end{equation}
where $r:=(K^2-\sigma(X))/8$ and $h:=1-b_1(X)+b^+(X)$.

We use $W^{1,p}$ configurations and $W^{2,p}$ gauge transformations,
$p>4$. The gauge group $\cG:=W^{2,p}(X,S^1)$ acts by
\[
 u\cdot(\nabla,\Phi):=(\nabla-u^{-1}du,\ u\Phi).
\]
The moduli space is
\[
 \cM_z=\cM_z(g,\eta)
 :=\bigl\{(\nabla,\Phi):\eqref{eq:sw}\text{ holds}\bigr\}
 \big/\cG.
\]

A solution is \emph{reducible} if $\Phi\equiv0$. For fixed $g$, the
harmonic part of $F_\nabla^+$ depends only on $z$. Hence
reducible solutions exist only for $\eta$ in an affine subspace of
codimension $b^+(X)$. For generic $(g,\eta)$, the moduli space $\cM_z$
contains no reducible solution and is a compact smooth manifold of
dimension $d_z$, oriented by the homology orientation
\cite{Witten,Morgan}, \cite[Theorems 1.3.2, 1.4.4 and 1.5.2]{KM}. In
particular, $\cM_z$ is empty if $d_z<0$.

\subsection{Cohomology classes and Seiberg--Witten invariants}\label{sec:sw-classes}
Choose a base point $x_0\in X$, and let
\[
 \cG_0:=\{u\in\cG:u(x_0)=1\}.
\]
The based moduli space $\widetilde\cM_z$ is the space of solutions of
\eqref{eq:sw} modulo $\cG_0$. Since $\cM_z$ contains no
reducible solution, the group
$\cG/\cG_0\cong S^1$ of constant gauge
transformations acts freely on $\widetilde\cM_z$, and
$\widetilde\cM_z\to\cM_z$ is a principal $S^1$-bundle. Let
$j_z^B\colon\cM_z\to BS^1$ be its classifying map.

Let $J:=H^1(X;\R)/H^1(X;\Z)$ be the Picard torus, and fix a reference
connection $\nabla_z^{\mathrm{ref}}$ on $L_z$. Since the harmonic part
of $u^{-1}du$ lies in $2\pi i\,H^1(X;\Z)$ for every
$u\in\cG$, the harmonic part of
$\frac{1}{2\pi i}(\nabla-\nabla_z^{\mathrm{ref}})$ defines a map
$j_z^J\colon\cM_z\to J$. Set
\[
 j_z:=(j_z^J,j_z^B)\colon\cM_z\longrightarrow J\times BS^1.
\]

Let $U\in H^2(BS^1;\Z)$ be the first Chern class of the line bundle
$ES^1\times_{S^1}\C$, where $S^1$ acts on $\C$ with weight one. Since
$j_z^B$ classifies $\widetilde\cM_z\to\cM_z$, we have
\[
 (j_z^B)^*U=c_1\bigl(\widetilde\cM_z\times_{S^1}\C\bigr).
\]
The group $H_1(J;\Z)$ is $H^1(X;\Z)$, so
$H^1(J;\Z)=\Hom(H^1(X;\Z),\Z)$. For $\gamma\in H_1(X;\Z)/\Tor$, let
$\alpha_\gamma\in H^1(J;\Z)$ be given by
\[
 \alpha_\gamma(a):=\langle a,\gamma\rangle,\qquad a\in H^1(X;\Z).
\]
We use the same symbols for the pullbacks of $U$ and $\alpha_\gamma$ to
$J\times BS^1$. For $k\ge0$ and
$\gamma_1,\dots,\gamma_\ell\in H_1(X;\Z)/\Tor$, the Seiberg--Witten
invariant is
\[
 \SW_{X,\s_z}(U^k\gamma_1\cdots\gamma_\ell)
 :=\bigl\langle j_z^*(U^k\alpha_{\gamma_1}\cdots\alpha_{\gamma_\ell}),
 [\cM_z]\bigr\rangle,
\]
extended linearly to $\mathbb A(X)$. Since $\dim\cM_z=d_z$, it vanishes
unless $2k+\ell=d_z$. Since $b^+(X)\ge2$, the invariant does not
depend on $(g,\eta)$, $\nabla_z^{\mathrm{ref}}$ and $x_0$
\cite{Witten,Morgan,KM}.

We encode the invariants of $\s_z$ in the class
\[
 m_z:=(j_z)_*[\cM_z]\in H_{d_z}(J\times BS^1;\Q).
\]
By definition,
\begin{equation}\label{eq:pairing}
 \left\langle U^k\alpha_{\gamma_1}\cdots\alpha_{\gamma_\ell},m_z\right\rangle
 =\SW_{X,\s_z}(U^k\gamma_1\cdots\gamma_\ell).
\end{equation}
Fix an integral basis $e_1,\dots,e_{b_1}$ of $H_1(X;\Z)/\Tor$. Then
$H^*(J\times BS^1;\Q)=\Q[U]\otimes\Lambda^*H^1(J;\Q)$ has the basis
\begin{equation}\label{eq:basis}
 U^k\alpha_I,\qquad k\ge0,\quad I\subset\{1,\dots,b_1\},
\end{equation}
where $\alpha_I:=\prod_{i\in I}\alpha_{e_i}$, with the factors in
increasing order of $i$. We write $e_I:=\prod_{i\in I}e_i\in\mathbb A(X)$
in the same order.
Hence, by \eqref{eq:pairing}, $m_z$ is determined by the invariants of
$\s_z$, and it does not depend on the choices above.

By \cite[Proposition~1.5.5]{KM}, for a perturbation that is generic for
all spin$^c$ structures simultaneously, $\cM_z$ is empty for all but
finitely many $z$. Therefore
\begin{equation}\label{eq:finite}
 m_z=0\quad\text{for all but finitely many }z\in H^2(X;\Z).
\end{equation}

\subsection{Surgery and reduction}
Let $\gamma\subset X$ be an embedded oriented loop whose class is
primitive in $H_1(X;\Z)/\Tor$. Fix a neighborhood $S^1\times D^3$ of
$\gamma$, and set
\[
 X^\circ:=X\setminus\operatorname{int}(S^1\times D^3),\qquad
 X_\gamma:=X^\circ\cup_{S^1\times S^2}(D^2\times S^2).
\]
Thus $X_\gamma$ is obtained from $X$ by surgery along $\gamma$.
Conversely, $X$ is obtained from $X_\gamma$ by surgery on the
two-sphere $S_\gamma:=\{0\}\times S^2$, and $\gamma$ is the core of the
added $S^1\times D^3$.

Since $[\gamma]$ is primitive, there is $\varphi\in H^1(X;\Z)$ with
$\varphi([\gamma])=1$. A closed oriented hypersurface $Y\subset X$
dual to $\varphi$ meets $\gamma$ transversely in one point. Then
$Y\cap X^\circ$ is bounded by a sphere $\{u\}\times S^2$, $u\in S^1$,
which is isotopic to $S_\gamma$ in $X_\gamma$. Hence $S_\gamma$ is
null-homologous in $X_\gamma$. By the Mayer--Vietoris sequence, we have
\begin{equation}\label{eq:betti}
 b_1(X_\gamma)=b_1(X)-1,\qquad b^+(X_\gamma)=b^+(X).
\end{equation}

Let $\s$ be a spin$^c$ structure on $X$. Since the restriction
$H^2(D^2\times S^2;\Z)\to H^2(S^1\times S^2;\Z)$ is an isomorphism,
the restriction $\s|_{X^\circ}$ extends over $D^2\times S^2$. Since $S_\gamma$ is
null-homologous, the restriction
$H^2(X_\gamma;\Z)\to H^2(X^\circ;\Z)$ is injective, so this extension
is unique. We obtain a spin$^c$ structure $\s_\gamma$ on $X_\gamma$
with $\s_\gamma|_{X^\circ}=\s|_{X^\circ}$.

We take the base points of $X$ and $X_\gamma$ in $X^\circ$. Elements of
$\mathbb A(X)$ and $\mathbb A(X_\gamma)$ represented by cycles in
$X^\circ$ are denoted by the same symbols. Since $S_\gamma$ is
null-homologous and $b^+(X_\gamma)>1$, the surgery formula \cite[Proposition~2.2]{OS} gives,
for $a\in\mathbb A(X)$ represented in $X^\circ$,
\begin{equation}\label{eq:surgery}
 \SW_{X,\s}([\gamma]a)=\pm\SW_{X_\gamma,\s_\gamma}(a),
\end{equation}
where the sign depends only on the homology orientations.

\begin{proposition}\label{prop:pure}
Let $X$ be a closed, connected, oriented smooth four-manifold with
$b^+(X)>1$. Suppose that
\[
 \SW_{X,\s}(U^k\gamma_1\cdots\gamma_\ell)=0
\]
for every spin$^c$ structure $\s$, all $k,\ell>0$, and all
$\gamma_i\in H_1(X;\Z)/\Tor$. Then
\[
 \SW_{X,\s}(U^n)=0
\]
for every spin$^c$ structure $\s$ and every $n>0$.
\end{proposition}

\begin{proof}[Proof of Theorem~\ref{thm:main}, assuming Proposition~\ref{prop:pure}]
We induct on $b_1(X)$. By linearity, \eqref{eq:main} is equivalent to
\[
 \SW_{X,\s}(U^k\gamma_1\cdots\gamma_\ell)=0
\]
for every spin$^c$ structure $\s$, all $k>0$ and $\ell\ge0$, and all
$\gamma_1,\dots,\gamma_\ell\in\{e_1,\dots,e_{b_1}\}$.

If $b_1(X)=0$, then $H_1(X;\Z)/\Tor=0$, so the hypothesis of
Proposition~\ref{prop:pure} holds trivially, and
Proposition~\ref{prop:pure} gives $\SW_{X,\s}(U^k)=0$.

Let $b_1(X)>0$, and assume that Theorem~\ref{thm:main} holds for all
manifolds with smaller first Betti number. Let $k,\ell>0$. Since
$\gamma_1$ is a basis element, its class is primitive. Represent
$\gamma_1$ by an embedded loop, also denoted $\gamma_1$, and represent
$\gamma_2,\dots,\gamma_\ell$ by loops in $X^\circ$. By \eqref{eq:betti}
and \eqref{eq:surgery}, applied to $\gamma_1$, we have
$b_1(X_{\gamma_1})=b_1(X)-1$, $b^+(X_{\gamma_1})=b^+(X)>1$ and
\[
 \SW_{X,\s}(U^k\gamma_1\cdots\gamma_\ell)
 =\pm\SW_{X_{\gamma_1},\s_{\gamma_1}}(U^k\gamma_2\cdots\gamma_\ell).
\]
Since $k>0$, the right side vanishes by the induction hypothesis. Hence
$X$ satisfies the hypothesis of Proposition~\ref{prop:pure}, and
Proposition~\ref{prop:pure} gives $\SW_{X,\s}(U^k)=0$ for every $\s$ and
every $k>0$.
\end{proof}

\subsection{Cap products and the choice of $z$}\label{sec:choice}
Let $U$ and $V$ denote the classes $U$ on the two factors of
$(J\times BS^1)\times(J\times BS^1)$.

\begin{lemma}\label{lem:cap}
Suppose that
\[
 \SW_{X,\s}(U^k\gamma_1\cdots\gamma_\ell)=0
\]
for every spin$^c$ structure $\s$, all $k,\ell>0$, and all
$\gamma_i\in H_1(X;\Z)/\Tor$. Let $n>0$ be an integer such that
\[
 \SW_{X,\s}(U^k)=0\qquad\text{for every spin$^c$ structure $\s$ and every
 }k>n.
\]
Then the following hold.
\begin{enumerate}
\item For every $y\in H^2(X;\Z)$, we have
\[
 U^j\cap m_y=0\quad(j>n),\qquad
 U^n\cap m_y=
 \begin{cases}
 \SW_{X,\s_y}(U^n)[\mathrm{pt}],&d_y=2n,\\
 0,&d_y\ne2n.
 \end{cases}
\]
\item For all $y_1,y_2\in H^2(X;\Z)$, we have
\begin{equation}\label{eq:middle-cap}
 (U-V)^{2n}\cap(m_{y_1}\times m_{y_2})
 =(-1)^n\binom{2n}{n}
 (U^n\cap m_{y_1})\times(V^n\cap m_{y_2}).
\end{equation}
\end{enumerate}
\end{lemma}
\begin{proof}
Since the classes $U^k\alpha_I$ in \eqref{eq:basis} form a basis of
$H^*(J\times BS^1;\Q)$, a class $h\in H_*(J\times BS^1;\Q)$ vanishes if
and only if $\langle U^k\alpha_I,h\rangle=0$ for all $k\ge0$ and
$I\subset\{1,\dots,b_1\}$. Since
$\langle U^k\alpha_I,U^j\cap m_y\rangle=\langle U^{k+j}\alpha_I,m_y\rangle$,
\eqref{eq:pairing} gives
\begin{equation}\label{eq:cap-pairing}
 \bigl\langle U^k\alpha_I,\,U^j\cap m_y\bigr\rangle
 =\SW_{X,\s_y}\bigl(U^{k+j}e_I\bigr).
\end{equation}

Let $j\ge n$. If $I\ne\emptyset$, the right side of
\eqref{eq:cap-pairing} vanishes by the first assumption, since
$k+j\ge n>0$. If $I=\emptyset$, the right side is
$\SW_{X,\s_y}(U^{k+j})$, which vanishes when $k+j>n$ by the second
assumption.

For $j>n$, every pairing in \eqref{eq:cap-pairing} therefore vanishes,
and $U^j\cap m_y=0$. For $j=n$, the only pairing that can be nonzero is
the one with $k=0$ and $I=\emptyset$, that is, the pairing with $1$.
Since $U^n\cap m_y\in H_{d_y-2n}(J\times BS^1;\Q)$ and $1$ has degree
zero, this pairing vanishes unless $d_y=2n$. Hence $U^n\cap m_y=0$ for
$d_y\ne2n$. For $d_y=2n$, the class $U^n\cap m_y$ lies in
$H_0=\Q[\mathrm{pt}]$, and its coefficient is
$\langle U^n,m_y\rangle=\SW_{X,\s_y}(U^n)$.

Since $U$ and $V$ have even degree, we have
$(U^iV^{2n-i})\cap(m_{y_1}\times m_{y_2})
=(U^i\cap m_{y_1})\times(V^{2n-i}\cap m_{y_2})$. Expanding
$(U-V)^{2n}$, we obtain
\[
 (U-V)^{2n}\cap(m_{y_1}\times m_{y_2})
 =\sum_{i=0}^{2n}(-1)^{2n-i}\binom{2n}{i}
 (U^i\cap m_{y_1})\times(V^{2n-i}\cap m_{y_2}).
\]
By (i), $U^i\cap m_{y_1}=0$ for $i>n$ and
$V^{2n-i}\cap m_{y_2}=0$ for $i<n$. Only the term $i=n$ remains, which
gives \eqref{eq:middle-cap}.
\end{proof}

From now on, assume the hypothesis of Proposition~\ref{prop:pure}, and
suppose
that $\SW_{X,\s}(U^k)\ne0$ for some spin$^c$ structure $\s$ and some
$k>0$. By \eqref{eq:finite}, there is a largest $n>0$ such that
$\SW_{X,\s_y}(U^n)\ne0$ for some $y\in H^2(X;\Z)$. Then
\[
 \SW_{X,\s}(U^k)=0\qquad\text{for every spin$^c$ structure $\s$ and every
 }k>n.
\]

Write $T:=\Tor H^2(X;\Z)$, and let $\bar y$ denote the image of
$y\in H^2(X;\Z)$ in $H^2(X;\Z)/T\subset H^2(X;\R)$. Set
\[
 \mathcal S:=\{\bar y: m_y\ne0\},\qquad
 \mathcal S_n:=\{\bar y:\SW_{X,\s_y}(U^n)\ne0\}.
\]
By \eqref{eq:finite}, both sets are finite. By the choice of $n$,
the set $\mathcal S_n$ is nonempty.

Since $\mathcal S_n$ is finite, there is a linear functional
$\theta\colon H^2(X;\R)\to\R$ that takes distinct values on the points
of $\mathcal S_n$. Let $\bar z\in\mathcal S_n$ be the point where
$\theta|_{\mathcal S_n}$ attains its maximum. Then
\begin{equation}\label{eq:exposure}
 \theta(\bar y)<\theta(\bar z)
 \quad\text{for every }\bar y\in\mathcal S_n\setminus\{\bar z\}.
\end{equation}
Let $\bar\upsilon\in H^2(X;\Z)/T$. If $\bar z+\bar\upsilon$ and
$\bar z-\bar\upsilon$ both lie in $\mathcal S_n$, then \eqref{eq:exposure} gives
$\theta(\bar z\pm\bar\upsilon)\le\theta(\bar z)$. Since the two values
sum to $2\theta(\bar z)$, both are equalities, and \eqref{eq:exposure}
gives
\begin{equation}\label{eq:extreme}
 \bar z\pm\bar\upsilon\in\mathcal S_n\quad\Longrightarrow\quad
 \bar\upsilon=0.
\end{equation}

Since $\bar z\in\mathcal S_n$, we can choose $z\in H^2(X;\Z)$ with image
$\bar z$ and $\SW_{X,\s_z}(U^n)\ne0$. Since $\SW_{X,\s_z}$ vanishes
outside degree $d_z$, we have $d_z=2n$.

For $t\in T$, set
\[
 \nu(t):=\SW_{X,\s_{z+t}}(U^n).
\]
Then $\nu(0)\ne0$.

\begin{lemma}\label{lem:torsion}
There is $c\in T$ such that
\begin{equation}\label{eq:convolution}
 (\nu*\nu)(c)=\sum_{t\in T}\nu(t)\nu(c-t)\ne0.
\end{equation}
\end{lemma}
\begin{proof}
For a character $\chi\colon T\to\C^\times$, set
$\widehat\nu(\chi):=\sum_{t\in T}\nu(t)\chi(t)$. Since $\chi$ is a
homomorphism, we have
\[
 \sum_{c\in T}(\nu*\nu)(c)\,\chi(c)=\widehat\nu(\chi)^2.
\]
By the orthogonality of characters,
\[
 \nu(0)=\frac1{|T|}\sum_\chi\widehat\nu(\chi),
\]
where the sum is over all characters of $T$. Since $\nu(0)\ne0$, there
is $\chi$ with $\widehat\nu(\chi)\ne0$. For this $\chi$, the left side
of the first identity is nonzero, so $(\nu*\nu)(c)\ne0$ for some
$c\in T$.
\end{proof}

We fix such a class $c$.

\section{The two-spinor equations and their fixed points}\label{sec:equations}
We introduce the \emph{$\SU(2)\times\U(1)$ Seiberg--Witten equations}
with two spinors,
together with an $S^1$ action that rotates the second spinor. The fixed
points of this action satisfy $\U(1)\times\U(1)$ Seiberg--Witten
equations (Section~\ref{sec:abelian-eq}).

\subsection{The equations and basic estimates}\label{sec:eq-basic}
Let $E$ be a Hermitian rank-two vector bundle with trivialized
determinant, let $L$ and $B$ be Hermitian line bundles, let $b$ be a
unitary connection on $B$, let $\eps>0$, and let
$\eta\in\mathcal H^+_g(X;\R)$, where $\mathcal H^+_g(X;\R)\subset\Omega^+(X;\R)$
is the space of harmonic forms. Specific choices of $E$, $L$, $B$ and $\eta$
are made in Section~\ref{sec:cutdown}. Recall the spin$^c$ connection
$\nabla_0$ on $S^\pm$ from Section~\ref{sec:ordinary}.

The configuration space is
\[
 \mathcal C:=\bigl\{(A,a,\phi,\psi):
 A\in\cA_{\SU(2)}(E),\ a\in\cA(L),\
 \phi\in\Gamma(S^+\otimes E\otimes L),\
 \psi\in\Gamma(S^+\otimes E\otimes B)\bigr\}.
\]
The gauge group
$\cG:=\Gamma(\SU(E))\times C^\infty(X,S^1)$ acts on $\mathcal C$ by
\[
 (g,u)\cdot(A,a,\phi,\psi):=
 \bigl(g\cdot A,\ a-u^{-1}du,\ (g\otimes u)\phi,\ g\psi\bigr),
 \qquad \nabla_{g\cdot A}:=g\circ\nabla_A\circ g^{-1}.
\]
Set $\cB:=\mathcal C/\cG$.

We use the real inner products induced by the Riemannian and
Hermitian metrics, with $\langle u,v\rangle=-\tr(uv)$ on $\su(E)$.
For $N=L,B$ and $\xi\in S^+\otimes E\otimes N$, define
\[
 \mu_0(\xi)\in\Lambda^+\otimes\su(E),
 \qquad
 \mu_1(\xi)\in i\Lambda^+
\]
by
\[
 \begin{aligned}
 \langle\omega,\mu_0(\xi)\rangle
 &=\langle\rho(\omega)\xi,\xi\rangle,
 &&\omega\in\Lambda^+\otimes\su(E),\\
 \langle\nu,\mu_1(\xi)\rangle
 &=\langle\rho(\nu)\xi,\xi\rangle,
 &&\nu\in i\Lambda^+.
 \end{aligned}
\]
The equations are
\begin{equation}\label{eq:doublet}
 \begin{aligned}
 D_{A,a}\phi&=0,&D_{A,b}\psi&=0,\\
 F_A^+&=\eps\bigl(\mu_0(\phi)+\mu_0(\psi)\bigr),&
 F_a^+&=\mu_1(\phi)+i\eta,
 \end{aligned}
\end{equation}
where $D_{A,a}$ and $D_{A,b}$ are the Dirac operators of
$\nabla_0\otimes A\otimes a$ and $\nabla_0\otimes A\otimes b$. For
$\mathfrak c=(A,a,\phi,\psi)\in\mathcal C$, we write
\[
 \mathfrak F(\mathfrak c)
 =(\mathfrak F_\phi,\mathfrak F_\psi,\mathfrak F_A,\mathfrak F_a)(\mathfrak c)
 :=\Bigl(D_{A,a}\phi,\ D_{A,b}\psi,\
 F_A^+-\eps\bigl(\mu_0(\phi)+\mu_0(\psi)\bigr),\
 F_a^+-\mu_1(\phi)-i\eta\Bigr),
\]
which lies in 
\[
 \Gamma(S^-\otimes E\otimes L)\oplus\Gamma(S^-\otimes E\otimes B)
 \oplus\Omega^+(X;\su(E))\oplus\Omega^+(X;i\R).
\]
We call $\mathfrak F$ the \emph{$\SU(2)\times\U(1)$ Seiberg--Witten map}.
T
he map $\mathfrak F$ is equivariant under $\cG$:
\[
 \mathfrak F\bigl((g,u)\cdot\mathfrak c\bigr)
 =\bigl((g\otimes u)\mathfrak F_\phi,\ g\mathfrak F_\psi,\
 g\mathfrak F_Ag^{-1},\ \mathfrak F_a\bigr)(\mathfrak c).
\]
The moduli space is $\cM:=\mathfrak F^{-1}(0)/\cG$.

As in Section~\ref{sec:ordinary}, we fix $p>4$ and complete the
configurations in $W^{1,p}$. Then $\mathfrak F$ is a smooth equivariant maps between these spaces.

Given $\mathfrak c=(A,a,\phi,\psi)\in\mathcal C$, we have the tangent space
$T_{\mathfrak c}\mathcal C:=\Omega^1(X;\su(E))\oplus\Omega^1(X;i\R)\oplus\Gamma(S^+\otimes E\otimes L)\oplus\Gamma(S^+\otimes E\otimes B)$. The infinitesimal action of
$\cG$ at $\mathfrak c$ is given by
\[
 \mathcal D_{0,\mathfrak c}(\dot g,\dot u)
 :=\bigl(-d_A\dot g,\ -d\dot u,\ (\dot g+\dot u)\phi,\ \dot g\psi\bigr),
 \qquad \dot g\in W^{2,p}(X;\su(E)),\quad \dot u\in W^{2,p}(X;i\R).
\]

The terms involving $F_A^+$ and $F_a^+$ in the paired Weitzenb\"ock formulas could be computed as
\[
 \begin{aligned}
 &\langle\rho(F_A^+)\phi,\phi\rangle
 +\langle\rho(F_A^+)\psi,\psi\rangle
 +\langle\rho(F_a^+)\phi,\phi\rangle\\
 &\qquad
 =\langle F_A^+,\mu_0(\phi)+\mu_0(\psi)\rangle
  +\langle F_a^+,\mu_1(\phi)\rangle\\
 &\qquad
 =\eps|\mu_0(\phi)+\mu_0(\psi)|^2
  +|\mu_1(\phi)|^2
  +\langle i\eta,\mu_1(\phi)\rangle,
 \end{aligned}
\]
where the last equality follows from \eqref{eq:doublet}.

\begin{lemma}\label{lem:coercive}
There are constants $C,C_\eps>0$ such that, at every point of $X$,
\[
 |\mu_0(\xi)|\ge C|\xi|^2
\]
for every $\xi$ in $S^+\otimes E\otimes L$ or $S^+\otimes E\otimes B$,
and
\begin{equation}\label{eq:coercivity}
 \eps|\mu_0(\phi)+\mu_0(\psi)|^2+|\mu_1(\phi)|^2
 \ge C_\eps\bigl(|\phi|^2+|\psi|^2\bigr)^2
\end{equation}
for all $\phi\in S^+\otimes E\otimes L$ and $\psi\in S^+\otimes E\otimes B$.
\end{lemma}
\begin{proof}
Fix a point of $X$, and trivialize $L$ and $B$ there. We regard
$\mu_0(\xi)\in\Lambda^+\otimes\su(E)$ as a linear map from $\su(E)$ to
$\su(S^+)\cong\Lambda^+$. By the singular value decomposition, there are
unitary bases $(v_1,v_2)$ of $S^+$ and $(f_1,f_2)$ of $E$ with
\[
 \xi=s_1v_1\otimes f_1+s_2v_2\otimes f_2,\qquad s_1,s_2\ge0,
\]
so $|\xi|^2=s_1^2+s_2^2$. In these bases, a direct computation implies
\[
 \mu_0(\xi)=C_{\mu_0}\operatorname{diag}\bigl(2s_1s_2,\,-2s_1s_2,\,s_1^2+s_2^2\bigr),
 \qquad
 \mu_1(\xi)=C_{\mu_1}\bigl(0,\,0,\,s_1^2-s_2^2\bigr),
\]
where $C_{\mu_0},C_{\mu_1}>0$ are absolute constants. Therefore, we conclude
\begin{equation}\label{eq:mu0-norm-det}
 |\mu_0(\xi)|\ge C_{\mu_0}|\xi|^2,\qquad
 \det\mu_0(\xi)=-4C_{\mu_0}^3s_1^2s_2^2|\xi|^2\le0.
\end{equation}

Now suppose that the left side of \eqref{eq:coercivity} vanishes. Then
\[
 \mu_1(\phi)=0,\qquad \mu_0(\psi)=-\mu_0(\phi).
\]
Suppose $\phi\ne0$, and write
$\phi=s_1v_1\otimes f_1+s_2v_2\otimes f_2$ as above. Then $\mu_1(\phi)=0$ gives $s_1=s_2$, so
$s_1^2=s_2^2=\frac12|\phi|^2$. By \eqref{eq:mu0-norm-det}, we have
\[
 \det\mu_0(\phi)=-C_{\mu_0}^3|\phi|^6<0.
\]
Since $\mu_0(\psi)$ is a linear map between three-dimensional spaces,
$\mu_0(\psi)=-\mu_0(\phi)$ gives
\[
 \det\mu_0(\psi)=-\det\mu_0(\phi)=C_{\mu_0}^3|\phi|^6>0,
\]
which contradicts $\det\mu_0(\psi)\le0$ in \eqref{eq:mu0-norm-det}.
Hence $\phi=0$. Then $\mu_0(\psi)=0$, and
$|\mu_0(\psi)|\ge C_{\mu_0}|\psi|^2$ gives $\psi=0$.

Thus the left side of \eqref{eq:coercivity} is positive on the compact
set $\{|\phi|^2+|\psi|^2=1\}$. Since both sides of \eqref{eq:coercivity}
are homogeneous of degree four in $(\phi,\psi)$, \eqref{eq:coercivity}
follows.
\end{proof}

Define the charge $\kappa:=-c_2(E)[X]$. We use this sign because
$\kappa$ is positive for the bundles we use, since
$c_2(R\oplus R^{-1})=-c_1(R)^2$ for a line bundle $R$. Using the inner product
$\langle\cdot,\cdot\rangle:=-\tr(\cdot\,\cdot)$ on $\su(E)$, the
Chern--Weil formula gives
\begin{equation}\label{eq:cw}
 8\pi^2\kappa=\|F_A^+\|_2^2-\|F_A^-\|_2^2.
\end{equation}

Let $\mathcal R_\phi$ and $\mathcal R_\psi$ be the subsets of
$\mathcal C$ where $\phi\equiv0$ and $\psi\equiv0$, respectively. We
call $\mathcal R_\phi\cup\mathcal R_\psi$ the set of \emph{reducible
configurations} and the elements of $\mathcal C^\circ$ \emph{irreducible
configurations}, where
\[
 \mathcal C^\circ:=\mathcal C\setminus(\mathcal R_\phi\cup\mathcal R_\psi),
 \qquad
 \cB^\circ:=\mathcal C^\circ/\cG.
\]
The gauge group $\cG$ acts freely on $\mathcal C^\circ$. Indeed, if
$(g,u)$ fixes $(A,a,\phi,\psi)\in\mathcal C^\circ$, then $g$ is
$A$-parallel and $u$ is constant. Since $g\psi=\psi$ and
$\psi\not\equiv0$, the element $g\in\SU(2)$ has eigenvalue $1$, so
$g=1$. Then $u\phi=\phi$ and $\phi\not\equiv0$ give $u=1$.
Let
\[
 \Pi^+_{\mathrm{harm}}\colon\Omega^2(X;i\R)\longrightarrow
 \mathcal H^+_g(X;i\R)
\]
be the $L^2$-orthogonal projection onto harmonic self-dual forms. Let
$c_1(L)^+$ be the self-dual part of the harmonic representative of
$c_1(L)$, and set
\[
 \eta_L:=-2\pi c_1(L)^+.
\]
Since $iF_a/2\pi$ represents $c_1(L)$, we have
\begin{equation}\label{eq:harm-curv}
 \Pi^+_{\mathrm{harm}}F_a=-2\pi i\,c_1(L)^+=i\eta_L
\end{equation}
for every unitary connection $a$ on $L$.

\begin{lemma}\label{lem:reducible}
There is a constant $C_{\mathcal R}>0$, depending only on the background geometry such that the following hold.
\begin{enumerate}
\item If $\kappa>C_{\mathcal R}$, then no reducible configuration in
$\mathcal R_\psi$ is a solution of \eqref{eq:doublet}.
\item If $\eta\ne\eta_L$, then no reducible configuration in
$\mathcal R_\phi$ is a solution of \eqref{eq:doublet}.
\end{enumerate}
\end{lemma}
\begin{proof}
Let $(A,a,\phi,0)$ be a solution in $\mathcal R_\psi$. Then the
curvature equations in \eqref{eq:doublet} read
\[
 F_A^+=\eps\mu_0(\phi),\qquad F_a^+=\mu_1(\phi)+i\eta.
\]
Let $C_{\mathrm W}$ be the supremum over $X$ of the operator norm of
$\frac{s_g}4+\frac12\rho(F_{a_0}^+)+\rho(i\eta)$. Pairing the
Weitzenb\"ock formula
\[
 D_{A,a}^*D_{A,a}=\nabla^*\nabla+\frac{s_g}4+\frac12\rho(F_{a_0}^+)
 +\rho(F_A^+)+\rho(F_a^+)
\]
with $\phi$ and using the definition of $\mu_0,\mu_1$ and
Lemma~\ref{lem:coercive}, we obtain
\[
 \tfrac12d^*d|\phi|^2+|\nabla\phi|^2
 \le C_{\mathrm W}|\phi|^2-\eps|\mu_0(\phi)|^2-|\mu_1(\phi)|^2
 \le C_{\mathrm W}|\phi|^2-\eps C^2|\phi|^4,
\]
At a maximum point of $|\phi|^2$, we have
$d^*d|\phi|^2\ge0$, so
$\|\phi\|_\infty^2\le C_{\mathrm W}/(\eps C^2)$. Let $C'>0$ satisfy
$|\mu_0(\xi)|\le C'|\xi|^2$. Then
\[
 \|F_A^+\|_\infty\le\eps C'\|\phi\|_\infty^2\le C'C_{\mathrm W}/C^2.
\]
By the Chern--Weil formula \eqref{eq:cw}, we obtain
\[
 \kappa\le\frac{\|F_A^+\|_2^2}{8\pi^2}
 \le\frac{\operatorname{vol}(X)}{8\pi^2}
 \Bigl(\frac{C'C_{\mathrm W}}{C^2}\Bigr)^2.
\]
This proves (i).

Let $(A,a,0,\psi)$ be a solution in $\mathcal R_\phi$. Since
$\mu_1(0)=0$, we have $F_a^+=i\eta$. By \eqref{eq:harm-curv}, we obtain
$i\eta=i\eta_L$, which is a contradiction. This proves (ii).
\end{proof}

\subsection{The \texorpdfstring{$S^1$}{S1} action and its fixed points}\label{sec:circle}
The group $S^1$ acts on $\mathcal C$ by rotating $\psi$:
\[
 e^{i\theta}\cdot(A,a,\phi,\psi):=(A,a,\phi,e^{i\theta}\psi).
\]
This action commutes with the action of the gauge group $\cG$ and
preserves $\mathcal C^\circ$. Since
$\mu_0(e^{i\theta}\psi)=\mu_0(\psi)$, the map $\mathfrak F$ satisfies
\[
 \mathfrak F\bigl(e^{i\theta}\cdot(A,a,\phi,\psi)\bigr)
 =\Bigl(D_{A,a}\phi,\ e^{i\theta}D_{A,b}\psi,\
 F_A^+-\eps\bigl(\mu_0(\phi)+\mu_0(\psi)\bigr),\
 F_a^+-\mu_1(\phi)-i\eta\Bigr).
\]
Thus $\mathfrak F$ is equivariant when $e^{i\theta}$ multiplies the
second component of its target, and $S^1$ acts on the moduli space
$\cM$. The gauge transformation $(-1,-1)\in\cG$ satisfies
\[
 (-1,-1)\cdot(A,a,\phi,\psi)=(A,a,\phi,-\psi)=e^{i\pi}\cdot(A,a,\phi,\psi).
\]
Hence $-1\in S^1$ acts trivially on $\cB$, and the $S^1$ action on
$\cB^\circ$ factors through $S^1/\{\pm1\}$. The following lemma
describes the stabilizers of this action.

\begin{lemma}\label{lem:stabilizers}
\begin{enumerate}
\item If some $e^{i\theta}\ne\pm1$ fixes the gauge class of
$(A,a,\phi,\psi)\in\mathcal C^\circ$, then $E$ has an $A$-parallel splitting
\begin{equation}\label{eq:splitting}
 E=R\oplus R^{-1}
\end{equation}
such that $\phi\in\Gamma(S^+\otimes R\otimes L)$, and
$\psi\in\Gamma(S^+\otimes R\otimes B)$ or
$\psi\in\Gamma(S^+\otimes R^{-1}\otimes B)$.
\item The action of $S^1/\{\pm1\}$ on $\cB^\circ$ is semifree.
\item If $\kappa>0$, the splitting in (i) is unique up to exchange of
the summands.
\end{enumerate}
\end{lemma}
\begin{proof}
Suppose that $(g,u)\cdot(A,a,\phi,e^{i\theta}\psi)=(A,a,\phi,\psi)$
with $e^{i\theta}\ne\pm1$. Since $(g,u)$ fixes $A$ and $a$, $g$ is
$A$-parallel, $u$ is constant, and
\[
 g\psi=e^{-i\theta}\psi,\qquad g\phi=u^{-1}\phi.
\]
Since $\psi\not\equiv0$ and $\det g=1$, the eigenvalues of $g$ are
$e^{\mp i\theta}$, which are distinct. Since $\phi\not\equiv0$, $u^{-1}$
is one of them. Let $R$ be the $u^{-1}$-eigenline of $g$. Since $\det E$
is trivial, the other eigenline is $R^{-1}$, and $E=R\oplus R^{-1}$ is
$A$-parallel. The two equations give $\phi\in\Gamma(S^+\otimes R\otimes
L)$, and $\psi\in\Gamma(S^+\otimes R\otimes B)$ if
$u^{-1}=e^{-i\theta}$, $\psi\in\Gamma(S^+\otimes R^{-1}\otimes B)$
otherwise. This proves (i).

For (ii), suppose that the stabilizer of $[A,a,\phi,\psi]\in\cB^\circ$
in $S^1/\{\pm1\}$ is nontrivial, and let $E=R\oplus R^{-1}$ be the
splitting of (i), with $\psi\in\Gamma(S^+\otimes R^{\pm1}\otimes B)$, where
the upper sign is for $\psi\in\Gamma(S^+\otimes R\otimes B)$. For
$\theta'\in\R$, set
$g_{\theta'}:=\operatorname{diag}(e^{\mp i\theta'},e^{\pm i\theta'})$.
Since the splitting is $A$-parallel, $(g_{\theta'},e^{\pm i\theta'})$
fixes $A$ and $a$. Since $g_{\theta'}\otimes e^{\pm i\theta'}$ acts
trivially on $S^+\otimes R\otimes L$ and $g_{\theta'}$ acts by
$e^{-i\theta'}$ on $S^+\otimes R^{\pm1}\otimes B$, we have
\[
 (g_{\theta'},e^{\pm i\theta'})\cdot(A,a,\phi,e^{i\theta'}\psi)=(A,a,\phi,\psi),
 \qquad \theta'\in\R.
\]
Hence the stabilizer is all of $S^1/\{\pm1\}$. This proves (ii).

For (iii), suppose that $E$ has two $A$-parallel splittings that do not
differ only by the exchange of the summands. At a point $x\in X$, the
holonomy group of $A$ preserves the lines of both splittings in $E_x$,
so it lies in two different maximal tori of $\SU(E_x)$, whose
intersection is $\{\pm1\}$. Hence $A$ is flat, and \eqref{eq:cw} gives
$\kappa=0$. This proves (iii).
\end{proof}

We call the points of the \emph{fixed locus}
$(\cB^\circ)^{S^1/\{\pm1\}}$ the \emph{$S^1$-fixed gauge classes}. 

Given $[A,a,\phi,\psi]\in(\cB^\circ)^{S^1/\{\pm1\}}$, by Lemma~\ref{lem:stabilizers}~(i), $E$ has an $A$-parallel splitting $E=R\oplus R^{-1}$ with $\phi\in\Gamma(S^+\otimes R\otimes L)$, and $\psi$ lies in $\Gamma(S^+\otimes R\otimes B)$ or in $\Gamma(S^+\otimes R^{-1}\otimes B)$. Suppose that $\kappa>0$. By Lemma~\ref{lem:stabilizers}~(iii), the splitting is unique up to exchange of the summands, and since $\phi\not\equiv0$, the summand $R$ is determined as the one containing $\phi$.

\begin{definition}\label{def:splitting-type}
The $S^1$-fixed gauge class $[A,a,\phi,\psi]$ has \emph{sign $+$} if
$\psi\in\Gamma(S^+\otimes R\otimes B)$, and \emph{sign $-$} if
$\psi\in\Gamma(S^+\otimes R^{-1}\otimes B)$. Its \emph{splitting type}
is $\mathfrak t:=(c_1(R),\pm)$.
\end{definition}

Thus for sign $+$ the spinors $\phi$ and $\psi$ lie in the same summand
of $E$. For an $S^1$-fixed gauge class of sign $\pm$, set
\[
 \Lambda_1:=R\otimes L,\qquad \Lambda_2:=R^{\pm1}\otimes B,
\]
so that $\phi\in\Gamma(S^+\otimes\Lambda_1)$ and
$\psi\in\Gamma(S^+\otimes\Lambda_2)$. In this formula and in all
formulas below that depend on a splitting type, the upper sign in $\pm$
and $\mp$ is for sign $+$ and the lower sign is for sign $-$.

\subsection{Choice of bundles}\label{sec:cutdown}
Recall the integer $n>0$, the class $z$ and the torsion class $c$ of
Section~\ref{sec:choice}. We now choose the data $E$, $L$, $B$ and
$\eta$ of \eqref{eq:doublet}. Fix $r_\eta>0$, and let $C_{\mathcal R}$ be the
constant of Lemma~\ref{lem:reducible} for $\|\eta\|_\infty<r_\eta$.

\emph{The class $x$.} We choose $x\in H^2(X;\Z)$ with
\begin{equation}\label{eq:choice-x}
 x^2>C_{\mathcal R},\qquad -\bar K-2\bar x\notin\mathcal S+\mathcal S.
\end{equation}
The first condition excludes solutions in the reducible set
$\mathcal R_\psi$ below. The second is used in
Lemma~\ref{lem:types}~(i) to show that the fixed-point class
$j_*\mathfrak z(f_{\mathfrak t})$ of Section~\ref{sec:finite} vanishes in
rational homology for every splitting type $\mathfrak t$ of sign $-$. To find $x$, choose $w\in H^2(X;\Z)$ with
$w^2>0$, and put $x:=Nw$ for an integer $N>0$. Since $\bar w\ne0$ and
the set $\mathcal S$ of Section~\ref{sec:choice} is finite, only
finitely many $N$ violate the second condition, and $x^2=N^2w^2>C_{\mathcal R}$
for $N$ large.

\emph{The bundles.} Let $L$ and $B$ be the Hermitian line bundles with
\begin{equation}\label{eq:lines}
 c_1(L)=z-x,\qquad c_1(B)=-K-z-x-c.
\end{equation}
For $\Delta\in\Z_{\ge0}$, let $E=E_\Delta$ be a Hermitian rank-two
bundle with trivialized determinant and $\kappa=x^2+\Delta$. We write
$\mathcal C$, $\cG$, $\cB$ and $\cM$ for the spaces formed with
$E_\Delta$. Since $\kappa\ge x^2>C_{\mathcal R}$, Lemma~\ref{lem:reducible}~(i)
shows that $\mathcal R_\psi$ contains no solution of \eqref{eq:doublet}.

\emph{The form $\eta$.} We choose $\eta\in\mathcal H^+_g(X;\R)$ with
$\|\eta\|_\infty<r_\eta$ and $\eta\ne\eta_L$. By
Lemma~\ref{lem:reducible}~(ii), $\mathcal R_\phi$ contains no solution.
We also require that $\eta\notin\mathcal H_{\mathrm{exc}}$, where
$\mathcal H_{\mathrm{exc}}$ is the countable set of
Proposition~\ref{prop:abelian-paths}. All perturbations used later vanish on
$\mathcal R_\phi\cup\mathcal R_\psi$, so
$\mathcal R_\phi\cup\mathcal R_\psi$ still contains no solution after
these perturbations.

\subsection{Cut-down moduli spaces}\label{sec:cutdown-moduli}
Let $\C_{+1}$ and $\C_{-1}$ be $\C$ with $S^1$ acting by weight $1$
and $-1$. Since $\cG$ acts freely on $\mathcal C^\circ$ (Section~\ref{sec:eq-basic}),
we set
\[
 \mathbb L_{x_0}:=(\mathcal C^\circ\times L_{x_0})/\cG
 \longrightarrow\cB^\circ,
\]
where $(g,u)$ acts on $L_{x_0}$ by $u(x_0)$. The group $S^1$ acts on
the line bundles $\mathbb L_{x_0}\otimes\C_{+1}$ and
$\mathbb L_{x_0}\otimes\C_{-1}$ through its actions on
$\mathcal C^\circ$ and on $\C_{+1}$, $\C_{-1}$. Since $-1\in S^1$
acts on $\mathcal C^\circ$ as the gauge transformation $(-1,-1)$,
which acts on $L_{x_0}$ by $-1$, it acts trivially on both line
bundles. Hence $S^1/\{\pm1\}$ acts on them. We call
$\mathbb L_{x_0}\otimes\C_{+1}$ and $\mathbb L_{x_0}\otimes\C_{-1}$ the
\emph{cut-down line bundles}. Choose smooth equivariant sections
\[
 \tau_i^-\in\Gamma(\mathbb L_{x_0}\otimes\C_{-1}),\quad 1\le i\le2n,
 \qquad
 \tau_j^+\in\Gamma(\mathbb L_{x_0}\otimes\C_{+1}),\quad 1\le j\le2n-1,
\]
and write $\tau:=(\tau^-,\tau^+)$. We call them the \emph{cut-down
sections}, and the equations $\tau=0$ the \emph{cut-down equations}.

\begin{definition}\label{def:cutdown}
We define the \emph{cut-down moduli space} as
\begin{equation}\label{eq:cutdown-moduli}
 \cM^{\mathrm{cut}}_\Delta:=\bigl\{\mathfrak c\in\mathcal C^\circ:\
 \mathfrak F(\mathfrak c)=0,\ \tau([\mathfrak c])=0\bigr\}\big/\cG.
\end{equation}
\end{definition}

The sections $\tau$ and the later perturbations are chosen in
Sections~\ref{sec:finite}--\ref{sec:assembly}. Let
$\pi\colon\mathcal C^\circ\to\cB^\circ$ be the projection. For
$\mathfrak c\in\mathcal C^\circ$ with $[\mathfrak c]\in\cM^{\mathrm{cut}}_\Delta$,
the \emph{gauge-fixed linearization} at $\mathfrak c$ is
\[
 \mathcal D_{\mathfrak c}:=\bigl(\mathcal D_{0,\mathfrak c}^*,\
 d\mathfrak F_{\mathfrak c},\ d(\pi^*\tau)_{\mathfrak c}\bigr),
\]
where $d(\pi^*\tau)_{\mathfrak c}$ is the differential of the section
$\pi^*\tau$ at its zero $\mathfrak c$. $\mathcal D_{0,\mathfrak c}^*$ is the $L^2$ adjoint of $\mathcal D_{0,\mathfrak c}$. Its differential-operator part
has the symbols of $d_A^*\oplus d_A^+$, of $d^*\oplus d^+$ and of two
Dirac operators, and $\tau$ takes values in a bundle of finite rank.
Hence $\mathcal D_{\mathfrak c}$ is a Fredholm operator from
$T_{\mathfrak c}\mathcal C$ to $L^p(X;\su(E)\oplus i\R)$, the
target of $\mathfrak F$ and the fiber of the target bundle of $\tau$.
The \emph{virtual dimension} $\operatorname{vdim}\cM^{\mathrm{cut}}_\Delta$ is its
index. We call $\cM^{\mathrm{cut}}_\Delta$ \emph{regular} at $[\mathfrak c]$ if
$\mathcal D_{\mathfrak c}$ is onto. Near a regular point, $\cM^{\mathrm{cut}}_\Delta$
is a smooth manifold of dimension $\operatorname{vdim}\cM^{\mathrm{cut}}_\Delta$.

\begin{lemma}\label{lem:vdim}
The cut-down moduli space $\cM^{\mathrm{cut}}_\Delta$ has virtual dimension
$\operatorname{vdim}\cM^{\mathrm{cut}}_\Delta=2-4\Delta$.
\end{lemma}
\begin{proof}
For $y\in H^2(X;\Z)$, the index theorem gives
\begin{equation}\label{eq:color-index}
 \ind_\C D_{E\otimes L_y}=2r+\kappa+y^2+Ky.
\end{equation}
The index of
$(\mathcal D_{0,\mathfrak c}^*,d\mathfrak F_{\mathfrak c})$ is
\[
 (-8\kappa-3h)+(-h)+2\ind_\C D_{E\otimes L}+2\ind_\C D_{E\otimes B},
\]
where $-8\kappa-3h$ is the $\SU(2)$ index and $-h$ is the $\U(1)$
index. Since $c$ is torsion, \eqref{eq:lines} gives
\[
 (z-x)^2+K(z-x)+(-K-z-x)^2+K(-K-z-x)=2(x^2+z^2+Kz).
\]
Hence \eqref{eq:color-index} and $d_z=2r-h+z^2+Kz=2n$ give
\begin{equation}\label{eq:raw-index}
 -8\kappa-4h+2\bigl(4r+2\kappa+2(x^2+z^2+Kz)\bigr)=8n-4\Delta.
\end{equation}
The cut-down equations take values in
$(\mathbb L_{x_0}\otimes\C_{-1})^{\oplus2n}\oplus
(\mathbb L_{x_0}\otimes\C_{+1})^{\oplus(2n-1)}$, of real rank $8n-2$.
By \eqref{eq:raw-index}, we obtain
\begin{equation}\label{eq:cut-index}
 \operatorname{vdim}\cM^{\mathrm{cut}}_\Delta=(8n-4\Delta)-(8n-2)=2-4\Delta.
\end{equation}
\end{proof}
The auxiliary equations of Section~\ref{sec:abelian-cobordism} add the same
dimension to domain and target and do not change this index.

\subsection{The fixed locus and invariant cut-down equations}\label{sec:abelian}
Fix a splitting type $\mathfrak t$ of sign $\pm$, with splitting
$E=R\oplus R^{-1}$, and let $\Lambda_1,\Lambda_2$ be as in
Section~\ref{sec:circle}. A \emph{configuration of type $\mathfrak t$}
is a configuration $\mathfrak c=(A,a,\phi,\psi)\in\mathcal C$ such
that $A$ preserves the splitting and
\[
 \phi\in\Gamma(S^+\otimes\Lambda_1),\qquad
 \psi\in\Gamma(S^+\otimes\Lambda_2).
\]
By Lemma~\ref{lem:stabilizers}~(i), every $S^1$-fixed gauge class of
type $\mathfrak t$ is represented by a configuration of type
$\mathfrak t$.

\emph{The linearized $S^1$ action.} Set
\[
 g_\theta:=\operatorname{diag}(e^{\mp i\theta},e^{\pm i\theta}),\qquad
 u_\theta:=e^{\pm i\theta},\qquad
 T_\theta(A,a,\phi,\psi):=(g_\theta,u_\theta)\cdot(A,a,\phi,e^{i\theta}\psi).
\]
Since $g_\theta\otimes u_\theta$ is the identity on $\Lambda_1$ and $g_\theta$ acts by $e^{-i\theta}$ on $R^{\pm1}$, the action $T_\theta$ of $S^1$ on $\mathcal C$ fixes every configuration of type $\mathfrak t$. Since $T_\theta$ differs from the rotation of $\psi$ by the gauge transformation $(g_\theta,u_\theta)$, it induces the same $S^1$ action on $\cB$.

Let $\mathfrak c$ be a configuration of type $\mathfrak t$. Since $T_\theta$ fixes $\mathfrak c$, its differential is a linear $S^1$ action on $T_{\mathfrak c}\mathcal C$. The gauge transformation $(g_\theta,u_\theta)$ together with the rotation of $\psi$ also acts linearly on the target of $\mathfrak F$. The differential $d\mathfrak F_{\mathfrak c}$ is equivariant with respect to the actions on $T_{\mathfrak c}\mathcal C$ and on the target. 

We could write $\su(E)=i\R\oplus\Hom(R,R^{-1})$, where $i\R$ is identified with the diagonal part. Then we could write
\[
 E\otimes L=\Lambda_1\oplus(R^{-1}\otimes L),\qquad
 E\otimes B=\Lambda_2\oplus(R^{\mp1}\otimes B).
\]
The action $T_\theta$ is trivial on $S^\pm$, on differential forms and
on $i\R$. 

Let $N$ denote be one of the line bundle in the above decomposition, which acts by $e^{i\operatorname{wt}(N)\theta}$. Then we have 
\begin{equation}\label{eq:weights}
 \operatorname{wt}(\Lambda_1)=\operatorname{wt}(\Lambda_2)=0,\qquad
 \operatorname{wt}(R^{\mp1}\otimes B)=2,\qquad
 \operatorname{wt}(R^{-1}\otimes L)=\operatorname{wt}(\Hom(R,R^{-1}))=\pm2.
\end{equation}
\emph{The invariant cut-down equations.} At a type $\mathfrak t$
configuration, the action $T_\theta$ is multiplication by
$e^{-i\theta}u_\theta$ on the fibers of $\mathbb L_{x_0}\otimes\C_{-1}$ and by
$e^{i\theta}u_\theta$ on the fibers of $\mathbb L_{x_0}\otimes\C_{+1}$.
Since $u_\theta=e^{\pm i\theta}$, we obtain
\[
 \operatorname{wt}(\mathbb L_{x_0}\otimes\C_{\mp1})=0,\qquad
 \operatorname{wt}(\mathbb L_{x_0}\otimes\C_{\pm1})=\pm2.
\]
Let $\mathbf x$ be an $S^1$-fixed point of type $\mathfrak t$. For an
equivariant section $\sigma$ of $\mathbb L_{x_0}\otimes\C_{\pm1}$, we have
$\sigma(\mathbf x)=e^{\pm2i\theta}\sigma(\mathbf x)$ for every $\theta$, so
$\sigma(\mathbf x)=0$. Hence $\tau^\pm=0$ at the $S^1$-fixed points of
type $\mathfrak t$, and there the cut-down equations $\tau=0$ reduce to
\[
 \tau^\mp=0.
\]
We call these equations the \emph{invariant cut-down equations} of type
$\mathfrak t$.

\emph{Their Euler class.} By Lemma~\ref{lem:stabilizers}~(iii), a gauge
transformation between configurations of type $\mathfrak t$ preserves
the splitting. Hence it has the form $(\operatorname{diag}(v,v^{-1}),u)$,
and it acts on $(\Lambda_1)_{x_0}$ and $(\Lambda_2)_{x_0}$ by
$v(x_0)u(x_0)$ and $v(x_0)^{\pm1}$. Let $\mathbb L_1$ and $\mathbb L_2$
be the associated line bundles over the $S^1$-fixed gauge classes of
type $\mathfrak t$, and let $U$ and $V$ be their first Chern classes.
Let $B_{x_0}$ be the fiber at $x_0$ of the line bundle $B$ of
\eqref{eq:lines}. Since the gauge group $\cG$ does not act on $B$, the
line bundle with fiber $B_{x_0}$ is trivial. Since
$L=\Lambda_1\otimes R^{-1}$ and $R^{-1}=\Lambda_2^{\mp1}\otimes B^{\pm1}$,
the line bundle $\mathbb L_{x_0}$ of Section~\ref{sec:cutdown-moduli}
satisfies
\[
 \mathbb L_{x_0}\cong\mathbb L_1\otimes\mathbb L_2^{\mp1}\otimes B_{x_0}^{\pm1}.
\]
Hence the target bundle of the invariant cut-down equations has Euler
class
\begin{equation}\label{eq:euler-fixed}
 e_+:=(U-V)^{2n}\quad\text{for sign $+$},\qquad
 e_-:=(U+V)^{2n-1}\quad\text{for sign $-$}.
\end{equation}

\section{$\U(1)\times\U(1)$ Seiberg--Witten equations and their deformation}\label{sec:deformation}
We deform the equations satisfied by the $S^1$-fixed solutions of
\eqref{eq:doublet} to two decoupled Seiberg--Witten equations, through
a compact family of $\U(1)\times\U(1)$ Seiberg--Witten equations without
reducible solutions.

\subsection{The equations}\label{sec:u1u1}
Let $\Lambda_1,\Lambda_2$ be Hermitian line bundles, let $C=(c_{ij})$ be a
positive definite symmetric $2\times2$ matrix, and let
$\beta_1,\beta_2\in\Omega^+(X;i\R)$. The
\emph{$\U(1)\times\U(1)$ Seiberg--Witten equations} with coefficients
$(C,\beta_1,\beta_2)$ are
\begin{equation}\label{eq:u1u1-sw}
 D_{\nabla_i}\xi_i=0,\qquad
 F_{\nabla_i}^+=\sum_{j=1}^2c_{ij}\,q(\xi_j)+\beta_i,\qquad i=1,2,
\end{equation}
for unitary connections $\nabla_i$ on $\Lambda_i$ and
$\xi_i\in\Gamma(S^+\otimes\Lambda_i)$, where $D_{\nabla_i}$ is the Dirac
operator of $\nabla_0\otimes\nabla_i$. They are two Seiberg--Witten
equations whose curvature equations are coupled by $C$. When $C$ is
diagonal, they decouple into two Seiberg--Witten equations
(Section~\ref{sec:abelian-endpoints}).

\subsection{The fixed-point equations}\label{sec:abelian-eq}
Fix a splitting type $\mathfrak t$ of sign $\pm$, with splitting
$E=R\oplus R^{-1}$, and let $\Lambda_1,\Lambda_2$ be the line bundles of
Section~\ref{sec:circle}. Let $\mathfrak c=(A,a,\phi,\psi)$ be a
configuration of type $\mathfrak t$, as defined in
Section~\ref{sec:abelian}. Let $A_R$ be the connection on $R$ induced by $A$, and
set $F_R:=F_{A_R}$, so that $F_A=\operatorname{diag}(F_R,-F_R)$. Let
$\nabla_1$ and $\nabla_2$ be the connections on $\Lambda_1=R\otimes L$
and $\Lambda_2=R^{\pm1}\otimes B$ induced by $A_R,a$ and by $A_R,b$.
Then $D_{A,a}\phi=D_{\nabla_1}\phi$, $D_{A,b}\psi=D_{\nabla_2}\psi$, and
\begin{equation}\label{eq:W}
 \begin{pmatrix}F_{\nabla_1}\\F_{\nabla_2}\end{pmatrix}
 =W_\pm\begin{pmatrix}F_R\\F_a\end{pmatrix}
 +\begin{pmatrix}0\\F_b\end{pmatrix},
 \qquad
 W_+:=\begin{pmatrix}1&1\\1&0\end{pmatrix},\quad
 W_-:=\begin{pmatrix}1&1\\-1&0\end{pmatrix}.
\end{equation}
The rows of $W_\pm$ are the weights of the constant gauge
transformations of $R$ and $L$ on $\Lambda_1,\Lambda_2$. Since
$\det W_\pm=\mp1$, $W_\pm$ induces an automorphism of the torus of
constant gauge transformations, so the connections on
$\Lambda_1,\Lambda_2$ determine those on $R$ and $L$. We use them as
coordinates.

Since $\phi$ and $\psi$ take values in a single summand of $E$, a
straightforward computation gives
\begin{equation}\label{eq:mu-split}
 \eps\mu_0(\phi)=\omega_1\operatorname{diag}\bigl(q(\phi),-q(\phi)\bigr),\qquad
 \eps\mu_0(\psi)=\pm\omega_1\operatorname{diag}\bigl(q(\psi),-q(\psi)\bigr),\qquad
 \mu_1(\phi)=\omega_2q(\phi),
\end{equation}
with constants $\omega_1,\omega_2>0$ depending only on $\eps$. Hence, for a configuration of type
$\mathfrak t$, the equations \eqref{eq:doublet} read
\begin{equation}\label{eq:doublet-split}
 D_{\nabla_1}\phi=0,\qquad D_{\nabla_2}\psi=0,\qquad
 F_R^+=\omega_1\bigl(q(\phi)\pm q(\psi)\bigr),\qquad
 F_a^+=\omega_2q(\phi)+i\eta.
\end{equation}

Set $\beta_1:=i\eta$, $\beta_2:=F_b^+$ and
\[
 C_0:=W_\pm\Omega W_\pm^{\top}
 =\begin{pmatrix}\omega_1+\omega_2&\pm\omega_1\\
 \pm\omega_1&\omega_1\end{pmatrix},\qquad
 \Omega:=\operatorname{diag}(\omega_1,\omega_2).
\]
Since $W_\pm$ is invertible, $C_0$ is positive definite. By
\eqref{eq:W}, every configuration of type $\mathfrak t$ satisfies
\begin{equation}\label{eq:fixed-identity}
 \begin{pmatrix}F_{\nabla_1}^+\\F_{\nabla_2}^+\end{pmatrix}
 -C_0\begin{pmatrix}q(\phi)\\q(\psi)\end{pmatrix}
 -\begin{pmatrix}\beta_1\\\beta_2\end{pmatrix}
 =W_\pm\begin{pmatrix}
 F_R^+-\omega_1\bigl(q(\phi)\pm q(\psi)\bigr)\\
 F_a^+-\omega_2q(\phi)-i\eta
 \end{pmatrix}.
\end{equation}
By \eqref{eq:mu-split}, the two entries of the vector on the right are
the $R$-entry of $F_A^+-\eps(\mu_0(\phi)+\mu_0(\psi))$ and
$F_a^+-\mu_1(\phi)-i\eta$.

Write $(\xi_1,\xi_2):=(\phi,\psi)$ and $y_i:=c_1(\Lambda_i)$. Since
$W_\pm$ is invertible, \eqref{eq:fixed-identity} shows that
\eqref{eq:doublet-split} is equivalent to
\begin{equation}\label{eq:abelian-fixed}
 D_{\nabla_1}\xi_1=0,\qquad D_{\nabla_2}\xi_2=0,\qquad
 \begin{pmatrix}F_{\nabla_1}^+\\F_{\nabla_2}^+\end{pmatrix}
 =C_0\begin{pmatrix}q(\xi_1)\\q(\xi_2)\end{pmatrix}
 +\begin{pmatrix}\beta_1\\\beta_2\end{pmatrix}.
\end{equation}
We call \eqref{eq:abelian-fixed} the \emph{fixed-point equations} of
type $\mathfrak t$. They are the $\U(1)\times\U(1)$ Seiberg--Witten
equations \eqref{eq:u1u1-sw} with coefficients $(C_0,\beta_1,\beta_2)$.

\subsection{The family and its endpoints}\label{sec:abelian-endpoints}
Choose a smooth path $C_\lambda=(c_{ij}(\lambda))$,
$\lambda\in[0,1]$, of positive definite symmetric matrices from the
matrix $C_0$ of Section~\ref{sec:abelian-eq} to
\[
 C_1=\operatorname{diag}(\omega_1',\omega_2'),\qquad
 \omega_1',\omega_2'>0,
\]
and let $\beta_i(\lambda)$ be smooth paths in $\Omega^+(X;i\R)$
with $\beta_i(0)=\beta_i$. The \emph{deformation family} of
type $\mathfrak t$ is the family of $\U(1)\times\U(1)$ Seiberg--Witten
equations with coefficients $(C_\lambda,\beta_1(\lambda),\beta_2(\lambda))$,
$\lambda\in[0,1]$, which is written as
\begin{equation}\label{eq:abelian-family}
 D_{\nabla_i}\xi_i=0,\qquad
 F_{\nabla_i}^+=\sum_{j=1}^2c_{ij}(\lambda)\,q(\xi_j)+\beta_i(\lambda),
 \qquad i=1,2.
\end{equation}

\begin{lemma}\label{lem:abelian-spinor-bound}
There is $C>0$, depending only on the background geometry such that every solution of the deformation family \eqref{eq:abelian-family} with $\lambda\in[0,1]$, we have
\[
 |\xi_1|^2+|\xi_2|^2\le C\qquad\text{on }X.
\]
\end{lemma}
\begin{proof}
As $C_{\lambda}$ is positive deinite, there exists constant $\delta_C>0$ such that $C_\lambda\ge\delta_C I$. Moreover, the matrix $\bigl(\langle\rho(q(\xi_j))\xi_i,\xi_i\rangle\bigr)_{i,j}$ is the Gram
matrix of $q(\xi_1),q(\xi_2)$ with diagonal $\frac12|\xi_i|^4$. Therefore, we have
\begin{equation}
 \sum_{i,j}c_{ij}(\lambda)\langle\rho(q(\xi_j))\xi_i,\xi_i\rangle
 \ge\frac{\delta_C}2\bigl(|\xi_1|^4+|\xi_2|^4\bigr)
 \ge\frac{\delta_C}4|\boldsymbol\xi|^4.
\end{equation}

The Weitzenb\"ock formula for $D_{\nabla_i}$ is
\[
 D_{\nabla_i}^*D_{\nabla_i}
 =(\nabla_0\otimes\nabla_i)^*(\nabla_0\otimes\nabla_i)
 +\frac{s_g}4+\frac12\rho(F_{a_0}^+)+\rho(F_{\nabla_i}^+),
\]
where $s_g$ is the scalar curvature. Using the equation and taking inner product with $\xi_i$, we conclude
\[
 \tfrac12d^*d\,|\boldsymbol\xi|^2
 \le C_\beta|\boldsymbol\xi|^2-\frac{\delta_C}4|\boldsymbol\xi|^4.
\]
The Lemma holds by maximum principal.
\end{proof}

The gauge group $\cG:=C^\infty(X,S^1)\times C^\infty(X,S^1)$ acts by
\[
 (u_1,u_2)\cdot(\nabla_i,\xi_i):=(\nabla_i-u_i^{-1}du_i,\ u_i\xi_i).
\]
Let $\cG_0\subset\cG$ be the subgroup of
pairs with $u_1(x_0)=u_2(x_0)=1$. Then
$\cG/\cG_0=S^1\times S^1$ is the group of
constant gauge transformations. Without the invariant cut-down
equations, the based moduli space and its quotient are
\[
 \begin{aligned}
 \widetilde{\cM}^{\mathrm{ab}}_\lambda(\mathfrak t)
 &:=\bigl\{(\nabla_1,\nabla_2,\xi_1,\xi_2):
       \eqref{eq:abelian-family}\text{ holds}\bigr\}
       /\cG_0,\\
 \cM^{\mathrm{ab}}_\lambda(\mathfrak t)
 &:=\widetilde{\cM}^{\mathrm{ab}}_\lambda(\mathfrak t)/(S^1\times S^1).
 \end{aligned}
\]
The \emph{parametrized based moduli space} is
\[
 \widetilde{\cM}^{\mathrm{ab}}_{[0,1]}(\mathfrak t)
 :=\bigl\{(\lambda,x):\lambda\in[0,1],\
 x\in\widetilde{\cM}^{\mathrm{ab}}_\lambda(\mathfrak t)\bigr\}.
\]
Fix reference connections $\nabla_i^{\mathrm{ref}}$ on $\Lambda_i$. As
in Section~\ref{sec:ordinary}, the harmonic parts of
$\frac1{2\pi i}(\nabla_i-\nabla_i^{\mathrm{ref}})$ define a map
$\widetilde{\cM}^{\mathrm{ab}}_\lambda(\mathfrak t)\to J\times J$.

At $\lambda=0$, we have $C_\lambda=C_0$ and $\beta_i(\lambda)=\beta_i$,
so \eqref{eq:abelian-family} is the fixed-point equations
\eqref{eq:abelian-fixed} of type $\mathfrak t$, that is, $\mathfrak F=0$
on configurations of type $\mathfrak t$.

At $\lambda=1$, the matrix $C_1$ is diagonal. Set
\[
 \Phi_i:=\sqrt{\omega_i'}\,\xi_i,\qquad
 \eta_i:=-i\bigl(F_{a_0}^++2\beta_i(1)\bigr),
\]
where $\eta_i\in\Omega^+(X;\R)$. Since
$q(\Phi_i)=\omega_i'q(\xi_i)$, the equations \eqref{eq:abelian-family}
at $\lambda=1$ become
\[
 D_{\nabla_i}\Phi_i=0,\qquad
 F_{\nabla_i}^+=q(\Phi_i)+\tfrac12\bigl(i\eta_i-F_{a_0}^+\bigr),
\]
which are the Seiberg--Witten equations \eqref{eq:sw} of $\s_{y_i}$
with perturbation $\eta_i$, where $L_{y_i}=\Lambda_i$. Hence the rescaling $\xi_i\mapsto\Phi_i$
identifies
\begin{equation}\label{eq:abelian-one}
 \cM^{\mathrm{ab}}_1(\mathfrak t)
 \cong\cM_{y_1}(g,\eta_1)\times\cM_{y_2}(g,\eta_2).
\end{equation}
Under \eqref{eq:abelian-one}, the classes $U$ and $V$ of
Section~\ref{sec:abelian} correspond to the classes $U$ of
Section~\ref{sec:ordinary} on the two factors.

\subsection{Reducible solutions and compactness}\label{sec:abelian-walls}
Since $(\xi_1,\xi_2)=(\phi,\psi)$, we keep the notation of
Section~\ref{sec:eq-basic}: let $\mathcal R_\phi$ and $\mathcal R_\psi$
be the sets of configurations $(\nabla_1,\nabla_2,\xi_1,\xi_2)$ with
$\xi_1\equiv0$ and $\xi_2\equiv0$, respectively. Set
\[
 \mathfrak k_i:=\Pi^+_{\mathrm{harm}}F_{\nabla_i}=-2\pi i\,y_i^+,
 \qquad
 \beta_i^{\mathrm h}(\lambda):=\Pi^+_{\mathrm{harm}}\beta_i(\lambda),
\]
where $y_i^+$ is the harmonic self-dual part of $y_i$. Thus
$\mathfrak k_i\in\mathcal H^+_g(X;i\R)$ depends only on $y_i$.

The \emph{walls} of type $\mathfrak t$ are the subsets
\begin{equation}\label{eq:walls}
 \begin{aligned}
 \mathfrak W_1&:=\bigl\{(\lambda,\mathfrak h_1,\mathfrak h_2):
 c_{22}(\lambda)(\mathfrak k_1-\mathfrak h_1)
 =c_{12}(\lambda)(\mathfrak k_2-\mathfrak h_2)\bigr\},\\
 \mathfrak W_2&:=\bigl\{(\lambda,\mathfrak h_1,\mathfrak h_2):
 c_{11}(\lambda)(\mathfrak k_2-\mathfrak h_2)
 =c_{12}(\lambda)(\mathfrak k_1-\mathfrak h_1)\bigr\}
 \end{aligned}
\end{equation}
of $[0,1]\times\mathcal H^+_g(X;i\R)^2$. Since $c_{11},c_{22}>0$, for
fixed $\lambda$ the equation of $\mathfrak W_1$ determines
$\mathfrak h_1$ from $\mathfrak h_2$, and that of $\mathfrak W_2$
determines $\mathfrak h_2$ from $\mathfrak h_1$. Therefore, for fixed $\lambda$, $\mathfrak W_1$ and $\mathfrak W_2$ are affine subspaces of $\mathcal H^+_g(X;i\R)^2$ of codimension $b^+$.

Let $(\nabla_1,\nabla_2,\xi_1,\xi_2)$ be a solution of the $\U(1)\times\U(1)$ Seiberg--Witten equations \eqref{eq:abelian-family} with parameter $\lambda$. If $\xi_1\equiv0$, the curvature equations read $F_{\nabla_i}^+=c_{i2}(\lambda)q(\xi_2)+\beta_i(\lambda)$. We conclude
\[
 c_{22}(\lambda)\bigl(F_{\nabla_1}^+-\beta_1(\lambda)\bigr)
 =c_{12}(\lambda)\bigl(F_{\nabla_2}^+-\beta_2(\lambda)\bigr).
\]
Applying $\Pi^+_{\mathrm{harm}}$, we obtain
$(\lambda,\beta_1^{\mathrm h}(\lambda),\beta_2^{\mathrm h}(\lambda))\in\mathfrak W_1$.
If $\xi_2\equiv0$, the same argument gives
$(\lambda,\beta_1^{\mathrm h}(\lambda),\beta_2^{\mathrm h}(\lambda))\in\mathfrak W_2$.

At $\lambda=0$, we have $\beta_1^{\mathrm h}(0)=i\eta$, and $\beta_2^{\mathrm h}(0)=\Pi^+_{\mathrm{harm}}F_b^+$ does not depend on $\eta$. Set
\[
 \mathcal H_{\mathrm{exc}}:=\bigl\{\eta\in\mathcal H^+_g(X;\R):\
 (0,i\eta,\Pi^+_{\mathrm{harm}}F_b^+)\in\mathfrak W_1\cup\mathfrak W_2
 \text{ for some splitting type }\mathfrak t\bigr\}.
\]
By the previous paragraph, if $\eta\notin\mathcal H_{\mathrm{exc}}$, then \eqref{eq:abelian-family} at $\lambda=0$ has no solutions in $\mathcal R_\phi\cup\mathcal R_\psi$.

\begin{proposition}\label{prop:abelian-paths}
The set $\mathcal H_{\mathrm{exc}}$ is countable. If
$\eta\notin\mathcal H_{\mathrm{exc}}$, then for every splitting type
$\mathfrak t$ there are smooth paths
$\beta_1(\lambda),\beta_2(\lambda)\in\Omega^+(X;i\R)$,
$\lambda\in[0,1]$, with $\beta_i(0)=\beta_i$, such that
\begin{enumerate}
\item for every $\lambda\in[0,1]$, the point
$(\lambda,\beta_1^{\mathrm h}(\lambda),\beta_2^{\mathrm h}(\lambda))$
does not lie in the walls $\mathfrak W_1\cup\mathfrak W_2$;
\item the moduli spaces $\cM_{y_1}(g,\eta_1)$ and $\cM_{y_2}(g,\eta_2)$
in \eqref{eq:abelian-one} are regular.
\end{enumerate}
\end{proposition}
\begin{proof}
Fix a splitting type $\mathfrak t$. Since $c_{22}(0)=\omega_1$ and $c_{12}(0)=\pm\omega_1$ are
nonzero, each of the two equations in \eqref{eq:walls}, with
$(\lambda,\mathfrak h_1,\mathfrak h_2)=(0,i\eta,\Pi^+_{\mathrm{harm}}F_b^+)$,
determines $\eta$ uniquely. Hence $\mathcal H_{\mathrm{exc}}$ contains at most two
points for each of the countably many splitting types, so it is
countable. For $\eta\notin\mathcal H_{\mathrm{exc}}$, (i) holds at
$\lambda=0$.

At $\lambda=1$, we choose $\beta_1(1),\beta_2(1)$ such that (i) holds
at $\lambda=1$ and (ii) holds. Both conditions hold for generic
$\beta_1(1),\beta_2(1)$.

Between the endpoints, we join
$\beta_1^{\mathrm h},\beta_2^{\mathrm h}$ by a generic smooth path in
$\mathcal H^+_g(X;i\R)^2$, and the nonharmonic parts linearly.
Since $b^+(X)\ge2$, the sets $\mathfrak W_1,\mathfrak W_2$ have
codimension at least two in $[0,1]\times\mathcal H^+_g(X;i\R)^2$,
so a generic path avoids them. For $b^+(X)=1$, they have codimension
one and may separate the endpoints of the deformation. This gives (i).
\end{proof}

We call smooth paths $\beta_1(\lambda),\beta_2(\lambda)$ with
$\beta_i(0)=\beta_i$ and properties (i) and (ii) \emph{wall-avoiding
paths} of type $\mathfrak t$. From now on, we fix wall-avoiding paths
for every splitting type.

\begin{lemma}\label{lem:abelian-deformation}
Let $\beta_1(\lambda),\beta_2(\lambda)$ be wall-avoiding paths of type
$\mathfrak t$. Then the parametrized based moduli space
$\widetilde{\cM}^{\mathrm{ab}}_{[0,1]}(\mathfrak t)$ is compact and
disjoint from the reducible configurations
$\mathcal R_\phi\cup\mathcal R_\psi$.
\end{lemma}
\begin{proof}
By the computation after \eqref{eq:walls}, a solution in $\mathcal R_\phi$ or
$\mathcal R_\psi$ with parameter $\lambda$ gives a point
$(\lambda,\beta_1^{\mathrm h}(\lambda),\beta_2^{\mathrm h}(\lambda))$
of $\mathfrak W_1$ or $\mathfrak W_2$. Since the paths are
wall-avoiding, there is no such solution. It
remains to show that the parametrized based moduli space is compact.

By Lemma~\ref{lem:abelian-spinor-bound}, we have
$|\xi_1|^2+|\xi_2|^2\le C$ on $X$. It is sufficient to bound the connections. After a gauge transformation in $\cG_0$, we may write
\[
 \nabla_i=\nabla_i^{\mathrm{ref}}+h_i+\alpha_i,\qquad
 d^*\alpha_i=0,\qquad \alpha_i\perp\mathcal H^1(X;i\R),
\]
where $h_i$ is harmonic and $[\frac1{2\pi i}h_i]$ lies in a fixed compact
fundamental domain of $H^1(X;\Z)$ in $H^1(X;\R)$. Since $h_i$ is closed,
the equation \eqref{eq:abelian-family} could be written as
\[
 d^+\alpha_i=\sum_jc_{ij}(\lambda)\,q(\xi_j)+\beta_i(\lambda)
 -F_{\nabla_i^{\mathrm{ref}}}^+,\qquad
 D_{\nabla_i^{\mathrm{ref}}}\xi_i=-\rho(h_i+\alpha_i)\xi_i.
\]
Since the forms $h_i$ lie in a compact set, by the standard bootstrapping
argument, for every $k\ge1$ we have
\[
 \|\alpha_i\|_{W^{k,p}}+\|\xi_i\|_{W^{k,p}}\le C_k,
\]
where $C_k$ does not depend on the solution or on $\lambda\in[0,1]$.

Let $(\lambda_\ell,\nabla_{i,\ell},\xi_{i,\ell})$ be a sequence of
solutions in this gauge. After passing to a subsequence, we have
\[
 \lambda_\ell\to\lambda_\infty,\qquad
 h_{i,\ell}\to h_{i,\infty},\qquad
 \alpha_{i,\ell}\to\alpha_{i,\infty},\quad
 \xi_{i,\ell}\to\xi_{i,\infty}\ \text{in }C^\infty,
\]
and the limit is a solution of \eqref{eq:abelian-family} with parameter
$\lambda_\infty$. Since the gauge transformations used lie in $\cG_0$,
the parametrized based moduli space
$\widetilde{\cM}^{\mathrm{ab}}_{[0,1]}(\mathfrak t)$ is compact.
\end{proof}

\section{Thickening, perturbations and the abelian cobordism}\label{sec:finite}
Let $\mathfrak t$ be a splitting type. The $S^1$-fixed solutions of
\eqref{eq:doublet} of type $\mathfrak t$ are the solutions of a system of
$\U(1)\times\U(1)$ Seiberg--Witten equations together with the invariant
cut-down equations. In Section~\ref{sec:deformation}, this system was
deformed, through a compact family parametrized by $\lambda\in[0,1]$,
into two decoupled Seiberg--Witten equations for the line bundles
$\Lambda_1$ and $\Lambda_2$. When the index is zero, we construct finite
oriented sets $M^{\mathrm{ab}}_0$ and $M^{\mathrm{ab}}_1$ of solutions at
$\lambda=0$ and $\lambda=1$, and a compact oriented one-dimensional
cobordism between them, the \emph{abelian cobordism}. At $\lambda=1$, the
solutions lie in the product of two Seiberg--Witten moduli spaces, and
$\#M^{\mathrm{ab}}_1$ is given by Seiberg--Witten invariants. Hence so is
$\#M^{\mathrm{ab}}_0$.

The family need not be transverse. We therefore reduce it to a
finite-dimensional section of a vector bundle over a compact manifold
with corners. The sets $M^{\mathrm{ab}}_\lambda$ are the zero sets of small
transverse perturbations of this section, and the abelian cobordism is
the zero set of a small perturbation over the family. The relative zero
class of the section, pushed forward to the homology of
$(J\times BS^1)\times(J\times BS^1)$, where $J$ is the Picard torus, is
the \emph{fixed-point class} of $\mathfrak t$. It does not depend on
$\lambda$, and at $\lambda=1$ it is the cap product of the Euler class of
the cut-down bundle with the fundamental classes of the two
Seiberg--Witten moduli spaces. The fixed-point classes determine which
splitting types contribute, and the splitting types whose fixed-point
class vanishes are removed by a perturbation of the equations.

\subsection{Thickening of the Kuranishi map}\label{sec:fd-reduction}
Let $\mathcal E^1\subset\mathcal E^0$ be Banach spaces with continuous
inclusion, and let $\mathcal Y$ and $\mathcal X$ be Banach spaces with
$\dim\mathcal X<\infty$. We consider the equations
\begin{equation}\label{eq:abstract-system}
 \mathcal Lv+\mathcal Q(v)=0,\qquad \tau(v)=0,
\end{equation}
where $\mathcal L\colon\mathcal E^1\to\mathcal Y$ is a Fredholm operator,
$\mathcal Q\colon\mathcal E^1\to\mathcal Y$ is the nonlinear term and
$\tau\colon\mathcal E^1\to\mathcal X$ is continuous.

Choose a finite-dimensional subspace $\mathcal F\subset\mathcal Y$ with
$\im\mathcal L+\mathcal F=\mathcal Y$ and a bounded projection
$\Pi_{\mathcal F}\colon\mathcal Y\to\mathcal F$, and set
$\mathcal N:=\ker(1-\Pi_{\mathcal F})\mathcal L$. We assume that there are
a bounded projection $\Pi_{\mathcal N}\colon\mathcal E^0\to\mathcal N$ and a
bounded linear map $G\colon\mathcal Y\to\mathcal E^1$ with
\begin{equation}\label{eq:abstract-inverse}
 (1-\Pi_{\mathcal F})\mathcal LG=1-\Pi_{\mathcal F},\qquad
 G(1-\Pi_{\mathcal F})\mathcal L=1-\Pi_{\mathcal N},\qquad
 G\Pi_{\mathcal F}=0,\qquad \Pi_{\mathcal N}G=0.
\end{equation}

Let $\mathcal Q^{\mathrm{bd}}\colon\mathcal E^0\to\mathcal Y$ be a bounded
Lipschitz map. Choose a finite-dimensional subspace
$\mathcal V\subset\mathcal E^1\cap\ker\Pi_{\mathcal N}$ and a bounded linear
map $G^{\mathrm{fin}}\colon\mathcal Y\to\mathcal V$ with
$G^{\mathrm{fin}}\Pi_{\mathcal F}=0$, and set
\[
 \Theta:=G-G^{\mathrm{fin}},\qquad
 \mathcal W:=\mathcal N\oplus\mathcal V,\qquad
 \|\Theta\|:=\|\Theta\|_{\mathcal Y\to\mathcal E^0}.
\]
We assume that
\begin{equation}\label{eq:abstract-contraction}
 \|\Theta\|\operatorname{Lip}(\mathcal Q^{\mathrm{bd}})<1.
\end{equation}

By \eqref{eq:abstract-contraction}, for every $w\in\mathcal W$, the map
$v\mapsto w-\Theta\mathcal Q^{\mathrm{bd}}(v)$ is a contraction of
$\mathcal E^0$. Its fixed point $v(w)\in\mathcal E^0$ satisfies
\begin{equation}\label{eq:abstract-graph}
 v(w)=w-\Theta\mathcal Q^{\mathrm{bd}}(v(w)).
\end{equation}
Since $w$ and the image of $\Theta$ lie in $\mathcal E^1$, we have
$v(w)\in\mathcal E^1$. Writing $w=w_{\mathcal N}+w_{\mathcal V}$ according
to $\mathcal W=\mathcal N\oplus\mathcal V$, we define the
\emph{thickened Kuranishi map}
$f\colon\mathcal W\to\mathcal V\oplus\mathcal F\oplus\mathcal X$ by
\begin{equation}\label{eq:abstract-thickening}
 f(w):=\Bigl(w_{\mathcal V}+G^{\mathrm{fin}}\mathcal Q^{\mathrm{bd}}(v(w)),\
 \Pi_{\mathcal F}\bigl(\mathcal Lv(w)+\mathcal Q^{\mathrm{bd}}(v(w))\bigr),\
 \tau(v(w))\Bigr).
\end{equation}

\begin{proposition}\label{prop:kuranishi-thickening}
The following hold.
\begin{enumerate}
\item The map $w\mapsto v(w)$ is a bijection from $f^{-1}(0)$ onto the
set of solutions $v\in\mathcal E^1$ of
\[
 \mathcal Lv+\mathcal Q^{\mathrm{bd}}(v)=0,\qquad \tau(v)=0,
\]
with inverse $v\mapsto v+\Theta\mathcal Q^{\mathrm{bd}}(v)$. If such a
solution $v$ satisfies $\mathcal Q^{\mathrm{bd}}(v)=\mathcal Q(v)$, it is
also a solution of \eqref{eq:abstract-system}.
\item The thickened Kuranishi map $f$ is continuous. If
$\mathcal Q^{\mathrm{bd}}\colon\mathcal E^0\to\mathcal Y$ and $\tau$ are
smooth in a neighborhood of $v(w)$, then $f$ is smooth in a neighborhood
of $w$.
\end{enumerate}
\end{proposition}
\begin{proof}
For (i), let $v\in\mathcal E^1$ satisfy
$\mathcal Lv+\mathcal Q^{\mathrm{bd}}(v)=0$ and $\tau(v)=0$. By
\eqref{eq:abstract-inverse}, we have
$G\mathcal L=G(1-\Pi_{\mathcal F})\mathcal L=1-\Pi_{\mathcal N}$, so applying
$G$ to the first equation gives
$v=\Pi_{\mathcal N}v-G\mathcal Q^{\mathrm{bd}}(v)$. Hence
\[
 w:=v+\Theta\mathcal Q^{\mathrm{bd}}(v)
 =\Pi_{\mathcal N}v-G^{\mathrm{fin}}\mathcal Q^{\mathrm{bd}}(v)\in\mathcal W.
\]
By uniqueness in \eqref{eq:abstract-graph}, we have $v=v(w)$. Since
$w_{\mathcal V}=-G^{\mathrm{fin}}\mathcal Q^{\mathrm{bd}}(v)$, the first
component of $f(w)$ vanishes, and the other two components vanish since
$v$ is a solution of these equations.

Conversely, suppose that $f(w)=0$. The first component of $f(w)$ and
\eqref{eq:abstract-graph} give
$v(w)=w_{\mathcal N}-G\mathcal Q^{\mathrm{bd}}(v(w))$. Applying
$(1-\Pi_{\mathcal F})\mathcal L$, and using \eqref{eq:abstract-inverse} and
$(1-\Pi_{\mathcal F})\mathcal Lw_{\mathcal N}=0$, we obtain
\[
 (1-\Pi_{\mathcal F})\bigl(\mathcal Lv(w)+\mathcal Q^{\mathrm{bd}}(v(w))\bigr)=0.
\]
The second component of $f(w)$ is
$\Pi_{\mathcal F}\bigl(\mathcal Lv(w)+\mathcal Q^{\mathrm{bd}}(v(w))\bigr)=0$,
and the third is $\tau(v(w))=0$. Hence
\[
 \mathcal Lv(w)+\mathcal Q^{\mathrm{bd}}(v(w))=0,\qquad \tau(v(w))=0.
\]
The two constructions are inverse to each other. This proves (i).

For (ii), by the contraction mapping theorem and \eqref{eq:abstract-contraction}, the fixed point $v(w)$ depends continuously on $w$ in $\mathcal E^0$. The boundedness of $\Theta\colon\mathcal Y\to\mathcal E^1$ shows that $v(w)$ also depends continuously on $w$ in $\mathcal E^1$.

If $\mathcal Q^{\mathrm{bd}}$ is smooth near $v(w)$, then by
\eqref{eq:abstract-contraction}, the operator
$1+\Theta\,d\mathcal Q^{\mathrm{bd}}(v(w))$ is invertible on
$\mathcal E^0$. By the implicit
function theorem, $v(w)$ is smooth near $w$ in $\mathcal E^0$. The
fixed-point equation then shows that it is also smooth in $\mathcal E^1$.
Since $\tau$ is
smooth, (ii) follows from \eqref{eq:abstract-thickening}.
\end{proof}

Let the data above depend continuously on a parameter in a compact
space, with \eqref{eq:abstract-contraction} holding uniformly. Then
$v(w)$ and $f$ depend continuously on the parameter, and smoothly where
the data do, and Proposition~\ref{prop:kuranishi-thickening} holds at
each parameter. If a compact group acts linearly on $\mathcal E^0$,
$\mathcal E^1$, $\mathcal Y$ and $\mathcal X$ and all the data are
equivariant, then $v(w)$ and $f$ are equivariant by uniqueness in
\eqref{eq:abstract-graph}.

Suppose now that the parameter $s$ varies in a manifold $P$ and that the
data depend smoothly on $s$, so that $\mathcal W=\mathcal N\oplus\mathcal V$
is a vector bundle over $P$. Then the maps $f_s$ form a section $f$ of
$\mathcal V\oplus\mathcal F\oplus\mathcal X$ over the total space of
$\mathcal W$.

\begin{lemma}\label{lem:thickening-family}
Let $(s,v)$ be a solution of
$\mathcal L_sv+\mathcal Q^{\mathrm{bd}}_s(v)=0$, $\tau_s(v)=0$ such that
$\mathcal Q^{\mathrm{bd}}$ and $\tau$ are smooth in a neighborhood of
$(s,v)$. Set $w:=v+\Theta_s\mathcal Q^{\mathrm{bd}}_s(v)$. Then $df(s,w)$
is surjective if and only if the differential of
\[
 (s,v)\longmapsto\bigl(\mathcal L_sv+\mathcal Q^{\mathrm{bd}}_s(v),\
 \tau_s(v)\bigr)
\]
at $(s,v)$ is surjective. The determinant lines of these two operators
are canonically isomorphic, up to a sign depending only on the ordering
conventions.
\end{lemma}
The proof is given in Appendix~\ref{sec:app-linearization}.

\subsection{Reduction of the deformation family}\label{sec:fd-family}
The deformation family is parametrized by $Y:=J\times J\times[0,1]$.
For objects depending on $(s,\lambda)\in Y$, we write only the
subscript $s$.

Let $\Lambda_1=R\otimes L$ and $\Lambda_2=R^{\pm1}\otimes B$ be the line
bundles of type $\mathfrak t$, with the reference connections
$\nabla_i^{\mathrm{ref}}$. Let $\Lambda_J\to X\times J$ be the
Poincar\'e line bundle normalized at $x_0$, with its universal
connection, and set
\[
 \Lambda_{i,s}:=\Lambda_i\otimes\Lambda_J|_{X\times\{s_i\}},
 \qquad s=(s_1,s_2)\in J\times J,\quad i=1,2.
\]
Since $\Lambda_J|_{X\times\{s_i\}}$ is topologically trivial, we have
$\Lambda_{i,s}\cong\Lambda_i$. Let $\nabla_{i,s}$ be the connection on
$\Lambda_{i,s}$ induced by $\nabla_i^{\mathrm{ref}}$ and the universal
connection. Each $\cG_0$-equivalence class of configurations of the
deformation family \eqref{eq:abelian-family} is represented by a unique
pair $(s,v)$ with
\[
 \nabla_i=\nabla_{i,s}+\alpha_i,\qquad
 v=(\alpha_1,\alpha_2,\xi_1,\xi_2),
\]
where $s\in J\times J$ is the pair of harmonic parts,
$\alpha_i\in\Omega^1(X;i\R)$ is coexact and
$\xi_i\in\Gamma(S^+\otimes\Lambda_{i,s})$. The residual gauge group
$S^1\times S^1$ acts by constant gauge transformations.

Recall that $p>4$. Let $\mathcal E^{1,p}$ and $\mathcal Y^p$ be the bundles
over $J\times J$ with fibers
\[
 \begin{aligned}
 \mathcal E_s^{1,p}
 &:=W^{1,p}_{\mathrm{coex}}(i\Lambda^1)^2
   \oplus W^{1,p}(S^+\otimes\Lambda_{1,s})
   \oplus W^{1,p}(S^+\otimes\Lambda_{2,s}),\\
 \mathcal Y_s^p
 &:=L^p(i\Lambda^+)^2
   \oplus L^p(S^-\otimes\Lambda_{1,s})
   \oplus L^p(S^-\otimes\Lambda_{2,s}),
 \end{aligned}
\]
where $W^{1,p}_{\mathrm{coex}}$ denotes coexact one-forms of class
$W^{1,p}$. The summands $W_{\mathrm{coex}}^{1,p}(i\Lambda^1)^2$ and
$L^p(i\Lambda^+)^2$ are called the \emph{real blocks}, and the remaining
summands are called the \emph{spinor blocks}. For
$v=(\alpha_1,\alpha_2,\xi_1,\xi_2)$, set
\[
 \|v\|_0:=\max\bigl\{\|\alpha_1\|_\infty,\|\alpha_2\|_\infty,
 \|\xi_1\|_\infty,\|\xi_2\|_\infty\bigr\},
\]
and let $\mathcal E_s^0$ be the completion of the smooth elements of
$\mathcal E_s^{1,p}$ in $\|\cdot\|_0$. Orthogonal complements and
projections are taken in $L^2$.

Let $\tau_s$ be the map of the invariant cut-down equations $\tau^\mp=0$
of type $\mathfrak t$ in the coordinates $(s,v)$, and let $\mathcal X$
be its target bundle. The complex rank of $\mathcal X$ is $2n$ for sign
$+$ and $2n-1$ for sign $-$. We assume that $(s,v)\mapsto\tau_s(v)$ is
smooth on $\mathcal E^{1,p}$. Since the cut-down sections are defined
only on irreducible configurations, this is a genuine assumption for
nonzero cut-down sections. In Section~\ref{sec:assembly}, we take
$\tau^\pm\equiv0$, and then $\tau_s\equiv0$ is smooth on both
$\mathcal E^{1,p}$ and $\mathcal E^0$.

For $v=(\alpha_1,\alpha_2,\xi_1,\xi_2)$, define
\[
\begin{aligned}
\mathcal L_s v
&:=\bigl(
d^+\alpha_1,\ d^+\alpha_2,\
D_{\nabla_{1,s}}\xi_1,\ D_{\nabla_{2,s}}\xi_2
\bigr),\\
\mathcal Q_s(v)
&:=\Bigl(
F^+_{\nabla_{1,s}}-\sum_jc_{1j}(\lambda)q(\xi_j)-\beta_1(\lambda),\
F^+_{\nabla_{2,s}}-\sum_jc_{2j}(\lambda)q(\xi_j)-\beta_2(\lambda),\\
&\hspace{5em}
\rho(\alpha_1)\xi_1,\ \rho(\alpha_2)\xi_2
\Bigr).
\end{aligned}
\]
The deformation family \eqref{eq:abelian-family} together with the
invariant cut-down equations is
\begin{equation}\label{eq:abstract-equation}
 \mathcal L_sv+\mathcal Q_s(v)=0,\qquad \tau_s(v)=0.
\end{equation}
The spinor blocks of $\mathcal L_s$ are complex linear. The map
$\mathcal Q_s$ is a polynomial of degree at most two in $v$, and it has
the following properties.
\begin{enumerate}
\item[(Q1)] $\mathcal Q_s\colon\mathcal E_s^0\to\mathcal Y_s^p$ is smooth
near the zero set of \eqref{eq:abstract-equation}.
\item[(Q2)] For every $R>0$, there is a bounded Lipschitz map
$\mathcal E_s^0\to\mathcal Y_s^p$, equivariant under $S^1\times S^1$, that
agrees with $\mathcal Q_s$ on $\{\|v\|_0\le R\}$. These maps form a
continuous family in $(s,\lambda)$, with uniform bounds.
\end{enumerate}
For (Q2), let $\pi_R(v):=Rv/\max\{R,\|v\|_0\}$. The retraction $\pi_R$
is equivariant and $2$-Lipschitz, and $\mathcal Q_s$ is bounded and
Lipschitz on $\{\|v\|_0\le R\}$, uniformly over $Y$. Hence
$\mathcal Q_s\circ\pi_R$ is the required map.

\begin{lemma}\label{lem:stabilization}
There is a smooth subbundle $\mathcal F\subset\mathcal Y^p$ of finite
rank, whose fibers consist of smooth sections on $X$ and whose real
block is $\mathcal H^+_g(X;i\R)^2$, with the following properties. Let
$\Pi_{\mathcal F}$ be the $L^2$-orthogonal projection onto $\mathcal F$.
\begin{enumerate}
\item $\im\mathcal L_s+\mathcal F_s=\mathcal Y_s^p$ for every $s\in J\times J$.
\item The spaces $\mathcal N_s:=\ker(1-\Pi_{\mathcal F})\mathcal L_s$ form a
smooth vector bundle $\mathcal N$ of finite rank that splits along the
blocks and whose fibers consist of smooth sections on $X$. The
projection $\Pi_{\mathcal N}$ extends to a bounded projection on
$\mathcal E_s^0$, uniformly in $s$.
\item The restriction of $(1-\Pi_{\mathcal F})\mathcal L_s$ to
$\mathcal N_s^\perp\cap\mathcal E_s^{1,p}$ is invertible onto
$\mathcal F_s^\perp\cap\mathcal Y_s^p$. The maps
\[
 G_s:=\bigl((1-\Pi_{\mathcal F})\mathcal L_s|_{\mathcal N_s^\perp\cap\mathcal E_s^{1,p}}\bigr)^{-1}(1-\Pi_{\mathcal F})
 \colon\mathcal Y_s^p\longrightarrow\mathcal N_s^\perp\cap\mathcal E_s^{1,p}
\]
depend smoothly on $s$, are uniformly bounded from $L^p$ to $W^{1,p}$,
and satisfy
\begin{equation}\label{eq:inverse}
 (1-\Pi_{\mathcal F})\mathcal L_sG_s=1-\Pi_{\mathcal F},\qquad
 G_s(1-\Pi_{\mathcal F})\mathcal L_s=1-\Pi_{\mathcal N},\qquad
 G_s\Pi_{\mathcal F}=0,\qquad \Pi_{\mathcal N}G_s=0.
\end{equation}
\end{enumerate}
\end{lemma}
\begin{proof}
On the real block, $\mathcal L_s=d^+\oplus d^+$, whose image is the
$L^2$-orthogonal complement of $\mathcal H^+_g(X;i\R)^2$. On the $i$-th
spinor block, $\mathcal L_s$ is the Dirac operator $D_{\nabla_{i,s}}$.
Since $J\times J$ is compact, there are smooth families
$\varphi_{i,1}(s),\dots,\varphi_{i,M}(s)$ of smooth sections of
$S^-\otimes\Lambda_{i,s}$ such that
\[
 \im D_{\nabla_{i,s}}
 +\operatorname{span}_\C\{\varphi_{i,1}(s),\dots,\varphi_{i,M}(s)\}
 =L^p(S^-\otimes\Lambda_{i,s}),\qquad s\in J\times J.
\]
By Lemma~\ref{lem:independent}, after a small perturbation, these
sections are also linearly independent over $\C$ for every $s$. We define
$\mathcal F$ to have real block $\mathcal H^+_g(X;i\R)^2$ and $i$-th
spinor block $\operatorname{span}_\C\{\varphi_{i,k}(s)\}_k$. This proves
(i).

By (i), $(1-\Pi_{\mathcal F})\mathcal L_s$ is a smooth family of Fredholm
operators onto $\mathcal F_s^\perp\cap\mathcal Y_s^p$, and it preserves
the blocks. Hence (ii) and (iii) follow from the standard properties of
surjective Fredholm families. By elliptic regularity, the fibers of
$\mathcal N$ consist of smooth sections, so $\Pi_{\mathcal N}$ extends to
a bounded projection on $\mathcal E_s^0$.
\end{proof}

Fix the bundles $\mathcal F$ and $\mathcal N$, and the maps $G_s$, as in
Lemma~\ref{lem:stabilization}. By Lemma~\ref{lem:abelian-deformation},
the solutions of $\mathcal L_sv+\mathcal Q_s(v)=0$ over $Y$ form a
compact set $\widehat{\mathcal K}^{\mathrm{ab}}$ disjoint from the
reducible configurations $\mathcal R_\phi\cup\mathcal R_\psi$. Since
$\tau_s$ is continuous on $\mathcal E^{1,p}$, the solutions of
\eqref{eq:abstract-equation} over $Y$ form a closed subset of
$\widehat{\mathcal K}^{\mathrm{ab}}$, which is also compact. Hence we can
choose $R_0>2$ such that every $v\in\widehat{\mathcal K}^{\mathrm{ab}}$
satisfies $\|v\|_0<R_0-2$. By (Q2) with $R=R_0+3$, there is a
bounded Lipschitz map
\[
 \mathcal Q_s^{\mathrm{bd}}\colon\mathcal E_s^0\longrightarrow\mathcal Y_s^p
\]
that is equivariant under $S^1\times S^1$, agrees with $\mathcal Q_s$
on $\{\|v\|_0\le R_0+3\}$, and has bounds uniform over $Y$.

\begin{proposition}\label{prop:Gfin}
For every $\delta>0$, there are a smooth subbundle
$\mathcal V\subset\mathcal N^\perp$ of constant finite rank, whose fibers
consist of smooth sections on $X$, and a smooth family of maps
$G_s^{\mathrm{fin}}\colon\mathcal Y_s^p\to\mathcal V_s$ over $Y$, with the
following properties.
\begin{enumerate}
\item $G_s^{\mathrm{fin}}\Pi_{\mathcal F}=0$.
\item The bundle $\mathcal V$ splits along the real and spinor blocks,
    and its spinor blocks are complex subbundles. The maps
    $G_s^{\mathrm{fin}}$ preserve the blocks. They are real linear on
    the real block and complex linear on the spinor blocks.
\item $\sup_Y\|G_s-G_s^{\mathrm{fin}}\|_{L^p\to C^0}<\delta$.
\end{enumerate}
\end{proposition}
The proof of Proposition~\ref{prop:Gfin} is given in
Appendix~\ref{sec:app-Gfin}.

Choose $\delta>0$ with
\[
 \delta\sup_Y\operatorname{Lip}(\mathcal Q_s^{\mathrm{bd}})<\tfrac12,
 \qquad
 \delta\sup_{Y,v}\|\mathcal Q_s^{\mathrm{bd}}(v)\|_{L^p}<1,
\]
let $\mathcal V$ and $G^{\mathrm{fin}}_s$ be as in
Proposition~\ref{prop:Gfin} for this $\delta$, and set
\[
 \Theta_s:=G_s-G_s^{\mathrm{fin}},\qquad
 \mathcal W:=\mathcal N\oplus\mathcal V,\qquad
 \|\Theta_s\|:=\|\Theta_s\|_{L^p\to C^0}.
\]
Since $\|\Theta_s\|<\delta$, we conclude, uniformly over $Y$,
\begin{equation}\label{eq:contraction-small}
 \|\Theta_s\|\operatorname{Lip}(\mathcal Q_s^{\mathrm{bd}})<\tfrac12,\qquad
 \|\Theta_s\|\sup_v\|\mathcal Q_s^{\mathrm{bd}}(v)\|_{L^p}<1.
\end{equation}
Hence, for each $w\in\mathcal W_s$, the map
$v\mapsto w-\Theta_s\mathcal Q_s^{\mathrm{bd}}(v)$ is a contraction, and its
fixed point $v_s(w)\in\mathcal E_s^{1,p}$ satisfies
\begin{equation}\label{eq:graph}
 v_s(w)=w-\Theta_s\mathcal Q_s^{\mathrm{bd}}\bigl(v_s(w)\bigr),\qquad
 \|v_s(w)-w\|_0<1.
\end{equation}

Using the construction of Section~\ref{sec:fd-reduction} with
$\mathcal E^1:=\mathcal E_s^{1,p}$, $\mathcal E^0:=\mathcal E_s^0$ and
$\mathcal Y:=\mathcal Y_s^p$, we obtain the thickened Kuranishi map $f_s$
of \eqref{eq:abstract-thickening}. It is a continuous section of
$\mathcal V\oplus\mathcal F\oplus\mathcal X$ over $\mathcal W$. By
Proposition~\ref{prop:Gfin}~(ii), $\Theta_s$ is equivariant under
$S^1\times S^1$, and hence so are $v_s$ and $f_s$.

By Proposition~\ref{prop:kuranishi-thickening}, the map $w\mapsto v_s(w)$ is a bijection from the zeros of $f_s$ onto the solutions of
\[
 \mathcal L_sv+\mathcal Q_s^{\mathrm{bd}}(v)=0,\qquad \tau_s(v)=0.
\]
Its inverse is
\[
 \Phi_s(v):=v+\Theta_s\mathcal Q_s^{\mathrm{bd}}(v),\qquad v\in\mathcal E^0_s.
\]
Every solution of \eqref{eq:abstract-equation} satisfies $\|v\|_0<R_0-2$. Since $\mathcal Q_s^{\mathrm{bd}}=\mathcal Q_s$ on $\{\|v\|_0<R_0+3\}$, the solutions of \eqref{eq:abstract-equation} are exactly the solutions of these equations with $\|v\|_0<R_0+3$.

Let $(s_0,v_0)$ be a solution of \eqref{eq:abstract-equation} such that the map $(s,v)\mapsto\tau_s(v)$ is smooth in a neighborhood of $(s_0,v_0)$.
We say that \eqref{eq:abstract-equation} is
\emph{transverse} at $(s_0,v_0)$ with $\tau$ if the differential of
\[
 (s,v)\longmapsto\bigl(\mathcal L_sv+\mathcal Q_s(v),\ \tau_s(v)\bigr)
\]
at $(s_0,v_0)$ is surjective.

The parameter \(s\in J\times J\) records the harmonic parts of the two connections. By (Q1) and Lemma~\ref{lem:thickening-family}, applied with parameter space \(P=J\times J\), the system is transverse at \((s_0,v_0)\) with $\tau$ if and only if the total differential of \(f\) is surjective at \((s_0,\Phi_{s_0}(v_0))\). The determinant lines of the two differentials are identified up to a sign depending only on the ordering conventions.

\subsection{The fixed-point class}\label{sec:zero-classes}\label{sec:fixed-point-class}
Recall the decomposition of \(\mathcal E_s^{1,p}\) into the real block and the two spinor blocks in Section~\ref{sec:fd-family}. This decomposition induces a decomposition of its \(C^0\)-completion \(\mathcal E_s^0\). Thus, every $u\in\mathcal E_s^0$ can be written as
 \[u=(u_0,u_1,u_2), \] where \(u_0\) is the real block and \(u_1,u_2\) are the spinor blocks.
 
\begin{lemma}\label{lem:spinor-blocks}
In the setting of Section~\ref{sec:fd-family}, the following statements hold for $i\in\{1,2\}$.
\begin{enumerate}
\item If $v\in\mathcal E_s^0$ and $v_i=0$, then $\Phi_s(v)_i=0$.
\item For $w\in\mathcal W_s$, we have $w_i=0$ if and only if
$v_s(w)_i=0$.
\end{enumerate}
\end{lemma}

\begin{proof}
Let $S^1_i\subset S^1\times S^1$ be the $S^1$ factor acting on the
$i$-th spinor block. Then $u_i=0$ if and only if $u$ is fixed by $S^1_i$.
Since $\Theta_s$ and $\mathcal Q_s^{\mathrm{bd}}$ are equivariant,
$\Phi_s$ commutes with $S^1_i$, which proves (i).

Since $\Phi_s(v_s(w))=w$, (i) shows that $v_s(w)_i=0$ implies $w_i=0$.
Conversely, if $w_i=0$, then $w$ is fixed by $S^1_i$. By equivariance,
$g\cdot v_s(w)$ is also a fixed point of
$v\mapsto w-\Theta_s\mathcal Q_s^{\mathrm{bd}}(v)$ for $g\in S^1_i$. By
uniqueness, $g\cdot v_s(w)=v_s(w)$, so $v_s(w)_i=0$. This proves (ii).
\end{proof}

Let $\mathcal K^{\mathrm{ab}}\subset\widehat{\mathcal K}^{\mathrm{ab}}$ be
the set of solutions of \eqref{eq:abstract-equation} over $Y$, and set
\[
 \widehat{\mathcal K}^{\mathrm{ab}}_{\mathcal W}
 :=\bigl\{\Phi_s(v): v\in\widehat{\mathcal K}^{\mathrm{ab}}\bigr\},\qquad
 \mathcal K^{\mathrm{ab}}_{\mathcal W}
 :=\bigl\{\Phi_s(v): v\in\mathcal K^{\mathrm{ab}}\bigr\}.
\]
Every $v\in\widehat{\mathcal K}^{\mathrm{ab}}$ satisfies $\|v\|_0<R_0-2$,
so $\mathcal Q_s^{\mathrm{bd}}=\mathcal Q_s$ near $v$. By
Proposition~\ref{prop:kuranishi-thickening} with $\mathcal X=0$, we have
$\widehat{\mathcal K}^{\mathrm{ab}}_{\mathcal W}\subset\mathcal W$. By
Proposition~\ref{prop:kuranishi-thickening}, every point of
$\mathcal K_{\mathcal W}^{\mathrm{ab}}$ is a zero of $f_s$. The set
$\widehat{\mathcal K}^{\mathrm{ab}}_{\mathcal W}$ is compact, since it is
the continuous image of the compact set
$\widehat{\mathcal K}^{\mathrm{ab}}$. By \eqref{eq:contraction-small}, we
have $\|\Phi_s(v)-v\|_0<1$, so every
$w\in\widehat{\mathcal K}^{\mathrm{ab}}_{\mathcal W}$ satisfies
$\|w\|_0<R_0-1$.

Since $\widehat{\mathcal K}^{\mathrm{ab}}$ is disjoint from
$\mathcal R_\phi\cup\mathcal R_\psi$, both spinor blocks of every
$v\in\widehat{\mathcal K}^{\mathrm{ab}}$ are nonzero. Since
$v=v_s(\Phi_s(v))$, Lemma~\ref{lem:spinor-blocks} shows that both spinor
blocks of $\Phi_s(v)$ are nonzero. By compactness of
$\widehat{\mathcal K}^{\mathrm{ab}}_{\mathcal W}$, there is $c>0$ such that
both spinor blocks $w_1,w_2$ of every
$w\in\widehat{\mathcal K}^{\mathrm{ab}}_{\mathcal W}$ satisfy
$\|w_1\|_0,\|w_2\|_0\ge c$.

By Lemma~\ref{lem:stabilization} and Proposition~\ref{prop:Gfin},
the bundle $\mathcal W$ splits along the real and spinor blocks. Fix $0<\delta_r<1/(R_0+1)$.

By smoothing $\|\cdot\|_0$ on a unit sphere bundle of each block and
averaging over $S^1\times S^1$, we obtain functions $r_i$, $i=0,1,2$, on
the three blocks of $\mathcal W$ that are invariant under
$S^1\times S^1$, positively homogeneous of degree one along the fibers,
smooth away from the zero section and uniformly Lipschitz on the fibers,
such that, uniformly over $Y$,
\[
 (1-\delta_r)\|w_i\|_0\le r_i(w_i)\le(1+\delta_r)\|w_i\|_0,
 \qquad i=0,1,2.
\]

For $i=1,2$, choose $0<\underline r_i<\min\{R_0,(1-\delta_r)c\}$. Over
$J\times J\times\{\lambda\}$, define
\[
 \mathbb A'_\lambda:=\bigl\{w\in\mathcal W:
 r_0(w_0)\le R_0,\quad
 \underline r_i\le r_i(w_i)\le R_0,\ i=1,2\bigr\}.
\]
On $\widehat{\mathcal K}^{\mathrm{ab}}_{\mathcal W}$, we have $\|w\|_0<R_0-1$ and
$\|w_1\|_0,\|w_2\|_0\ge c$. By the choice of $\delta_r$, we obtain
\[
 r_i(w_i)<(1+\delta_r)(R_0-1)<R_0,\quad i=0,1,2,\qquad
 r_i(w_i)\ge(1-\delta_r)c>\underline r_i,\quad i=1,2.
\]
Hence the fiber of $\widehat{\mathcal K}^{\mathrm{ab}}_{\mathcal W}$ over
$\lambda$ lies in the interior of $\mathbb A'_\lambda$. Every
$w\in\mathbb A'_\lambda$ satisfies
\[
 \|w\|_0=\max_i\|w_i\|_0\le\frac{R_0}{1-\delta_r}<R_0+1.
\]
Since each $r_i$ is positively homogeneous of degree one, its positive
level sets are smooth, and the conditions on $r_0,r_1,r_2$ involve
different blocks. Hence $\mathbb A'_\lambda$ is a compact manifold with
corners, invariant under $S^1\times S^1$. For the
following lemma, fix $\lambda$ and write $\mathbb A':=\mathbb A'_\lambda$.

\begin{lemma}\label{lem:boundary}
The zero set of the thickened Kuranishi map $f_s$ in $\mathbb A'$ is the
fiber of $\mathcal K^{\mathrm{ab}}_{\mathcal W}$ over $\lambda$. In
particular, $f_s$ has no zero on $\partial\mathbb A'$.
\end{lemma}
\begin{proof}
Let $w\in\mathbb A'$ be a zero of $f_s$, and set $v:=v_s(w)$. By
\eqref{eq:graph} and $\|w\|_0<R_0+1$, we have
\[
 \|v\|_0<\|w\|_0+1<R_0+2,
\]
so $\mathcal Q^{\mathrm{bd}}_s=\mathcal Q_s$ near $v$. By
Proposition~\ref{prop:kuranishi-thickening}, $v$ is a solution of
\eqref{eq:abstract-equation}, and hence
$w=\Phi_s(v)\in\mathcal K^{\mathrm{ab}}_{\mathcal W}$. Conversely, every
point of the fiber of $\mathcal K^{\mathrm{ab}}_{\mathcal W}$ over
$\lambda$ is a zero of $f_s$ and lies in the interior of $\mathbb A'$.
\end{proof}

Since $\underline r_1,\underline r_2>0$, both spinor blocks are nonzero
on $\mathbb A'$. Hence $S^1\times S^1$ acts freely on $\mathbb A'$, and
the quotient $\mathbb A:=\mathbb A'/(S^1\times S^1)$ is a compact
manifold with corners. Define
\[
 j=(j^J,j^B)\colon\mathbb A\longrightarrow(J\times J)\times
 \bigl(BS^1\times BS^1\bigr)=(J\times BS^1)\times(J\times BS^1),
\]
where $j^J$ records the base point $s\in J\times J$, and $j^B$
classifies the two circle factors of the principal
$S^1\times S^1$-bundle $\mathbb A'\to\mathbb A$. Let
\[
 \mathcal Z:=(\mathcal V\oplus\mathcal F\oplus\mathcal X)|_{\mathbb A'}
 /(S^1\times S^1)\longrightarrow\mathbb A,
\]
and let $f$ be the section of $\mathcal Z$ induced by $f_s$. By
Lemma~\ref{lem:boundary}, $f$ has no zero on $\partial\mathbb A$.

Choose an orientation of the real block of $\mathcal V$. This choice,
the orientation of $J\times J$ and the complex orientations of the
spinor blocks orient $\mathbb A$. We orient $\mathcal Z$ by the chosen
orientation of the real block of $\mathcal V$, the orientation of
$\mathcal H^+_g(X;i\R)^2$ determined by the homology orientation and the
complex orientations of the remaining summands, multiplied by the sign
in Lemma~\ref{lem:thickening-family}. With this convention, the
isomorphism of determinant lines in Lemma~\ref{lem:thickening-family}
preserves the orientations at the zeros of $f$.

\begin{lemma}\label{lem:Q}
The map
\[
 j_*\colon H_*(\mathbb A;\Q)\longrightarrow
 H_*\bigl((J\times BS^1)\times(J\times BS^1);\Q\bigr)
\]
is injective.
\end{lemma}
\begin{proof}
Fiberwise, $\mathbb A'$ is the product of a disk in the real block and an
annulus in each spinor block $\mathcal W_i$ of $\mathcal W$. Retracting the
disk to its center and each annulus to a sphere, equivariantly under
$S^1\times S^1$, we obtain a homotopy equivalence
\[
 \mathbb A\simeq
 \mathbb P(\mathcal W_1)\times_{J\times J}\mathbb P(\mathcal W_2).
\]
By the projective bundle theorem, $H^*(\mathbb A;\Q)$ is generated by the
classes pulled back from $J\times J$ and by the hyperplane classes of the
two projective bundles. The classes from $J\times J$ are pullbacks under
$j^J$, and the hyperplane classes are pullbacks under $j^B$, up to sign.
Therefore $j^*$ is surjective, and $j_*$ is injective.
\end{proof}

\begin{definition}\label{def:fixed-point-class}
Let $e(\mathcal Z,f|_{\partial\mathbb A})\in
H^{\rank_\R\mathcal Z}(\mathbb A,\partial\mathbb A;\Z)$ be the Euler
class of $\mathcal Z$ relative to $f$. The \emph{relative zero class} of $f$ is
\[
 \mathfrak z(f):=e(\mathcal Z,f|_{\partial\mathbb A})\cap[\mathbb A,\partial\mathbb A]
 \in H_{\dim\mathbb A-\rank_\R\mathcal Z}(\mathbb A;\Z).
\]
Write $f_\lambda$ for the section $f$ at the parameter $\lambda$, and
set $f_{\mathfrak t}:=f_0$. The \emph{fixed-point class} of type
$\mathfrak t$ is
\[
 j_*\mathfrak z(f_{\mathfrak t})\in
 H_*\bigl((J\times BS^1)\times(J\times BS^1);\Z\bigr).
\]
\end{definition}

The relative zero class $\mathfrak z(f)$ does not depend on the
orientation of the real block of $\mathcal V$, since changing it
reverses both $[\mathbb A,\partial\mathbb A]$ and
$e(\mathcal Z,f|_{\partial\mathbb A})$.

By Theorem~\ref{prop:abelian-cobordism}, the fixed-point class does not
depend on the choices made in Sections~\ref{sec:fd-family}
and~\ref{sec:zero-classes}.

Choose a small section $h_\lambda$ of $\mathcal Z$, supported in the
interior of $\mathbb A$, such that $f_\lambda+h_\lambda$ is transverse to
zero. Its zero set is a compact oriented manifold representing
$\mathfrak z(f_\lambda)$. If $\dim\mathbb A=\rank_\R\mathcal Z$, we set
\begin{definition}\label{def:Mab}
\[
 M^{\mathrm{ab}}_\lambda(\mathfrak t):=(f_\lambda+h_\lambda)^{-1}(0)
\]
\end{definition}
This is a finite oriented set, and
$\#M^{\mathrm{ab}}_\lambda(\mathfrak t)=\deg\mathfrak z(f_\lambda)$.

\subsection{The abelian cobordism}\label{sec:abelian-cobordism}
For integers $q>0$ and $k\ge0$, we introduce auxiliary variables
$\zeta\in\C$ and $\vartheta\in\R^k$ and the \emph{auxiliary equations}
\begin{equation}\label{eq:auxiliary}
 \zeta^q-1=0,\qquad \vartheta=0,
\end{equation}
which are used in Section~\ref{sec:elimination}. We give the domain and
the target $\C\times\R^k$ of \eqref{eq:auxiliary} their standard product
orientations, and closed disks in $\C$ and $\R^k$ the induced
orientations.

A \emph{perturbation} of \eqref{eq:abstract-equation} is a triple
$\mathfrak p=(\mathfrak p^{\mathrm{field}},\mathfrak p^{\mathrm{cut}},\mathfrak p^{\mathrm{aux}})$
of maps
\[
 \mathfrak p^{\mathrm{field}}\colon\mathcal E_s^0\times\C\times\R^k\to\mathcal Y_s^p,\qquad
 \mathfrak p^{\mathrm{cut}}\colon\mathcal E_s^0\times\C\times\R^k\to\mathcal X_s,\qquad
 \mathfrak p^{\mathrm{aux}}\colon\mathcal E_s^0\times\C\times\R^k\to\C\times\R^k,
\]
for $(s,\lambda)\in Y$. The perturbed system is
\begin{equation}\label{eq:perturbed-system}
 \mathcal L_sv+\mathcal Q_s(v)=\mathfrak p^{\mathrm{field}},\qquad
 \tau_s(v)=\mathfrak p^{\mathrm{cut}},\qquad
 (\zeta^q-1,\vartheta)=\mathfrak p^{\mathrm{aux}},
\end{equation}
where each component of $\mathfrak p$ is evaluated at
$(v,\zeta,\vartheta)$. 
If $\mathfrak p^{\mathrm{field}}$ is equivariant under $S^1\times S^1$ and
Lipschitz on $C^0$-bounded sets, then
$\mathcal Q_s-\mathfrak p^{\mathrm{field}}$ satisfies (Q2). If
$\mathfrak p^{\mathrm{field}}$ is smooth, then
$\mathcal Q_s-\mathfrak p^{\mathrm{field}}$ satisfies (Q1).

We call a continuous family of perturbed systems
\eqref{eq:perturbed-system}, $r\in[0,1]$, \emph{admissible} if
$\mathfrak p^{\mathrm{field}}$, $\mathfrak p^{\mathrm{cut}}$ and
$\mathfrak p^{\mathrm{aux}}$ are equivariant under $S^1\times S^1$,
$\mathcal Q_s-\mathfrak p^{\mathrm{field}}$ satisfies (Q2), and the
solutions of $\mathcal L_sv+\mathcal Q_s(v)=\mathfrak p^{\mathrm{field}}$
form a compact set disjoint from $\mathcal R_\phi\cup\mathcal R_\psi$.
Here $S^1\times S^1$ acts trivially on $\C\times\R^k$. The auxiliary
equations \eqref{eq:auxiliary} may be adjoined, with $(\zeta,\vartheta)$
restricted to closed disks $D_\C\subset\C$ and $D_\R^k\subset\R^k$ such
that no solution of \eqref{eq:perturbed-system} has $(\zeta,\vartheta)$
on the boundary of $D_\C\times D_\R^k$. In this case, we replace
$\mathbb A$ by $\mathbb A\times D_\C\times D_\R^k$, $\mathcal Z$ by
$\mathcal Z\oplus(\C\times\R^k)$, and $j$ by its composition with the
projection to $\mathbb A$. For an admissible family, we choose a family
$f_r$ of sections constructed in Section~\ref{sec:zero-classes}, varying
continuously with $r$ and satisfying \eqref{eq:contraction-small}
uniformly.

\begin{lemma}\label{lem:cut-class}
For an admissible family, $j_*\mathfrak z(f_r)$ is independent  of $r$.
Moreover, if  $\dim\mathbb A=\rank_\R\mathcal Z$, then the following hold.
\begin{enumerate}
\item If $h_0$ and $h_1$ are small sections, supported away from
$\partial\mathbb A$, such that $f_0+h_0$ and $f_1+h_1$ are transverse to
zero, then they extend to a family $h_r$ of small sections, supported away from $\partial\mathbb A$, whose parametrized zero set for $f_r+h_r$ is a compact oriented one-dimensional manifold with boundary $(f_1+h_1)^{-1}(0)-(f_0+h_0)^{-1}(0)$.
\item If, at a parameter $r$, $\mathcal Q_s-\mathfrak p^{\mathrm{field}}$
satisfies (Q1) and the system is transverse, then the zeros of $f_r$ are
transverse and correspond to the zeros of the system with the same
signs. In particular, at an endpoint $r$, we may take $h_r=0$ in (i),
and $\deg\mathfrak z(f_r)$ is the signed count of the zeros of the
system.
\end{enumerate}
\end{lemma}
\begin{proof}
Let $\mathbb A_{[0,1]}:=\bigcup_r\mathbb A_r$. The sections $f_r$ form a
continuous section over $\mathbb A_{[0,1]}$. By Lemma~\ref{lem:boundary}
and the assumption on the disks, it has no zero on $\partial\mathbb A_r$
for any $r$. Choose small sections $h_r$, supported away from
$\partial\mathbb A_r$ and extending the given $h_0$ and $h_1$, such that
$f_r+h_r$ is transverse to zero on $\mathbb A_{[0,1]}$ and at $r=0,1$.
Then the zero set of $f_r+h_r$ is a compact oriented cobordism between
cycles representing $\mathfrak z(f_0)$ and $\mathfrak z(f_1)$. Since $j$
is defined on $\mathbb A_{[0,1]}$, we conclude that
$j_*\mathfrak z(f_0)=j_*\mathfrak z(f_1)$. This proves the first
statement. If $\dim\mathbb A=\rank_\R\mathcal Z$, the cobordism is
one-dimensional, which proves (i).

For (ii), by Lemma~\ref{lem:thickening-family} with $P=J\times J$, the
zeros of $f_r$ are transverse. If the auxiliary equations are adjoined,
we take the product of $J\times J$ with the disks as $P$ and regard the
auxiliary equations as components of $\tau$. By the choice of the
orientation of $\mathcal Z$, the signs of the zeros of $f_r$ agree with
those of the corresponding zeros of the system.
\end{proof}

\begin{theorem}\label{prop:abelian-cobordism}
Let $\mathfrak t$ be a splitting type with sign $\pm$. Then the following
hold.
\begin{enumerate}
\item The class $j_*\mathfrak z(f_\lambda)$ does not depend on
$\lambda\in[0,1]$.
\item The fixed-point class of type $\mathfrak t$ is
\[
 j_*\mathfrak z(f_{\mathfrak t})=e_\pm\cap(m_{y_1}\times m_{y_2}),
\]
where $e_\pm$ is the Euler class \eqref{eq:euler-fixed} and
$m_{y_i}=(j_{y_i})_*[\cM_{y_i}]$. In particular, it does not depend on
the choices made in Sections~\ref{sec:fd-family}
and~\ref{sec:zero-classes}.
\item If $\dim\mathbb A=\rank_\R\mathcal Z$, then
$\#M^{\mathrm{ab}}_0(\mathfrak t)=\#M^{\mathrm{ab}}_1(\mathfrak t)$, where
$M^{\mathrm{ab}}_1(\mathfrak t)$ is the zero set of $f_1$ for transverse
cut-down sections on the product \eqref{eq:abelian-one}.
\end{enumerate}
\end{theorem}
\begin{proof}
By Lemma~\ref{lem:abelian-deformation}, the zero set of the deformation
family is compact and disjoint from $\mathcal R_\phi\cup\mathcal R_\psi$.
Since $\mathcal Q_s$ satisfies (Q2), Lemma~\ref{lem:cut-class} shows that
$j_*\mathfrak z(f_\lambda)$ does not depend on $\lambda$. This proves
(i).

By Proposition~\ref{prop:abelian-paths}, the moduli spaces
$\cM_{y_1}(g,\eta_1)$ and $\cM_{y_2}(g,\eta_2)$ in \eqref{eq:abelian-one}
are compact and regular. Hence there is a section of the cut-down bundle
over their product that is transverse to zero. Using a tubular
neighborhood of the product and a cutoff function, we extend it to
equivariant continuous maps $\tau'_s\colon\mathcal E_s^{1,p}\to\mathcal X_s$
at $\lambda=1$ that are smooth near the product. We replace $\tau_s$ by
$(1-\lambda)\tau_s+\lambda\tau'_s$, which is $\tau_s$ at $\lambda=0$ and
$\tau'_s$ at $\lambda=1$. The equation $\mathcal L_sv+\mathcal Q_s(v)=0$
is unchanged. Hence this family is admissible, and the data of
Sections~\ref{sec:fd-family} and~\ref{sec:zero-classes} serve for it
without change. By the choice of $\tau'_s$, the system at $\lambda=1$ is
transverse.

For (ii), by Lemma~\ref{lem:cut-class}, we have
$j_*\mathfrak z(f_{\mathfrak t})=j_*\mathfrak z(f_1)$. By
Lemma~\ref{lem:thickening-family} and the choice of the
orientation of $\mathcal Z$, the zero set of $f_1$ is, as an oriented
manifold, the zero set of the transverse cut-down sections on the
product. Its image under $j_*$ is $e_\pm\cap(m_{y_1}\times m_{y_2})$,
which does not involve the choices made in Sections~\ref{sec:fd-family}
and~\ref{sec:zero-classes}. This proves (ii).

For (iii), since $\mathcal Q_s$ satisfies (Q1), by
Lemma~\ref{lem:cut-class}~\textup{(ii)} we may take $h_1=0$, so that
$M^{\mathrm{ab}}_1(\mathfrak t)$ is the zero set of the transverse cut-down
sections on the product. By Lemma~\ref{lem:cut-class}~\textup{(i)}, the
sections $h_0$ and $h_1$ extend to sections $h_\lambda$ whose
parametrized zero set is a compact oriented cobordism from
$M^{\mathrm{ab}}_0(\mathfrak t)$ to $M^{\mathrm{ab}}_1(\mathfrak t)$. This
proves (iii).
\end{proof}

\subsection{The endpoint count}\label{sec:fixed-classes}
We write a splitting type as $\mathfrak t=(x+\upsilon,\pm)$, where
$\upsilon:=c_1(R)-x\in H^2(X;\Z)$ for $E=R\oplus R^{-1}$. With
$\Lambda_1=R\otimes L$ and $\Lambda_2=R^{\pm1}\otimes B$,
\eqref{eq:lines} gives
\begin{equation}\label{eq:same-twists}
 y_1=z+\upsilon,\qquad
 y_2=\begin{cases}
 -K-z+\upsilon-c,&\text{sign }+,\\
 -K-z-2x-\upsilon-c,&\text{sign }-.
 \end{cases}
\end{equation}
Set $\mathcal T_*:=\{(x+t,+):t\in T\}$.

\begin{lemma}\label{lem:types}
In rational homology, the following hold.
\begin{enumerate}
\item If $\mathfrak t$ has sign $-$, then $j_*\mathfrak z(f_{\mathfrak t})=0$.
\item If $j_*\mathfrak z(f_{\mathfrak t})\ne0$, then $\mathfrak t\in\mathcal T_*$.
\end{enumerate}
\end{lemma}
\begin{proof}
Let $\mathfrak t$ be a splitting type of sign $-$. By
\eqref{eq:same-twists}, we have $\bar y_1+\bar y_2=-\bar K-2\bar x$. By
\eqref{eq:choice-x}, the classes $\bar y_1$ and $\bar y_2$ do not both lie
in $\mathcal S$, so $m_{y_1}=0$ or $m_{y_2}=0$. By
Theorem~\ref{prop:abelian-cobordism}, we conclude
$j_*\mathfrak z(f_{\mathfrak t})=e_-\cap(m_{y_1}\times m_{y_2})=0$. This
proves (i).

Let $\mathfrak t=(x+\upsilon,\pm)$ with $j_*\mathfrak z(f_{\mathfrak t})\ne0$.
By (i), $\mathfrak t$ has sign $+$.
By Theorem~\ref{prop:abelian-cobordism} and Lemma~\ref{lem:cap}, we have
\[
 j_*\mathfrak z(f_{\mathfrak t})
 =(-1)^n\binom{2n}{n}(U^n\cap m_{y_1})\times(V^n\cap m_{y_2}),
\]
and hence
\[
 \SW_{X,\s_{y_1}}(U^n)\ne0,\qquad \SW_{X,\s_{y_2}}(U^n)\ne0.
\]
Charge conjugation sends $\s_{y_2}$ to $\s_{z-\upsilon+c}$, so
$\SW_{X,\s_{z-\upsilon+c}}(U^n)\ne0$. Hence $\bar z+\bar\upsilon$ and
$\bar z-\bar\upsilon$ both lie in $\mathcal S_n$. By \eqref{eq:extreme},
we have $\bar\upsilon=0$, so $\upsilon\in T$ and
$\mathfrak t\in\mathcal T_*$. This proves (ii).
\end{proof}

\begin{lemma}\label{lem:P-index}
Let $\mathfrak t=(x+t,+)\in\mathcal T_*$. Then the charge of $\mathfrak t$ is $x^2$ and the virtual dimensions
$d_{y_1}$ and $d_{y_2}$ of the two Seiberg--Witten moduli spaces are both
$2n$. At $\lambda=0$, the cut-down system of type $\mathfrak t$, regarded over
$J\times J$ modulo $S^1\times S^1$, has real Fredholm index
\[
 d_{y_1}+d_{y_2}-\rank_\R\mathcal X=0.
\]
Moreover, $\dim\mathbb A=\rank_\R\mathcal Z$.
\end{lemma}
\begin{proof}
Since $-c_2(R\oplus R^{-1})=c_1(R)^2$ and $t$ is torsion, the charge $\mathfrak t$ is 
 $(x+t)^2=x^2$. By \eqref{eq:same-twists}, we have $\bar y_1=\bar z$
and $\bar y_2=-\bar K-\bar z$, so $d_{y_1}=d_{y_2}=d_z=2n$.

Recall that 
$\mathcal X$ has complex rank $2n$ (i.e. $\rank_\R\mathcal X=4n$). The 
decomposition  $\mathcal W=\mathcal N\oplus\mathcal V$ gives 
\[
 \dim\mathbb A=\dim(J\times J)+\dim\mathcal N+\dim\mathcal V-2,\qquad
 \rank_\R\mathcal Z=\dim\mathcal V+\dim\mathcal F+\rank_\R\mathcal X.
\]
Since $\dim\mathcal N-\dim\mathcal F=\ind_\R\mathcal L_s$, we obtain
\[
 \dim\mathbb A-\rank_\R\mathcal Z
 =\ind_\R\mathcal L_s+\dim(J\times J)-2-\rank_\R\mathcal X,
\]
which is also the index of \eqref{eq:abstract-equation} over $J\times J$
modulo $S^1\times S^1$. By \eqref{eq:ordinary-index}, this equals
$d_{y_1}+d_{y_2}-\rank_\R\mathcal X=0$.
\end{proof}

\begin{lemma}\label{lem:sign}
There is $\epsilon_*\in\{1,-1\}$ such that, for every $t\in T$, the
fixed-point class of the splitting type $\mathfrak t=(x+t,+)$ is
\[
 j_*\mathfrak z(f_{\mathfrak t})
 =\epsilon_*\binom{2n}{n}\nu(t)\nu(c-t)\,[\mathrm{pt}].
\]
\end{lemma}
\begin{proof}
By \eqref{eq:same-twists}, we have $y_1=z+t$ and $y_2=-K-z+t-c$. By the
definition of $\nu$, we have
$\SW_{X,\s_{y_1}}(U^n)=\SW_{X,\s_{z+t}}(U^n)=\nu(t)$. Thus
Theorem~\ref{prop:abelian-cobordism} and Lemma~\ref{lem:cap} give
\[
 j_*\mathfrak z(f_{\mathfrak t})
 =(-1)^n\binom{2n}{n}\,\nu(t)\,\SW_{X,\s_{y_2}}(U^n)\,[\mathrm{pt}].
\]
The spin$^c$ structure $\s_{y_2}$ is the conjugate of $\s_{z+c-t}$. Both
spin$^c$ structures have virtual dimension $2n$. By
\eqref{eq:ordinary-index}, their Dirac operators therefore have complex
index $(2n+h)/2$.

By charge conjugation,
$\SW_{X,\s_{y_2}}(U^n)=\epsilon_c\nu(c-t)$, where the sign $\epsilon_c$
depends only on the Dirac index and $n$. Since both are independent of
$t$, so is $\epsilon_c$. The lemma holds with
$\epsilon_*:=(-1)^n\epsilon_c$.
\end{proof}

By Lemma~\ref{lem:P-index} and Theorem~\ref{prop:abelian-cobordism}, for
$i=0,1$, the sets
\[
 M_i^{\mathrm{ab}}:=\coprod_{\mathfrak t\in\mathcal T_*}
 M_i^{\mathrm{ab}}(\mathfrak t),
\] where $M_i^{\mathrm{ab}}(\mathfrak t)$ is defined in Definition~\ref{def:Mab},
are finite and oriented.

\begin{proposition}\label{prop:abelian-endpoint-count}
The signed counts of $M^{\mathrm{ab}}_0$ and $M^{\mathrm{ab}}_1$ are
\begin{equation}\label{eq:fixed-count}
 \#M^{\mathrm{ab}}_0=\#M^{\mathrm{ab}}_1
 =\sum_{\mathfrak t\in\mathcal T_*}\deg j_*\mathfrak z(f_{\mathfrak t})
 =\epsilon_*\binom{2n}{n}(\nu*\nu)(c)\ne0.
\end{equation}
If $H^2(X;\Z)$ is torsion-free, then
\begin{equation}\label{eq:abelian-square-count}
 \#M^{\mathrm{ab}}_1=\epsilon_*\binom{2n}{n}\SW_{X,\s_z}(U^n)^2.
\end{equation}
\end{proposition}
\begin{proof}
Let $\mathfrak t=(x+t,+)\in\mathcal T_*$. By
Theorem~\ref{prop:abelian-cobordism}, we have
$\#M^{\mathrm{ab}}_0(\mathfrak t)=\#M^{\mathrm{ab}}_1(\mathfrak t)$ and
$j_*\mathfrak z(f_1)=j_*\mathfrak z(f_{\mathfrak t})$. Since
$M^{\mathrm{ab}}_1(\mathfrak t)$ is the zero set of the transverse section
$f_1$, we have $\#M^{\mathrm{ab}}_1(\mathfrak t)=\deg\mathfrak z(f_1)$.
By Lemma~\ref{lem:sign}, we conclude
\[
 \#M^{\mathrm{ab}}_0(\mathfrak t)=\#M^{\mathrm{ab}}_1(\mathfrak t)
 =\deg j_*\mathfrak z(f_{\mathfrak t})
 =\epsilon_*\binom{2n}{n}\nu(t)\nu(c-t).
\]
Summing over $t\in T$ gives \eqref{eq:fixed-count}, and the sum is
nonzero by Lemma~\ref{lem:torsion}. If $T=0$, then $c=0$ and
$(\nu*\nu)(c)=\nu(0)^2=\SW_{X,\s_z}(U^n)^2$, which gives
\eqref{eq:abelian-square-count}.
\end{proof}

\subsection{Elimination of vanishing classes}\label{sec:elimination}
We show that a finite collection of splitting types with vanishing rational
fixed-point classes can be eliminated by suitable equivariant perturbations.

\begin{proposition}\label{prop:deletion}
Let $\mathcal T'$ be a finite set of splitting types whose fixed-point
classes vanish in rational homology:
\[
 j_*\mathfrak z(f_{\mathfrak t})=0\in
 H_*\bigl((J\times BS^1)\times(J\times BS^1);\Q\bigr),\qquad
 \mathfrak t\in\mathcal T'.
\]
Then there are integers $q>0$ and $k\ge0$ and, for each
$\mathfrak t\in\mathcal T'$, a perturbation $\mathfrak p_{\mathfrak t}$
defined on the bundle $\mathcal E^0\times\C\times\R^k$ over $J\times J$,
with the following properties. Here \eqref{eq:auxiliary} is adjoined to
\eqref{eq:abstract-equation} at $\lambda=0$.
\begin{enumerate}
\item The system \eqref{eq:perturbed-system} of type $\mathfrak t$ at
$\lambda=0$ with $\mathfrak p=\mathfrak p_{\mathfrak t}$ has no zeros.
\item The perturbation $\mathfrak p_{\mathfrak t}$ is bounded and
equivariant under $S^1\times S^1$. It vanishes near
$\mathcal R_\phi\cup\mathcal R_\psi$ and outside a bounded set.
\item The components $\mathfrak p_{\mathfrak t}^{\mathrm{cut}}$ and
$\mathfrak p_{\mathfrak t}^{\mathrm{aux}}$ are continuous in the $C^0$
topology. Locally over $J\times J$, we have
\[
 \mathfrak p_{\mathfrak t}^{\mathrm{field}}(s,v,\zeta,\vartheta)
 =\sum_ja_j(s,v,\zeta,\vartheta)\,e_j(s),
\]
where the functions $a_j$ are continuous in the $C^0$ topology and the
sections $e_j(s)$ are smooth on $X$ and depend smoothly on $s$.
\end{enumerate}
\end{proposition}
The proof of Proposition~\ref{prop:deletion}, including the construction
of the perturbations, is given in Appendix~\ref{sec:app-lift}.

Fix $\mathfrak t\in\mathcal T'$, and let $\mathbb A'$, $\mathbb A$,
$\mathcal Z$ and $f=f_{\mathfrak t}$ be as in
Section~\ref{sec:zero-classes} at $\lambda=0$. The section $f$ is nonzero
on $\partial\mathbb A$.

The \emph{relative stable Euler class} of this boundary section is
\[
 e^{\mathrm{st}}(\mathcal Z,f|_{\partial\mathbb A})
 \in\omega^0(\mathbb A,\partial\mathbb A;-\mathcal Z),
\]
the relative stable cohomotopy group twisted by $-\mathcal Z$. A nonzero
class obstructs the extension of $f|_{\partial\mathbb A}$ to a nowhere-zero
section over $\mathbb A$. In the stable range, its vanishing is also
sufficient; see \cite[Part~II, Section~4, Definition~4.8 and
Proposition~4.9]{CJ}.

\begin{lemma}\label{lem:torsion-obstruction}
The class $e^{\mathrm{st}}(\mathcal Z,f|_{\partial\mathbb A})$ is torsion.
\end{lemma}
\begin{proof}
Since $j_*\mathfrak z(f)=0$, the injectivity of $j_*$ from
Lemma~\ref{lem:Q} gives $\mathfrak z(f)=0$ in rational homology. By
Definition~\ref{def:fixed-point-class},
\[
 \mathfrak z(f)
 =e(\mathcal Z,f|_{\partial\mathbb A})\cap[\mathbb A,\partial\mathbb A]
\]
Poincar\'e--Lefschetz duality therefore implies that
$e(\mathcal Z,f|_{\partial\mathbb A})$ vanishes in rational cohomology;
see \cite[Theorem~3.43]{Hatcher}.

By the relative Euler-class construction and the Thom isomorphism, the
Hurewicz homomorphism sends the stable class to the ordinary relative Euler
class; see \cite[Part~II, Section~4, p.~179 and Definition~4.8]{CJ}. Thus
\[
 h\!\left(e^{\mathrm{st}}(\mathcal Z,f|_{\partial\mathbb A})\right)
 =e(\mathcal Z,f|_{\partial\mathbb A})
\]
Since the stable homotopy groups of spheres are finite in positive degrees,
$h$ is an isomorphism after tensoring with $\Q$. Therefore, we conclude that the stable Euler
class vanishes rationally and is  torsion.
\end{proof}

By Lemma~\ref{lem:torsion-obstruction}, the relative stable Euler class is
torsion for every $\mathfrak t\in\mathcal T'$. Thanks to  the finiteness of  $\mathcal T'$, there is an  integer $q>0$ divisible by the order of each of
these classes. In what follows, we  choose $k\ge0$ such that
$k>\dim\mathbb A-2\rank_\R\mathcal Z$ for every
$\mathfrak t\in\mathcal T'$.

Let $D_\C\subset\C$ and $D_\R^k\subset\R^k$ be the closed disks of radii
$R_\C>1$ and $R_\R>0$, respectively. Define
\[
 \mathbb A_{\mathrm{ext}}:=\mathbb A\times D_\C\times D_\R^k,\qquad
 \mathbb A'_{\mathrm{ext}}:=\mathbb A'\times D_\C\times D_\R^k,\qquad
 f_{\mathrm{ext}}:=(f,\zeta^q-1,\vartheta).
\]

The map \(f_{\mathrm{ext}}\) is a section of a bundle over \(\mathbb A_{\mathrm{ext}}\), obtained by pulling back \(\mathcal Z\oplus\mathbb R^{2+k}\) from \(\mathbb A\). We use the same
notation for the corresponding $S^1\times S^1$-equivariant section over
$\mathbb A'_{\mathrm{ext}}$. Since $f$ is nonzero on $\partial\mathbb A$,
and $\zeta^q-1$ and $\vartheta$ are nonzero on the boundaries of their
respective disks, $f_{\mathrm{ext}}$ is nonzero on
$\partial\mathbb A_{\mathrm{ext}}$.

\begin{lemma}\label{lem:finite-removal}
There is a bounded section $\mathfrak d$ of the pullback of
$\mathcal V\oplus\mathcal F\oplus\mathcal X\oplus\R^{2+k}$ to
$\mathbb A'_{\mathrm{ext}}$, equivariant under $S^1\times S^1$ and with
compact support in the interior, such that $f_{\mathrm{ext}}+\mathfrak d$
has no zero on $\mathbb A'_{\mathrm{ext}}$.
\end{lemma}
\begin{proof}
Under the relative suspension isomorphism, the stable Euler class of
$f_{\mathrm{ext}}$ is the class
$e^{\mathrm{st}}(\mathcal Z,f|_{\partial\mathbb A})$ multiplied by the
degrees of $\zeta^q-1$ on $\partial D_\C$ and of $\vartheta$ on
$\partial D_\R^k$. These degrees are $q$ and $1$. By
Lemma~\ref{lem:torsion-obstruction} and the choice of $q$, the stable
Euler class of $f_{\mathrm{ext}}$ vanishes. The target has rank
$\rank_\R\mathcal Z+2+k$. Since $k>\dim\mathbb A-2\rank_\R\mathcal Z$, we
have
\[
 \dim\mathbb A_{\mathrm{ext}}=\dim\mathbb A+2+k<2(\rank_\R\mathcal Z+k+1),
\]
which is the stable range condition of
\cite[Part II, Section 4, Proposition 4.9]{CJ}. By that proposition,
there is a nowhere-zero section $g$ over $\mathbb A_{\mathrm{ext}}$ that
agrees with $f_{\mathrm{ext}}$ near $\partial\mathbb A_{\mathrm{ext}}$, and
we may take $g$ smooth. We set
$\mathfrak d:=\pi^*(g-f_{\mathrm{ext}})$, where
$\pi\colon\mathbb A'_{\mathrm{ext}}\to\mathbb A_{\mathrm{ext}}$ is the
quotient map.
\end{proof}

We extend $\mathfrak d$ by zero outside $\mathbb A'_{\mathrm{ext}}$, and
write
\[
 \mathfrak d=(\mathfrak d_{\mathcal V},\mathfrak d_{\mathcal F},
 \mathfrak d_{\mathcal X},\mathfrak d_{\mathrm{aux}})
 \in\mathcal V\oplus\mathcal F\oplus\mathcal X\oplus\R^{2+k}.
\]

Since $\mathcal V\subset\mathcal N^\perp$, the $L^2$ projection onto
$\mathcal W$ is $\Pi_{\mathcal W}=\Pi_{\mathcal N}+\Pi_{\mathcal V}$. It
extends to $\mathcal E_s^0$ with a uniform bound, preserves the blocks
and is equivariant under $S^1\times S^1$. For
$v\in\mathcal E_s^0$, set
\[
 w(v):=\Pi_{\mathcal W}\Phi_s(v)
 =\Pi_{\mathcal W}\bigl(v+\Theta_s\mathcal Q^{\mathrm{bd}}_s(v)\bigr).
\]
Let $\varrho$ be a continuous function of $\|v\|_0$, equal to one for
$\|v\|_0\le R_0+2$ and to zero for $\|v\|_0\ge R_0+3$. We define
\begin{equation}\label{eq:physical-lift}
 \mathfrak p_{\mathfrak t}(v,\zeta,\vartheta)
 :=-\varrho(v)\Bigl((1-\Pi_{\mathcal F})\mathcal L_s\mathfrak d_{\mathcal V}
 +\mathfrak d_{\mathcal F},\ \mathfrak d_{\mathcal X},\
 \mathfrak d_{\mathrm{aux}}\Bigr),
\end{equation}
where $\mathfrak d$ is evaluated at $(w(v),\zeta,\vartheta)$.

The idea of the proof of Proposition~\ref{prop:deletion} is that a zero
$(v,\zeta,\vartheta)$ of \eqref{eq:perturbed-system} with
$\mathfrak p=\mathfrak p_{\mathfrak t}$ gives a zero
$(w(v),\zeta,\vartheta)$ of $f_{\mathrm{ext}}+\mathfrak d$ in
$\mathbb A'_{\mathrm{ext}}$, which does not exist by
Lemma~\ref{lem:finite-removal}. The proof is given in
Appendix~\ref{sec:app-lift}.

\section{Transport perturbations and compactness}\label{sec:perturb}
This section introduces the transport perturbations of the extended
$\SU(2)\times\U(1)$ Seiberg--Witten equations, which are defined on every
$\SU(2)$ bundle. We then establish bounds and compactness for the
solutions of the perturbed equations.

\subsection{Extended configurations and perturbations}\label{sec:perturb-setting}
Fix $p>4$ and the integers $q>0$ and $k\ge0$ of \eqref{eq:auxiliary}. For an $\SU(2)$ bundle $E$, recall from Section~\ref{sec:eq-basic} the configuration space $\mathcal C(E)$, the gauge group $\cG$ and the quotient $\cB(E)$. Let $\mathcal C^0(E)$ be the space of continuous configurations on $E$, and let $\cG^1$ be the group of $C^1$ gauge transformations, which acts on $\mathcal C^0(E)$. Since $p>4$, we have $\mathcal C(E)\subset\mathcal C^0(E)$. We define the \emph{spaces of extended configurations}
\[
 \mathcal C_{\mathrm{ext}}(E):=\mathcal C(E)\times\C\times\R^k,\qquad
 \mathcal C^0_{\mathrm{ext}}(E):=\mathcal C^0(E)\times\C\times\R^k,
\]
and write their elements as $\hat{\mathfrak c}=(\mathfrak c,\zeta,\vartheta)=(A,a,\phi,\psi,\zeta,\vartheta)$. The auxiliary variables $(\zeta,\vartheta)$ are used to handle the torsion of $H_1(X)$ in Section~\ref{sec:elimination}. We omit the word ``extended'' when it is clear from the context. A gauge transformation $(g,u)$ and $e^{i\theta}\in S^1$ act on extended configurations by
\[
 (g,u,e^{i\theta})\cdot\hat{\mathfrak c} := \bigl(g\cdot A,\ a-u^{-1}du,\ (g\otimes u)\phi,\ e^{i\theta}g\psi,\ \zeta,\ \vartheta\bigr).
\]
We again write $\mathcal R_\phi$ and $\mathcal R_\psi$ for the sets of extended configurations with $\phi\equiv0$ and with $\psi\equiv0$, respectively, and for their images in the quotients. The space of \emph{irreducible} extended configurations is
\[
 \mathcal C^\circ_{\mathrm{ext}}(E):=\mathcal C_{\mathrm{ext}}(E)\setminus(\mathcal R_\phi\cup\mathcal R_\psi).
\]

Let $\cG^1_0\subset\cG^1$ be the subgroup of gauge transformations equal to the identity at $x_0$, and set
\[
 \widetilde\cB^0_{\mathrm{ext}}(E) := \mathcal C^0_{\mathrm{ext}}(E)/\cG^1_0.
\]
We write $[\hat{\mathfrak c}]_{x_0}$ for the class of $\hat{\mathfrak c}$ in $\widetilde\cB^0_{\mathrm{ext}}(E)$. After a choice of frames of $E$ and $L$ at $x_0$, evaluation at $x_0$ identifies $(\cG^1/\cG^1_0)\times S^1$ with the group
\[
 H := \SU(2)\times\U(1)\times S^1,
\]
which acts on $\widetilde\cB^0_{\mathrm{ext}}(E)$.

Recall that the $\SU(2)\times\U(1)$ Seiberg--Witten map $\mathfrak F$ of Section~\ref{sec:eq-basic} takes values in
\begin{equation}\label{eq:field-target}
 \mathcal Y_E^p := L^p(S^-\otimes E\otimes L)\oplus L^p(S^-\otimes E\otimes B) \oplus L^p(\Lambda^+\otimes\su(E))\oplus L^p(i\Lambda^+).
\end{equation}
Adding the cut-down equations \eqref{eq:cutdown-moduli} and the auxiliary equations \eqref{eq:auxiliary} to $\mathfrak F$, we obtain the \emph{extended $\SU(2)\times\U(1)$ Seiberg--Witten map}
\[
 \mathfrak F_{\mathrm{ext}}(\hat{\mathfrak c}) := \bigl(\mathfrak F(\mathfrak c),\ (\pi^*\tau)(\mathfrak c),\ \zeta^q-1,\ \vartheta\bigr),\qquad \hat{\mathfrak c}\in\mathcal C^\circ_{\mathrm{ext}}(E).
\]
It takes values in
\[
 \mathcal Y_{E,\mathrm{ext}}^p := \mathcal Y_E^p\oplus\mathcal X_E\oplus\C\oplus\R^k,\qquad
 \mathcal X_E:=(L_{x_0}\otimes\C_{-1})^{\oplus2n} \oplus(L_{x_0}\otimes\C_{+1})^{\oplus(2n-1)}.
\]
We call $\mathfrak F_{\mathrm{ext}}(\hat{\mathfrak c})=0$ the \emph{extended $\SU(2)\times\U(1)$ Seiberg--Witten equations}. The group $\cG\times S^1$ acts on $\mathcal Y_{E,\mathrm{ext}}^p$ by
\begin{equation}\label{eq:perturbation-target-action}
\begin{aligned}
 &(g,u,e^{i\theta})\cdot(v_\phi,v_\psi,v_A,v_a,v^-,v^+,v_\zeta,v_\vartheta)\\
 &\quad:=\bigl((g\otimes u)v_\phi,\ e^{i\theta}gv_\psi,\ gv_Ag^{-1},\ v_a,\
 e^{-i\theta}u(x_0)v^-,\ e^{i\theta}u(x_0)v^+,\ v_\zeta,\ v_\vartheta\bigr).
\end{aligned}
\end{equation}

Replacing the $L^p$ spaces in \eqref{eq:field-target} by spaces of continuous sections, we obtain
\[
\begin{aligned}
 \mathcal Y_{E,\mathrm{ext}}^0 :={}& C^0(S^-\otimes E\otimes L)\oplus C^0(S^-\otimes E\otimes B)\oplus C^0(\Lambda^+\otimes\su(E))\\
 &\oplus C^0(i\Lambda^+)\oplus\mathcal X_E\oplus\C\oplus\R^k.
\end{aligned}
\]
For $v=(v^{\mathrm{field}},v^{\mathrm{cut}},v^{\mathrm{aux}})\in\mathcal Y_{E,\mathrm{ext}}^0$, we define
\begin{equation}\label{eq:perturbation-uniform-norm}
 \|v\|_\infty := \max\Bigl\{\sup_{x\in X}|v^{\mathrm{field}}(x)|,\, |v^{\mathrm{cut}}|,\, |v^{\mathrm{aux}}|\Bigr\},
\end{equation}
where $|v^{\mathrm{field}}(x)|$ is the maximum of the pointwise norms of the components of $v^{\mathrm{field}}$. The action \eqref{eq:perturbation-target-action} of $\cG^1\times S^1$ on $\mathcal Y_{E,\mathrm{ext}}^0$ is isometric. Since $X$ is compact, the inclusion $\mathcal Y_{E,\mathrm{ext}}^0\hookrightarrow\mathcal Y_{E,\mathrm{ext}}^p$ is continuous.

A \emph{perturbation} on $E$ is a map
\[
 \mathfrak p=(\mathfrak p^{\mathrm{field}},\mathfrak p^{\mathrm{cut}}, \mathfrak p^{\mathrm{aux}}) \colon \mathcal C^0_{\mathrm{ext}}(E)\to\mathcal Y_{E,\mathrm{ext}}^0.
\]
We write $\mathfrak p^{\mathrm{field}}=(\mathfrak p_\phi,\mathfrak p_\psi,\mathfrak p_A,\mathfrak p_a)$ according to the components of $\mathfrak F$. Using the inclusion $\mathcal Y_{E,\mathrm{ext}}^0\hookrightarrow\mathcal Y_{E,\mathrm{ext}}^p$, the \emph{perturbed extended $\SU(2)\times\U(1)$ Seiberg--Witten equations} are
\begin{equation}\label{eq:perturbed}
 \mathfrak F_{\mathrm{ext}}(\hat{\mathfrak c})=\mathfrak p(\hat{\mathfrak c}), \qquad\hat{\mathfrak c}\in\mathcal C^\circ_{\mathrm{ext}}(E).
\end{equation}
The perturbation $\mathfrak p$ is \emph{equivariant} if
\begin{equation}\label{eq:perturbation-equivariance}
 \mathfrak p\bigl((g,u,e^{i\theta})\cdot\hat{\mathfrak c}\bigr) = (g,u,e^{i\theta})\cdot\mathfrak p(\hat{\mathfrak c}),\qquad (g,u)\in\cG^1,\ e^{i\theta}\in S^1.
\end{equation}

Let $E_1,\dots,E_n$ be pairwise non-isomorphic $\SU(2)$ bundles over $X$, and let
\[
 \widetilde\pi\colon\bigsqcup_{j=1}^n\mathcal C^0_{\mathrm{ext}}(E_j)\longrightarrow
 \bigsqcup_{j=1}^n\widetilde\cB^0_{\mathrm{ext}}(E_j)
\]
be the quotient map. More generally, for a subset $\mathcal K\subset\bigsqcup_{j=1}^n\widetilde\cB^0_{\mathrm{ext}}(E_j)$, a \emph{perturbation on $\mathcal K$} is a map
\begin{equation}\label{eq:perturbation-on-K}
 \mathfrak p_{\mathcal K}\colon \widetilde\pi^{-1}(\mathcal K) \longrightarrow \bigsqcup_{j=1}^n\mathcal Y_{E_j,\mathrm{ext}}^0
\end{equation}
that sends configurations on $E_j$ to $\mathcal Y_{E_j,\mathrm{ext}}^0$. We give $\widetilde\pi^{-1}(\mathcal K)$ the subspace topology of $\bigsqcup_{j=1}^n\mathcal C^0_{\mathrm{ext}}(E_j)$, and set
\[
 \|\mathfrak p_{\mathcal K}\|_{\mathcal K,\infty}
 :=\sup_{\hat{\mathfrak c}\in\widetilde\pi^{-1}(\mathcal K)}
   \|\mathfrak p_{\mathcal K}(\hat{\mathfrak c})\|_\infty.
\]

\begin{definition}\label{def:continuous-perturbation}
Let $\mathcal K$ be $H$-invariant, so that $\widetilde\pi^{-1}(\mathcal K)$ is preserved by $\cG^1\times S^1$. A \emph{continuous perturbation on $\mathcal K$} is a continuous, $\cG^1\times S^1$-equivariant perturbation $\mathfrak p_{\mathcal K}$ on $\mathcal K$.
\end{definition}

\subsection{Transport perturbations}
The goal of Section~\ref{sec:assembly} is to construct a closed oriented smooth surface $\cM^{\mathrm{cut}}_0$ with a semifree action of $S^1/\{\pm1\}$ and isolated fixed points, out of the full perturbed equation
\[
	\mathfrak F_{\mathrm{ext}}(\hat{\mathfrak c}) = \mathfrak p'(\hat{\mathfrak c}),
\]
for some well-chosen perturbation that we will describe in this section. A weighted sum of all fixed points, then, on one hand, is related to the classical Seiberg--Witten invariant, and is assumed to be non-zero, and on the other hand, must be zero for purely topological reasons. This provides a concrete contradiction that completes the proof of the Seiberg--Witten simple type conjecture. 

In addition to the normal transversality and compactness considerations for perturbations, which are summarized in Section \ref{sec:bounds-limits} and established in Appendix~\ref{sec:app-transport}, there is an extra consideration arising from the existing perturbation construction in Proposition \ref{prop:deletion}. This proposition focuses on extended gauge classes fixed by the $S^1$ action, and perturbations are only developed for $S^1$-fixed points.
Section~\ref{sec:assembly} then assembles such perturbations into a continuous perturbation $\mathfrak{p}_{\mathcal K}$ on a suitably chosen compact set $\mathcal{K}$ of the quotient configuration space, as introduced in \eqref{eq:perturbation-on-K}. To accommodate the full extended equation, which need perturbation defined on all of $\mathcal C^0_{\mathrm{ext}}(E)$, we will need to find global perturbations whose restrictions to $\widetilde\pi^{-1}(\mathcal K)$, approximate $\mathfrak p_{\mathcal K}$ uniformly. The approximation, with arbitrarily small uniform error, by a class of special perturbations. We call this class \emph{transport perturbations}, and denote by $\mathcal P$ the space of all such perturbations. The precise approximation statement is stated in Proposition \ref{prop:transport-existence}.

For every $\SU(2)$ bundle $E$ on $X$, a transport perturbation $\mathfrak p\in\mathcal P$ associate it with a map
\[
	\mathfrak p_E\colon\mathcal C^0_{\mathrm{ext}}(E) \longrightarrow\mathcal Y^0_{E,\mathrm{ext}}.
\]
These maps are defined simultaneously by the construction in Definition~\ref{def:transport}. We set
\begin{equation}\label{eq:transport-uniform-norm}
	\|\mathfrak p\|_\infty := \sup_E\ \sup_{\hat{\mathfrak c}\in\mathcal C^0_{\mathrm{ext}}(E)} \|\mathfrak p_E(\hat{\mathfrak c})\|_\infty,
\end{equation}
where the first supremum is over the $\SU(2)$ bundles on $X$. In the rest of this section, we take $\tau\equiv0$, and so the cut-down equation in \eqref{eq:perturbed} reads $\mathfrak p^{\mathrm{cut}}(\hat{\mathfrak c})=0$.

\begin{definition}\label{def:transport-family}
Let $S$ be a finite-dimensional smooth manifold. A family $\{\mathfrak p_s\}_{s\in S}$ of permutations in $\mathcal P$ is \emph{smooth} if every point of $S$ has an open neighborhood $U$ on which
\[
 \mathfrak p_s=\sum_{\nu=1}^N a_\nu(s)\,\mathfrak p^{(\nu)},\qquad s\in U,
\]
for some $\mathfrak p^{(1)},\dots,\mathfrak p^{(N)}\in\mathcal P$ and $a_1,\dots,a_N\in C^\infty(U,\R)$.
\end{definition}

Bounded sets and Lipschitz constants in $\mathcal C^0_{\mathrm{ext}}(E)$ refer to the $C^0$ norm on fields, relative to a smooth reference configuration, and the Euclidean norm on $(\zeta,\vartheta)$. Transport perturbations have the following analytic properties.

\begin{proposition}\label{prop:transport}
The class $\mathcal P$ is a real vector space. For every $\mathfrak p\in\mathcal P$ and every $\SU(2)$ bundle $E$, the following hold.
\begin{enumerate}
\item\label{item:transport-space} $\|\mathfrak p\|_\infty<\infty$, and $\mathfrak p_E$ is equivariant in the sense of \eqref{eq:perturbation-equivariance}.
\item\label{item:transport-smooth} The map $\mathfrak p_E\colon\mathcal C^0_{\mathrm{ext}}(E)\to\mathcal Y^p_{E,\mathrm{ext}}$ is smooth and Lipschitz on bounded sets. At every $\hat{\mathfrak c}\in\mathcal C_{\mathrm{ext}}(E)$, the differential $d\mathfrak p_E(\hat{\mathfrak c})$ restricted to $W^{1,p}$ variations is compact. For a smooth family $\{\mathfrak p_s\}_{s\in S}$, the map $(\hat{\mathfrak c},s)\mapsto\mathfrak p_{s,E}(\hat{\mathfrak c})$ is smooth, and $\mathfrak p_{s,E}$ is Lipschitz on bounded sets, uniformly for $s$ in compact subsets of $S$.
\item\label{item:transport-regularity} At a smooth $\hat{\mathfrak c}$, $\mathfrak p_E^{\mathrm{field}}(\hat{\mathfrak c})$ is smooth, and $d\mathfrak p_E^{\mathrm{field}}(\hat{\mathfrak c})$ maps $W^{m,p}$ variations to $W^{m,p}$ sections for every $m\ge1$.
\item\label{item:transport-bootstrap} Every $W^{1,p}$ solution of \eqref{eq:perturbed} is gauge equivalent to a smooth solution.
\end{enumerate}
\end{proposition}

The class $\mathcal P$ contains enough perturbations in the following sense.

\begin{proposition}\label{prop:transport-existence}
The class $\mathcal P$ of transport perturbations has the following properties.
	\begin{enumerate}
		\item\label{item:transport-approx} Let $E_1,\dots,E_n$ and $\widetilde\pi$ be as in Section~\ref{sec:perturb-setting}. Let $\mathcal K\subset\bigsqcup_{j=1}^n\widetilde\cB^0_{\mathrm{ext}}(E_j)$ be compact and $H$-invariant, and assume that $\mathcal K$ is the image under $\widetilde\pi$ of a compact subset of $\bigsqcup_{j=1}^n\mathcal C^0_{\mathrm{ext}}(E_j)$. Let $\mathfrak p_{\mathcal K}$ be a continuous perturbation on $\mathcal K$ that vanishes on a neighborhood in $\mathcal K$ of $\mathcal K\cap(\mathcal R_\phi\cup\mathcal R_\psi)$. For every $\delta>0$ and $M>\|\mathfrak p_{\mathcal K}\|_{\mathcal K,\infty}$, there is $\mathfrak p'\in\mathcal P$ such that
		\[
 			\|\mathfrak p'\|_\infty\le M,\qquad \|\mathfrak p'-\mathfrak p_{\mathcal K}\|_{\mathcal K,\infty}<\delta.
		\]
		Moreover, $\mathfrak p'$ vanishes on a neighborhood of $\mathcal R_\phi\cup\mathcal R_\psi$ in $\mathcal C^0_{\mathrm{ext}}(E)$ for every $E$.

		\item\label{item:transport-values} Let $\hat{\mathfrak c}$ be a smooth extended configuration on $E$ outside $\mathcal R_\phi\cup\mathcal R_\psi$, and let $\pi$ be a continuous linear map from the subspace of $\mathcal Y_{E,\mathrm{ext}}^p$ fixed by the $\cG\times S^1$ stabilizer of $\hat{\mathfrak c}$ onto a finite-dimensional vector space $Z$.
		Then
		\[
 			\{\pi(\mathfrak p'(\hat{\mathfrak c})):\mathfrak p'\in\mathcal P\}=Z.
		\]
		This remains true if $\mathfrak p'$ is required to vanish near $\mathcal R_\phi\cup\mathcal R_\psi$ on every bundle and on neighborhoods of any prescribed finite collection of smooth orbits distinct from the orbit of $\hat{\mathfrak c}$.

		\item\label{item:transport-derivatives} Let $\hat{\mathfrak c}_1,\dots,\hat{\mathfrak c}_N$ be smooth extended configurations on $E$ outside $\mathcal R_\phi\cup\mathcal R_\psi$, with distinct $\cG\times S^1$ orbits. For each $i$, let $\mathcal U_i$ be a finite-dimensional, stabilizer-invariant space of smooth variations at $\hat{\mathfrak c}_i$ whose intersection with the orbit tangent is zero. Given stabilizer-equivariant linear maps $\mathfrak l_i\colon\mathcal U_i\to\mathcal Y_{E,\mathrm{ext}}^p$ with smooth field components, there is $\mathfrak p'\in\mathcal P$ such that
		\[
 			\mathfrak p'(\hat{\mathfrak c}_i)=0,\qquad d\mathfrak p'_{\hat{\mathfrak c}_i}|_{\mathcal U_i}=\mathfrak l_i, \qquad i=1,\dots,N.
		\]
		Moreover, $\mathfrak p'$ can be chosen to vanish near $\mathcal R_\phi\cup\mathcal R_\psi$ on every bundle and on neighborhoods of any prescribed finite collection of smooth orbits distinct from the orbits of $\hat{\mathfrak c}_1,\dots,\hat{\mathfrak c}_N$.
	\end{enumerate}
\end{proposition}

The construction of $\mathcal P$ and the proofs of Propositions~\ref{prop:transport} and~\ref{prop:transport-existence} are given in Appendix~\ref{sec:app-transport}.

\subsection{Bounds and limits of solutions}\label{sec:bounds-limits}
Recall the $\SU(2)$ bundles $E_\Delta$, $\Delta\in\Z_{\ge0}$, of Section~\ref{sec:cutdown}, with
\[
 \kappa=-c_2(E_\Delta)[X]=x^2+\Delta.
\]
In this subsection, $C$ denotes a constant depending only on the background geometry. In particular, $C$ does not depend on $\Delta$.

Let $\mathfrak p\in\mathcal P$ with $\|\mathfrak p\|_\infty\le C$, and let $\hat{\mathfrak c}=(\mathfrak c,\zeta,\vartheta)$ be a solution of \eqref{eq:perturbed} on $E_\Delta$. Then
\[
 \mathfrak F(\mathfrak c)=\mathfrak p^{\mathrm{field}}(\hat{\mathfrak c}),\qquad
 (\zeta^q-1,\vartheta)=\mathfrak p^{\mathrm{aux}}(\hat{\mathfrak c}).
\]
Hence
\begin{equation}\label{eq:solution-bound}
 \|\mathfrak F(\mathfrak c)\|_{L^\infty}+|\zeta|+|\vartheta|\le C.
\end{equation}

\begin{proposition}\label{prop:bounds}\label{prop:overview-bounds}
Let $\mathfrak c=(A,a,\phi,\psi)$ be a configuration on $E_\Delta$ with $\|\mathfrak F(\mathfrak c)\|_{L^\infty}\le C$. Then
\[
 \|\phi\|_\infty+\|\psi\|_\infty+\|F_A^+\|_\infty+\|F_a^+\|_\infty\le C,\qquad
 \kappa+\|F_A\|_2\le C.
\]
\end{proposition}
\begin{proof}
Since $\|\mathfrak F(\mathfrak c)\|_{L^\infty}\le C$, we have
\[
 |D_{A,a}\phi|+|D_{A,b}\psi|\le C,\qquad
 \bigl|F_A^+-\eps\bigl(\mu_0(\phi)+\mu_0(\psi)\bigr)\bigr|+\bigl|F_a^+-\mu_1(\phi)-i\eta\bigr|\le C.
\]
Let $\Phi:=(\phi,\psi)$, $\langle\Phi\rangle:=(1+|\Phi|^2)^{1/2}$ and $D:=D_{A,a}\oplus D_{A,b}$, so that $|D\Phi|\le C$. Substituting the curvature bounds into the Weitzenb\"ock formulas for $D_{A,a}$ and $D_{A,b}$, by Lemma~\ref{lem:coercive}, we obtain
\[
 \operatorname{Re}\langle D^*D\Phi,\Phi\rangle\ge\operatorname{Re}\langle\nabla^*\nabla\Phi,\Phi\rangle+C^{-1}|\Phi|^4-C|\Phi|^2.
\]

For $r\ge2$, we set $I_r:=\int_X\operatorname{Re}\langle D\Phi,D(\langle\Phi\rangle^{r-2}\Phi)\rangle$. Integrating by parts, we have
\[
 I_r\ge\int_X\langle\Phi\rangle^{r-2}|\nabla\Phi|^2
 +(r-2)\int_X\langle\Phi\rangle^{r-2}|d\langle\Phi\rangle|^2
 +\int_X\langle\Phi\rangle^{r-2}\bigl(C^{-1}|\Phi|^4-C|\Phi|^2\bigr).
\]
Since $D(\langle\Phi\rangle^{r-2}\Phi)=\langle\Phi\rangle^{r-2}D\Phi
+(r-2)\langle\Phi\rangle^{r-3}\rho(d\langle\Phi\rangle)\Phi$, we have
\[
 I_r\le C\int_X\langle\Phi\rangle^{r-2}
 +(r-2)C\int_X\langle\Phi\rangle^{r-2}|d\langle\Phi\rangle|.
\]
The last term is absorbed into the second term of the lower bound. Using the quartic term, Moser iteration gives $\|\Phi\|_\infty\le C$. Hence $\|F_A^+\|_\infty+\|F_a^+\|_\infty\le C$.

By the Chern--Weil formula, we have
\[
 8\pi^2\kappa+\|F_A^-\|_2^2=\|F_A^+\|_2^2\le C.
\]
Since $\kappa\ge x^2>0$, we conclude $\kappa+\|F_A\|_2\le C$.
\end{proof}

For each splitting type $\mathfrak t$, we fix the splitting $E=R\oplus R^{-1}$ and smooth reference connections $\nabla_i^{\mathrm{ref}}$ on $\Lambda_i$, $i=1,2$. We also fix a compact fundamental domain $\widehat J$ of $H^1(X;\Z)$ in $H^1(X;\R)$.

\begin{lemma}\label{lem:abelian-compact}
\begin{enumerate}
\item There are only finitely many splitting types $\mathfrak t$ for which some configuration $\mathfrak c$ of type $\mathfrak t$ satisfies $\|\mathfrak F(\mathfrak c)\|_{L^\infty}\le C$.
\item For each splitting type $\mathfrak t$, the set of configurations $\mathfrak c$ of type $\mathfrak t$ with $\|\mathfrak F(\mathfrak c)\|_{L^\infty}\le C$, in Coulomb gauge relative to $\nabla_1^{\mathrm{ref}},\nabla_2^{\mathrm{ref}}$ and with both harmonic parts in $\widehat J$, has compact closure in $C^0$.
\end{enumerate}
\end{lemma}
\begin{proof}
Let $\mathfrak c$ be a configuration of type $\mathfrak t=(c_1(R),\pm)$ such that $\|\mathfrak F(\mathfrak c)\|_{L^\infty}\le C$. Let $\alpha$ be the harmonic representative of $c_1(R)$ viewed as an element of $H^2(X;\R)$. Let $\alpha^+$ be the $L^2$ projection of $\frac{i}{2\pi}F_R^+$ onto the space of self-dual harmonic forms. Proposition \ref{prop:bounds} implies that $\|\alpha^+\|_2\le C$. Since $\|\alpha^+\|_2^2-\|\alpha^-\|_2^2=c_1(R)^2=\kappa>0$, after changing the value of the constant $C$ (to use a unified symbol for constant), we obtain
\[
\|\alpha\|_2\le C.
\]
The set of harmonic two-forms with $\|\alpha\|_2\le C$ contains only finitely many points of $H^2(X;\Z)$. Since $\Tor H^2(X;\Z)$ is finite, item (i) follows.

Now let $\mathfrak c$ be as in (ii). By Proposition~\ref{prop:bounds}, we have
\[
 \|F_{\nabla_1}^+\|_\infty+\|F_{\nabla_2}^+\|_\infty\le C.
\]
Since $\nabla_i-\nabla_i^{\mathrm{ref}}$ is in Coulomb gauge with harmonic part in $\widehat J$, the elliptic estimate for $d^*\oplus d^+$ gives
\[
 \|\nabla_i-\nabla_i^{\mathrm{ref}}\|_{W^{1,r}}\le C,\qquad i=1,2,\quad r<\infty.
\]

Since $D_{\nabla_1}\phi=\mathfrak F_\phi(\mathfrak c)$ and $D_{\nabla_2}\psi=\mathfrak F_\psi(\mathfrak c)$, Proposition~\ref{prop:bounds} gives
\[
 \|\phi\|_\infty+\|\psi\|_\infty+\|D_{\nabla_1}\phi\|_\infty+\|D_{\nabla_2}\psi\|_\infty\le C.
\]
The elliptic estimate for the Dirac operators gives $\|\phi\|_{W^{1,r}}+\|\psi\|_{W^{1,r}}\le C$. Since $W^{1,r}\hookrightarrow C^0$ is compact for $r>4$, (ii) follows.
\end{proof}

Assume that $x^2>C_{\mathcal R}$ and $\eta\ne\eta_L$, so that by Lemma~\ref{lem:reducible}, \eqref{eq:doublet} has no solutions in $\mathcal R_\phi\cup\mathcal R_\psi$ on any $E_\Delta$. Let $\{\mathfrak p_s\}_{s\in S}$ be a smooth family of transport perturbations as in Definition~\ref{def:transport-family}, with $\|\mathfrak p_s\|_\infty\le C$. Assume that every $\mathfrak p_{s,E}$ vanishes on $\mathcal R_\phi\cup\mathcal R_\psi$.

\begin{proposition}\label{prop:root}\label{prop:overview-uhlenbeck}
Let $s_\ell\to s_\infty$ in $S$, and let $\hat{\mathfrak c}_\ell$ be solutions of \eqref{eq:perturbed} on $E_{\Delta_\ell}$ with $\mathfrak p=\mathfrak p_{s_\ell}$. After passing to a subsequence, $\Delta_\ell=\Delta$ for all $\ell$, and there are $\Delta'\ge\Delta$, a finite set $\Xi\subset X$ and a smooth solution $\hat{\mathfrak c}_\infty\notin\mathcal R_\phi\cup\mathcal R_\psi$ of \eqref{eq:perturbed} on $E_{\Delta'}$ with $\mathfrak p=\mathfrak p_{s_\infty}$ such that the following hold.
\begin{enumerate}
\item After gauge transformations and bundle identifications over $X\setminus\Xi$, for every $1<r<\infty$, we have
\[
 \begin{gathered}
 (A_\ell,\phi_\ell,\psi_\ell)\to(A_\infty,\phi_\infty,\psi_\infty)\quad\text{in }C^0_{\mathrm{loc}}\cap W^{1,r}_{\mathrm{loc}}(X\setminus\Xi),\\
 a_\ell\to a_\infty\quad\text{in }C^0\cap W^{1,r}(X),\qquad
 (\zeta_\ell,\vartheta_\ell)\to(\zeta_\infty,\vartheta_\infty).
 \end{gathered}
\]
\item If $\Delta'=\Delta$, then $\Xi=\emptyset$.
\end{enumerate}
\end{proposition}
\begin{proof}
By \eqref{eq:solution-bound} and Proposition~\ref{prop:bounds}, we have
\[
 \Delta_\ell+\|F_{A_\ell}\|_2\le C,\qquad
 \|F_{A_\ell}^+\|_\infty+\|F_{a_\ell}^+\|_\infty
 +\|\phi_\ell\|_\infty+\|\psi_\ell\|_\infty\le C,\qquad
 |\zeta_\ell|+|\vartheta_\ell|\le C.
\]
After passing to a subsequence, $\Delta_\ell=\Delta$ and
$(\zeta_\ell,\vartheta_\ell)$ converges.

Let $A$ be a $W^{1,2}$ connection on a small ball $B\subset X$ with
$F_A^+\in L^\infty$. By \cite{Uhlenbeck}, if $\|F_A\|_{L^2(B)}$ is small,
then there is a gauge on $B$ in which $d^*A=0$ and
$\|A\|_{L^4(B)}\le C\|F_A\|_{L^2(B)}$. In this gauge, we have
\[
 d^+A=F_A^+-(A\wedge A)^+.
\]
Since $\|A\|_{L^4(B)}$ is small, the quadratic term is absorbed in the
elliptic estimate for $d^*\oplus d^+$. We obtain
$A\in W^{1,3}_{\mathrm{loc}}\subset L^{12}_{\mathrm{loc}}$, and then
\begin{equation}\label{eq:local-connection-bound}
 \|A\|_{W^{1,6}(B')}\le C
\end{equation}
on every smaller ball $B'$, where $C$ depends only on $B'$ and
$\|F_A^+\|_{L^\infty(B)}$.

By \eqref{eq:local-connection-bound}, the connections $A_\ell$ are
bounded in $W^{1,6}$ on small balls on which $\|F_{A_\ell}\|_{L^2}$ is
small. The spinors $\phi_\ell$ and $\psi_\ell$ are bounded and satisfy
Dirac equations with bounded right-hand sides, so they are also bounded
in $W^{1,6}$ on these balls. Since $W^{1,6}\hookrightarrow C^0$ is
compact, the proof of Uhlenbeck compactness \cite{Uhlenbeck,FL98} gives,
after passing to a further subsequence and applying gauge
transformations, a finite set $\Xi\subset X$ and
$\hat{\mathfrak c}_\infty$ such that $\hat{\mathfrak c}_\ell$ converges
away from $\Xi$ to $\hat{\mathfrak c}_\infty$ in the sense of
Definition~\ref{def:convergence-away}. By Lemma~\ref{lem:transport-reg},
under the bundle identifications over $X\setminus\Xi$, we have
\[
 \mathfrak p^{\mathrm{field}}_{s_\ell}(\hat{\mathfrak c}_\ell)\to
 \mathfrak p^{\mathrm{field}}_{s_\infty}(\hat{\mathfrak c}_\infty)
 \quad\text{in }L^r,\qquad 1\le r<\infty.
\]
Hence $\hat{\mathfrak c}_\infty$ is a solution of \eqref{eq:perturbed} on
$X\setminus\Xi$ with $\mathfrak p=\mathfrak p_{s_\infty}$.

Since $F_{A_\infty}\in L^2$, by the classical removal of singularities,
cf.~\cite{OT}, after a gauge transformation, $A_\infty$ extends to a
$W^{1,2}$ connection on a bundle $E_{\Delta'}$ over $X$. Since
$F_{A_\infty}^+\in L^\infty$, \eqref{eq:local-connection-bound} shows
that the extension is continuous. Since $\phi_\infty$ and $\psi_\infty$
are bounded, their Dirac equations hold weakly on $X$, and the elliptic
estimate shows that $\phi_\infty$ and $\psi_\infty$ are continuous. Hence
$\hat{\mathfrak c}_\infty$ extends to a continuous configuration on
$E_{\Delta'}$. By Lemma~\ref{lem:transport-reg}, the extension is a
solution of \eqref{eq:perturbed} with $\mathfrak p=\mathfrak p_{s_\infty}$.
By standard bootstrapping, it is gauge equivalent to a smooth solution,
and the convergence holds in $W^{1,r}_{\mathrm{loc}}(X\setminus\Xi)$ and,
for $a_\ell$, in $W^{1,r}(X)$. This proves (i).

By \eqref{eq:perturbed}, we have $F_{A_\ell}^+=\eps\bigl(\mu_0(\phi_\ell)+\mu_0(\psi_\ell)\bigr)+(\mathfrak p_{s_\ell})_A(\hat{\mathfrak c}_\ell)$. Since the spinors are bounded and converge on $X\setminus\Xi$, we obtain $F_{A_\ell}^+\to F_{A_\infty}^+$ in $L^2$. Since $F_{A_\ell}\to F_{A_\infty}$ in $L^2_{\mathrm{loc}}(X\setminus\Xi)$, the Chern--Weil formula gives
\[
 8\pi^2(\Delta'-\Delta)
 =\lim_{\ell\to\infty}\|F_{A_\ell}^-\|_2^2-\|F_{A_\infty}^-\|_2^2\ge0.
\]
If $\Delta'=\Delta$, then $\|F_{A_\ell}\|_2\to\|F_{A_\infty}\|_2$, so no curvature concentrates at points of $\Xi$. Hence $\Xi=\emptyset$, which proves (ii).

Finally, suppose that $\hat{\mathfrak c}_\infty\in\mathcal R_\phi\cup\mathcal R_\psi$. Since $\mathfrak p_{s_\infty}$ vanishes on $\mathcal R_\phi\cup\mathcal R_\psi$, we have $\mathfrak F(\mathfrak c_\infty)=0$. Since $-c_2(E_{\Delta'})[X]=x^2+\Delta'>C_{\mathcal R}$ and $\eta\ne\eta_L$, this contradicts Lemma~\ref{lem:reducible}.
\end{proof}

\section{The surface \texorpdfstring{$\cM^{\mathrm{cut}}_0$}{M0} and the proof of Proposition~\ref{prop:pure}}\label{sec:assembly}
We perturb the equations so that $\cM^{\mathrm{cut}}_0$ is a closed surface with a
semifree $S^1$ action. The sum of the isotropy weights of its fixed
points vanishes by a topological argument, while the abelian cobordism
shows that it is a nonzero multiple of $\#M^{\mathrm{ab}}_0$.

\subsection{Isotropy weights and the surface \texorpdfstring{$\cM^{\mathrm{cut}}_0$}{M0}}\label{sec:isotropy}
Let $\Sigma$ be an oriented surface with a semifree $S^1$ action, and
let $\mathbf x\in\Sigma$ be an isolated fixed point. We regard
$T_{\mathbf x}\Sigma$ as a complex line, with the complex structure
compatible with the orientation. Since the action is semifree,
$e^{i\theta}\in S^1$ acts on $T_{\mathbf x}\Sigma$ by multiplication by
$e^{iw_{\mathbf x}\theta}$ for some $w_{\mathbf x}\in\{\pm1\}$. We call
$w_{\mathbf x}$ the \emph{isotropy weight} of $\mathbf x$.

\begin{lemma}\label{lem:surface}
If $\Sigma$ is closed and all fixed points of the action are isolated,
then $\sum_{\mathbf x}w_{\mathbf x}=0$.
\end{lemma}
\begin{proof}
Removing small invariant open disks around the fixed points, we obtain a
compact surface $\Sigma'$ on which $S^1$ acts freely. Hence $\Sigma'/S^1$
is a compact oriented one-dimensional manifold, with one boundary point
for each fixed point $\mathbf x$, of sign $-w_{\mathbf x}$. Since the
counting(with sign) of boundary points of a compact oriented one-dimensional manifold is zero, we obtain $\sum_{\mathbf x}w_{\mathbf x}=0$.
\end{proof}

We take the cut-down sections $\tau^\pm$ identically zero. For a
transport perturbation $\mathfrak p$ and $\Delta\in\Z_{\ge0}$, let
$\cM^{\mathrm{cut}}_\Delta(\mathfrak p)$ be the moduli space of the perturbed equations
\eqref{eq:perturbed} on the $\SU(2)$ bundle $E_\Delta$ with
$-c_2(E_\Delta)[X]=x^2+\Delta$:
\[
 \cM^{\mathrm{cut}}_\Delta(\mathfrak p):=\Bigl\{(\mathfrak c,\zeta,\vartheta)\in
 \mathcal C^\circ_{\mathrm{ext}}(E_\Delta):
 \begin{aligned}
 &\mathfrak F(\mathfrak c)=\mathfrak p^{\mathrm{field}}(\mathfrak c,\zeta,\vartheta),\qquad
 0=\mathfrak p^{\mathrm{cut}}(\mathfrak c,\zeta,\vartheta),\\
 &(\zeta^q-1,\vartheta)=\mathfrak p^{\mathrm{aux}}(\mathfrak c,\zeta,\vartheta)
 \end{aligned}\Bigr\}\Big/\cG,
\]
where $\mathfrak F$ is the $\SU(2)\times\U(1)$ Seiberg--Witten map of
Section~\ref{sec:eq-basic}. The circle acts on $\cM^{\mathrm{cut}}_\Delta(\mathfrak p)$ through
$S^1/\{\pm1\}$. The isotropy weights of the fixed points
of $\cM^{\mathrm{cut}}_0(\mathfrak p)$ are taken with respect to this circle.

In the rest of this section, we prove the following proposition.

\begin{proposition}\label{prop:surface}
There are integers $q>0$ and $k\ge0$ and a transport perturbation
$\mathfrak p$, vanishing on the reducible configurations
$\mathcal R_\phi\cup\mathcal R_\psi$, such that the moduli spaces
$\cM^{\mathrm{cut}}_\Delta(\mathfrak p)$ have the following properties.
\begin{enumerate}
\item $\cM^{\mathrm{cut}}_\Delta(\mathfrak p)=\emptyset$ for every $\Delta>0$.
\item $\cM^{\mathrm{cut}}_0(\mathfrak p)$ is a closed oriented smooth surface with a semifree
action of $S^1/\{\pm1\}$ and isolated fixed points.
\item There is $\epsilon_1\in\{\pm1\}$ such that the isotropy weights of
the fixed points satisfy
\[
 \epsilon_1\sum_{\mathbf x\in\cM^{\mathrm{cut}}_0(\mathfrak p)^{S^1}}w_{\mathbf x}
 =q\,\#M^{\mathrm{ab}}_0\ne0,
\]
where $M^{\mathrm{ab}}_0=\coprod_{\mathfrak t\in\mathcal T_*}M^{\mathrm{ab}}_0(\mathfrak t)$
is the finite oriented set of Section~\ref{sec:fixed-classes}.
\end{enumerate}
\end{proposition}

\begin{proof}[Proof of Proposition~\ref{prop:pure}]
Suppose that $\SW_{X,\s}(U^k)\ne0$ for some spin$^c$ structure $\s$
and some $k>0$, and make the choices of Section~\ref{sec:choice}. Let
$\mathfrak p$ be as in Proposition~\ref{prop:surface}. By
Lemma~\ref{lem:surface}, applied to the closed surface $\cM^{\mathrm{cut}}_0(\mathfrak p)$,
we have $\sum_{\mathbf x}w_{\mathbf x}=0$. This contradicts
Proposition~\ref{prop:surface}.
\end{proof}

\subsection{The common perturbation}\label{sec:common}
Recall that $\mathcal T_*=\{(x+t,+):t\in T\}$, and set
\[
 \mathcal T_0:=\bigl\{\mathfrak t:\ \mathfrak t\text{ is the splitting type
 of an $S^1$-fixed solution of }\mathfrak F=0,\ \mathfrak t\notin\mathcal T_*\bigr\}.
\]
By Proposition~\ref{prop:bounds} and
Lemma~\ref{lem:abelian-compact}, $\mathcal T_0$ is finite.
By Lemma~\ref{lem:types}, the fixed-point classes satisfy
\[
 j_*\mathfrak z(f_{\mathfrak t})=0\in
 H_*\bigl((J\times BS^1)\times(J\times BS^1);\Q\bigr),\qquad
 \mathfrak t\in\mathcal T_0.
\]
Hence Proposition~\ref{prop:deletion} gives integers $q>0$ and $k\ge0$
and, for each $\mathfrak t\in\mathcal T_0$, an $S^1\times S^1$-equivariant
perturbation $\mathfrak p_{\mathfrak t}$ on $\mathcal E^0\times\C\times\R^k$
over $J\times J$ such that the system
\[
 \mathcal L_sv+\mathcal Q_s(v)=\mathfrak p^{\mathrm{field}}_{\mathfrak t},\qquad
 0=\mathfrak p^{\mathrm{cut}}_{\mathfrak t},\qquad
 (\zeta^q-1,\vartheta)=\mathfrak p^{\mathrm{aux}}_{\mathfrak t}
\]
has no solution $(s,v,\zeta,\vartheta)$. 

Write the components of $\mathfrak p_{\mathfrak t}$ as
\[
 \mathfrak p_{\mathfrak t}=\bigl(\mathfrak p^{\mathrm{field}}_{\mathfrak t},
 \mathfrak p^{\mathrm{cut}}_{\mathfrak t},\mathfrak p^{\mathrm{aux}}_{\mathfrak t}\bigr),
 \qquad
 \mathfrak p^{\mathrm{field}}_{\mathfrak t}
 =(\mathfrak p_{\nabla_1},\mathfrak p_{\nabla_2},\mathfrak p_{\xi_1},\mathfrak p_{\xi_2}),
\]
according to $\mathcal Y^p_s=L^p(i\Lambda^+)^2\oplus L^p(S^-\otimes\Lambda_{1,s})
\oplus L^p(S^-\otimes\Lambda_{2,s})$. At configurations of type $\mathfrak t$,
we regard $\mathfrak p_{\mathfrak t}$ as a perturbation of the perturbed equation \eqref{eq:perturbed} through the inclusions
$S^-\otimes\Lambda_1\subset S^-\otimes E\otimes L$ and
$S^-\otimes\Lambda_2\subset S^-\otimes E\otimes B$ and the coordinate change
$W_\pm$ of \eqref{eq:W}:
\[
 \mathfrak p_A=\operatorname{diag}(\mathfrak p_R,-\mathfrak p_R),\qquad
 \begin{pmatrix}\mathfrak p_R\\ \mathfrak p_a\end{pmatrix}
 =W_\pm^{-1}\begin{pmatrix}\mathfrak p_{\nabla_1}\\ \mathfrak p_{\nabla_2}\end{pmatrix}.
\]

Choose
\[
 C_*>\max_{\mathfrak t\in\mathcal T_0}\|\mathfrak p_{\mathfrak t}\|_\infty.
\]
Fix a compact fundamental domain $\widehat J$ of $H^1(X;\Z)$ in $H^1(X;\R)$.
For each splitting type $\mathfrak t$, fix a representative splitting
$E=R\oplus R^{-1}$ and the reference connections $\nabla_i^{\mathrm{ref}}$
on $\Lambda_i$. Define the $C^0$ closure
\[
 \mathcal K_{\mathfrak t}:=\overline{\left\{(\mathfrak c,\zeta,\vartheta):
 \begin{aligned}
 &\mathfrak c\text{ has type }\mathfrak t\text{ and is in Coulomb gauge,}\\
 &\text{with both harmonic parts in }\widehat J,\\
 &\|\mathfrak F(\mathfrak c)\|_{L^\infty}\le C_*,\quad
  |(\zeta^q-1,\vartheta)|\le C_*
 \end{aligned}\right\}}.
\]
By Lemma~\ref{lem:abelian-compact} and Proposition~\ref{prop:bounds}, only
finitely many sets $\mathcal K_{\mathfrak t}$ are nonempty, and each
$\mathcal K_{\mathfrak t}$ is compact in $C^0$.

Recall that $H=\SU(2)\times\U(1)\times S^1$ acts on the classes
$[\hat{\mathfrak c}]_{x_0}$ of extended configurations modulo gauge
transformations equal to the identity at $x_0$. Set
\[
 \mathcal K_{C_*}:=H\cdot\bigcup_{\mathfrak t}
 \bigl\{[\hat{\mathfrak c}]_{x_0}:\hat{\mathfrak c}\in\mathcal K_{\mathfrak t}\bigr\},
\]
and define $\mathfrak p_{\mathcal K}$ on $\mathcal K_{C_*}$ by
\[
 \mathfrak p_{\mathcal K}\bigl(h\cdot[\hat{\mathfrak c}]_{x_0}\bigr):=
 \begin{cases}
 h\cdot\mathfrak p_{\mathfrak t}(\hat{\mathfrak c}),&\mathfrak t\in\mathcal T_0,\\
 0,&\mathfrak t\notin\mathcal T_0,
 \end{cases}
 \qquad \hat{\mathfrak c}\in\mathcal K_{\mathfrak t},\ h\in H.
\]

\begin{lemma}\label{lem:p-continuous}
The perturbation $\mathfrak p_{\mathcal K}$ is a continuous
perturbation on $\mathcal K_{C_*}$ in the sense of
Section~\ref{sec:perturb-setting}. It
vanishes on a neighborhood in $\mathcal K_{C_*}$ of
$\mathcal K_{C_*}\cap(\mathcal R_\phi\cup\mathcal R_\psi)$.
\end{lemma}
\begin{proof}
Outside $\mathcal R_\phi\cup\mathcal R_\psi$, every $S^1$-fixed gauge class
has a unique splitting type. Since being of type $\mathfrak t$ is a closed
condition, the images of the sets $\mathcal K_{\mathfrak t}$ are pairwise
disjoint outside $\mathcal R_\phi\cup\mathcal R_\psi$. Since each
$\mathfrak p_{\mathfrak t}$ vanishes on a neighborhood of
$\mathcal R_\phi\cup\mathcal R_\psi$, the definitions of
$\mathfrak p_{\mathcal K}$ agree where these images meet.

Let $\hat{\mathfrak c},\hat{\mathfrak c}'\in\mathcal K_{\mathfrak t}$
lie outside $\mathcal R_\phi\cup\mathcal R_\psi$, and let $(g,u)$ be a gauge
transformation with $\hat{\mathfrak c}'=(g,u)\cdot\hat{\mathfrak c}$. Since the
splitting is unique up to exchange, $(g,u)$
preserves $E=R\oplus R^{-1}$, so $g=\operatorname{diag}(g_R,g_R^{-1})$ with
$g_R\colon X\to S^1$, and $(g,u)$ acts on $\Lambda_1=R\otimes L$ and
$\Lambda_2=R^{\pm1}\otimes B$ by $g_Ru$ and $g_R^{\pm1}$. Since the
coordinates $(s,v)$ of Section~\ref{sec:fd-family} are defined on
$\cG_0$-equivalence classes, $(g,u)$ acts on them through its value at
$x_0$, which lies in $S^1\times S^1$. Since $\mathfrak p_{\mathfrak t}$ is equivariant under
$S^1\times S^1$, we conclude
\[
 \mathfrak p_{\mathfrak t}(\hat{\mathfrak c}')
 =(g,u)\cdot\mathfrak p_{\mathfrak t}(\hat{\mathfrak c}).
\]
Hence $\mathfrak p_{\mathcal K}$ is well defined on the union of the images of the sets
$\mathcal K_{\mathfrak t}$, and so is its extension to
$\mathcal K_{C_*}$ by $H$-equivariance.

Since $\mathcal T_0$ is finite, $H$ is compact and
$\mathcal R_\phi\cup\mathcal R_\psi$ is $H$-invariant, we conclude
that
\[
 \operatorname{supp}\mathfrak p_{\mathcal K}
 =H\cdot\bigcup_{\mathfrak t\in\mathcal T_0}
 \operatorname{supp}\bigl(\mathfrak p_{\mathfrak t}|_{\mathcal K_{\mathfrak t}}\bigr)
\]
is compact and disjoint from $\mathcal R_\phi\cup\mathcal R_\psi$. Hence
$\mathfrak p_{\mathcal K}$ vanishes on a neighborhood of
$\mathcal K_{C_*}\cap(\mathcal R_\phi\cup\mathcal R_\psi)$.

For continuity, let $\hat{\mathfrak c}_\ell\to\hat{\mathfrak c}$ be
representatives of points in the image of
$\mathcal K_{\mathfrak t}$, and write
$\hat{\mathfrak c}_\ell=(g_\ell,u_\ell)\cdot\hat{\mathfrak c}'_\ell$ with
$(g_\ell,u_\ell)\in\cG^1_0$ and
$\hat{\mathfrak c}'_\ell\in\mathcal K_{\mathfrak t}$. After passing
to a subsequence, $\hat{\mathfrak c}'_\ell\to\hat{\mathfrak c}'$. Since
\[
 d g_\ell=g_\ell A'_\ell-A_\ell g_\ell,\qquad
 d u_\ell=u_\ell(a'_\ell-a_\ell),
\]
the gauge transformations are bounded in $C^1$, and a further
subsequence converges to $(g,u)$ with
$\hat{\mathfrak c}=(g,u)\cdot\hat{\mathfrak c}'$. Since $\mathfrak p_{\mathfrak t}$ is continuous
in $C^0$, we conclude
\[
 \mathfrak p_{\mathcal K}(\hat{\mathfrak c}_\ell)
 =(g_\ell,u_\ell)\cdot\mathfrak p_{\mathfrak t}(\hat{\mathfrak c}'_\ell)
 \longrightarrow(g,u)\cdot\mathfrak p_{\mathfrak t}(\hat{\mathfrak c}')
 =\mathfrak p_{\mathcal K}(\hat{\mathfrak c}).
\]
Since $\mathcal K_{C_*}$ is the union of the $H$-translates of
finitely many such images and $H$ is compact, $\mathfrak p_{\mathcal K}$ is
continuous on $\mathcal K_{C_*}$.
\end{proof}

\begin{proposition}\label{prop:common}
There are $\delta>0$ and a transport perturbation $\mathfrak p_0$,
vanishing on $\mathcal R_\phi\cup\mathcal R_\psi$, with
$\|\mathfrak p_0\|_\infty+\delta<C_*$ and the following property. For
every transport perturbation $\mathfrak p_1$ vanishing on
$\mathcal R_\phi\cup\mathcal R_\psi$ with $\|\mathfrak p_1\|_\infty<\delta$ and
every $\Delta\ge0$, every $S^1$-fixed point of
$\cM^{\mathrm{cut}}_\Delta(\mathfrak p_0+\mathfrak p_1)$ has type in $\mathcal T_*$.
\end{proposition}
\begin{proof}
Choose $C_*'$ with
$\|\mathfrak p_{\mathcal K}\|_{\mathcal K_{C_*},\infty}<C_*'<C_*$. By
Lemma~\ref{lem:p-continuous} and Proposition~\ref{prop:transport-existence}, there are transport
perturbations $\mathfrak p_{0,\ell}$, vanishing near
$\mathcal R_\phi\cup\mathcal R_\psi$, with
\[
 \|\mathfrak p_{0,\ell}\|_\infty\le C_*',\qquad
 \|\mathfrak p_{0,\ell}-\mathfrak p_{\mathcal K}\|_{\mathcal K_{C_*},\infty}<1/\ell.
\]
Suppose that, for every $\ell$ with $C_*'+1/\ell<C_*$, the
proposition fails for $\mathfrak p_0=\mathfrak p_{0,\ell}$ and
$\delta=1/\ell$. Then there are transport perturbations $\mathfrak p_{1,\ell}$, vanishing
on $\mathcal R_\phi\cup\mathcal R_\psi$, with
$\|\mathfrak p_{1,\ell}\|_\infty<1/\ell$, and $S^1$-fixed points of
$\cM^{\mathrm{cut}}_{\Delta_\ell}(\mathfrak p_{0,\ell}+\mathfrak p_{1,\ell})$ of types
$\mathfrak t_\ell\notin\mathcal T_*$. By Lemma~\ref{lem:stabilizers}, they are
represented by configurations
$\hat{\mathfrak c}_\ell=(\mathfrak c_\ell,\zeta_\ell,\vartheta_\ell)$ of type
$\mathfrak t_\ell$ in Coulomb gauge with harmonic parts in $\widehat J$. Since
$\|\mathfrak p_{0,\ell}+\mathfrak p_{1,\ell}\|_\infty<C_*$, we have
\[
 |\mathfrak F(\mathfrak c_\ell)|\le C_*,\qquad
 |(\zeta_\ell^q-1,\vartheta_\ell)|\le C_*,
\]
so $\hat{\mathfrak c}_\ell\in\mathcal K_{\mathfrak t_\ell}$. Since only
finitely many sets $\mathcal K_{\mathfrak t}$ are nonempty and each is
compact, after passing to a subsequence, we have
$\mathfrak t_\ell=\mathfrak t\notin\mathcal T_*$ and
$\hat{\mathfrak c}_\ell\to\hat{\mathfrak c}\in\mathcal K_{\mathfrak t}$ in $C^0$. By Lemma~\ref{lem:p-continuous}, we conclude
\[
 \bigl\|(\mathfrak p_{0,\ell}+\mathfrak p_{1,\ell})(\hat{\mathfrak c}_\ell)
 -\mathfrak p_{\mathcal K}(\hat{\mathfrak c})\bigr\|_\infty
 \le\frac2\ell+\|\mathfrak p_{\mathcal K}(\hat{\mathfrak c}_\ell)-\mathfrak p_{\mathcal K}(\hat{\mathfrak c})\|_\infty
 \longrightarrow0,
\]
so $\hat{\mathfrak c}$ is a solution of type $\mathfrak t$ of
\eqref{eq:perturbed} with perturbation $\mathfrak p_{\mathcal K}$, in the sense of
distributions, and by elliptic regularity, it is of class $W^{1,p}$.
If $\mathfrak t\in\mathcal T_0$, then $\mathfrak p_{\mathcal K}=\mathfrak p_{\mathfrak t}$
on this type, which contradicts the choice of $\mathfrak p_{\mathfrak t}$.
Otherwise $\mathfrak p_{\mathcal K}=0$ on this type, and $\hat{\mathfrak c}$ is an
$S^1$-fixed solution of $\mathfrak F=0$ of type $\mathfrak t\notin\mathcal T_*$
outside $\mathcal T_0$, which contradicts the definition of $\mathcal T_0$.
\end{proof}

We fix $\mathfrak p_0$ and $\delta$ as in Proposition~\ref{prop:common}.

\begin{definition}\label{def:admissible}
A transport perturbation $\mathfrak p_1$ is \emph{admissible} if it
vanishes on $\mathcal R_\phi\cup\mathcal R_\psi$ and
$\|\mathfrak p_1\|_\infty<\delta$.
\end{definition}

Since $\mathfrak p_0$ is fixed, for an admissible $\mathfrak p_1$ we write
$\cM^{\mathrm{cut}}_\Delta(\mathfrak p_1)$ for $\cM^{\mathrm{cut}}_\Delta(\mathfrak p_0+\mathfrak p_1)$.

\begin{lemma}\label{lem:admissible}
Let $\mathfrak p_1$ be admissible. Then the following hold.
\begin{enumerate}
\item $\mathfrak p_0+\mathfrak p_1$ vanishes on the reducible
configurations $\mathcal R_\phi\cup\mathcal R_\psi$, and
$\|\mathfrak p_0+\mathfrak p_1\|_\infty<C_*$.
\item No solution of \eqref{eq:perturbed} with
$\mathfrak p=\mathfrak p_0+\mathfrak p_1$ lies in $\mathcal R_\phi\cup\mathcal R_\psi$.
\item Every $S^1$-fixed point of $\cM^{\mathrm{cut}}_\Delta(\mathfrak p_1)$ has type in the
set $\mathcal T_*$.
\end{enumerate}
\end{lemma}
\begin{proof}
Item (i) follows from Definition~\ref{def:admissible} and
$\|\mathfrak p_0\|_\infty+\delta<C_*$. Since $\mathfrak p_0+\mathfrak p_1$
vanishes on $\mathcal R_\phi\cup\mathcal R_\psi$, a solution there would be
a reducible solution of $\mathfrak F=0$, which does not exist by the choice
of $x$ and $\eta$.
This proves (ii). Item (iii) is
Proposition~\ref{prop:common}.
\end{proof}

\subsection{Compactness and vanishing}\label{sec:levels}
Now we will prove the moduli space $\cM^{\mathrm{cut}}_\Delta$ is compact, and will be empty for $\Delta>0$.

Let $\mathcal P_D$ be a smooth finite-dimensional family of admissible
perturbations in the sense of Definition~\ref{def:transport-family}, for
example $\{\mathfrak p_1+\sum_js_j\mathfrak q_j\}_{s\in D}$ with transport
perturbations $\mathfrak q_j$ and a ball $D\subset\R^\ell$.

\begin{lemma}\label{lem:stability}
Let $\mathfrak p_1\in\mathcal P_D$, and let $\Delta\ge0$ with
$\cM^{\mathrm{cut}}_{\Delta'}(\mathfrak p_1)=\emptyset$ for every $\Delta'>\Delta$.
Then there is a compact neighborhood $N$ of $\mathfrak p_1$ in
$\mathcal P_D$ with the following properties.
\begin{enumerate}
\item $\cM^{\mathrm{cut}}_{\Delta'}(\mathfrak p_1')=\emptyset$ for every
$\mathfrak p_1'\in N$ and every $\Delta'>\Delta$.
\item The parametrized moduli space
\[
 \cM^{\mathrm{cut}}_\Delta(N):=\bigl\{(\mathfrak p_1',[\hat{\mathfrak c}]):
 \mathfrak p_1'\in N,\ [\hat{\mathfrak c}]\in\cM^{\mathrm{cut}}_\Delta(\mathfrak p_1')\bigr\}
 \subset N\times\bigl(\mathcal C^\circ_{\mathrm{ext}}(E_\Delta)/\cG\bigr)
\]
is compact, where $\mathcal C^\circ_{\mathrm{ext}}(E_\Delta)/\cG$ carries
the quotient $W^{1,p}$ topology, and so is $\cM^{\mathrm{cut}}_\Delta(\mathfrak p_1)$.
In particular, if $\mathfrak p_{1,\ell}\to\mathfrak p_1$ in $N$ and
$[\hat{\mathfrak c}_\ell]\in\cM^{\mathrm{cut}}_\Delta(\mathfrak p_{1,\ell})$, then
a subsequence of $[\hat{\mathfrak c}_\ell]$ converges to a point of
$\cM^{\mathrm{cut}}_\Delta(\mathfrak p_1)$.
\end{enumerate}
\end{lemma}
\begin{proof}
Since every $\mathfrak p_1'\in\mathcal P_D$ is admissible,
$\mathfrak p_0+\mathfrak p_1'$ vanishes on $\mathcal R_\phi\cup\mathcal R_\psi$
and satisfies $\|\mathfrak p_0+\mathfrak p_1'\|_\infty<C_*$. Hence
Proposition~\ref{prop:root} applies to the family $\mathfrak p_0+\mathcal P_D$.

For (i), suppose that there are parameters
$\mathfrak p_{1,\ell}\to\mathfrak p_1$ in $\mathcal P_D$ and points
$[\hat{\mathfrak c}_\ell]\in\cM^{\mathrm{cut}}_{\Delta_\ell}(\mathfrak p_{1,\ell})$ with
$\Delta_\ell>\Delta$. By Proposition~\ref{prop:root}, after passing to a
subsequence, $\Delta_\ell$ is constant and the sequence has an Uhlenbeck
limit, which is a point of $\cM^{\mathrm{cut}}_{\Delta'}(\mathfrak p_1)$ with
$\Delta'\ge\Delta_\ell>\Delta$. This contradicts the hypothesis on
$\mathfrak p_1$. Hence (i) holds on some compact neighborhood $N$ of
$\mathfrak p_1$.

For (ii), let $[\hat{\mathfrak c}_\ell]\in\cM^{\mathrm{cut}}_\Delta(\mathfrak p_{1,\ell})$
with $\mathfrak p_{1,\ell}\in N$. After passing to a subsequence,
$\mathfrak p_{1,\ell}\to\mathfrak p_1'\in N$. By
Proposition~\ref{prop:root}, a subsequence has an Uhlenbeck
limit $\hat{\mathfrak c}_\infty$, which is a point of
$\cM^{\mathrm{cut}}_{\Delta'}(\mathfrak p_1')$ with $\Delta'\ge\Delta$. Since
$\cM^{\mathrm{cut}}_{\Delta'}(\mathfrak p_1')=\emptyset$ for $\Delta'>\Delta$, we
have $\Delta'=\Delta$, so by Proposition~\ref{prop:root} the convergence is
global, and $[\hat{\mathfrak c}_\ell]$ converges to
$[\hat{\mathfrak c}_\infty]\in\cM^{\mathrm{cut}}_\Delta(\mathfrak p_1')$. Hence
$\cM^{\mathrm{cut}}_\Delta(N)$ is sequentially compact. This proves (ii).
\end{proof}

Let $\hat{\mathfrak c}=(\mathfrak c,\zeta,\vartheta)$ represent a point of
$\cM^{\mathrm{cut}}_\Delta(\mathfrak p_1)$, with $\mathfrak c=(A,a,\phi,\psi)$. The
infinitesimal gauge action at $\mathfrak c$ is
\[
 \mathcal D_{0,\mathfrak c}(\dot g,\dot u)
 =\bigl(-d_A\dot g,\ -d\dot u,\ (\dot g+\dot u)\phi,\ \dot g\psi\bigr),
\]
extended by zero on $(\zeta,\vartheta)$. The gauge-fixed linearization at
$\hat{\mathfrak c}$ is
\[
 \mathcal D=(\mathcal D_{0,\mathfrak c}^*,\mathcal D_1)\colon
 T_{\hat{\mathfrak c}}\longrightarrow
 L^p\bigl(X;\su(E)\oplus i\R\bigr)\oplus\mathcal Y^p_{E,\mathrm{ext}},
\]
where $T_{\hat{\mathfrak c}}$ is the extended tangent space,
$\mathcal D_{0,\mathfrak c}^*$ is the $L^2$ adjoint of
$\mathcal D_{0,\mathfrak c}$ and, since $\tau\equiv0$, $\mathcal D_1$ is the
differential at $\hat{\mathfrak c}$ of the map
\begin{equation}\label{eq:equation-map}
 \hat{\mathfrak c}'\longmapsto
 \bigl(\mathfrak F(\mathfrak c'),\ 0,\ \zeta'^q-1,\ \vartheta'\bigr)
 -(\mathfrak p_0+\mathfrak p_1)(\hat{\mathfrak c}')
 \in\mathcal Y^p_{E,\mathrm{ext}}.
\end{equation}
By Proposition~\ref{prop:transport}, $d(\mathfrak p_0+\mathfrak p_1)$ is
compact, so $\mathcal D$ is a Fredholm operator with the index of the
unperturbed operator, which is $2-4\Delta$ by Lemma~\ref{lem:vdim}.

\begin{lemma}\label{lem:target-onto}
At every point of $\cM^{\mathrm{cut}}_\Delta(\mathfrak p_1)$, the summand
$\mathcal Y^p_{E,\mathrm{ext}}$ of the target
$L^p(X;\su(E)\oplus i\R)\oplus\mathcal Y^p_{E,\mathrm{ext}}$ of $\mathcal D$
maps onto $\operatorname{coker}\mathcal D$.
\end{lemma}
\begin{proof}
Since $\cG$ acts freely on $\mathcal C^\circ$, the elliptic self-adjoint
operator $\mathcal D_{0,\mathfrak c}^*\mathcal D_{0,\mathfrak c}$ is
invertible. Since \eqref{eq:perturbed} is gauge equivariant and
$\hat{\mathfrak c}$ is a solution, we have
$\mathcal D_1\mathcal D_{0,\mathfrak c}=0$. Hence, for $\varsigma$ in the
target of $\mathcal D_{0,\mathfrak c}^*$, we conclude
\[
 \mathcal D\bigl(\mathcal D_{0,\mathfrak c}
 (\mathcal D_{0,\mathfrak c}^*\mathcal D_{0,\mathfrak c})^{-1}\varsigma\bigr)
 =(\varsigma,0).
\]
This shows that $L^p\bigl(X;\su(E)\oplus i\R\bigr)\oplus0\subset\im\mathcal D$.
Since $(\varsigma,y)-(0,y)=(\varsigma,0)$ for every $(\varsigma,y)$ in the
target of $\mathcal D$, the summand $\mathcal Y^p_{E,\mathrm{ext}}$ maps onto
$\operatorname{coker}\mathcal D$.
\end{proof}

Let $\mathfrak p_1$ be admissible, and let
$\mathfrak q_1,\dots,\mathfrak q_\ell$ be transport perturbations vanishing
near $\mathcal R_\phi\cup\mathcal R_\psi$. We consider pairs
$(\hat{\mathfrak c},s)\in\mathcal C^\circ_{\mathrm{ext}}(E_\Delta)\times\R^\ell$
satisfying
\begin{equation}\label{eq:parametrized}
 \mathfrak F_{\mathrm{ext}}(\hat{\mathfrak c})
 =\Bigl(\mathfrak p_0+\mathfrak p_1+\sum_{j=1}^\ell s_j\mathfrak q_j\Bigr)(\hat{\mathfrak c}).
\end{equation}
We call \eqref{eq:parametrized} the \emph{parametrized equations}. Their
solutions with $s=0$ are the points of
$\cM^{\mathrm{cut}}_\Delta(\mathfrak p_1)$.

\begin{lemma}\label{lem:free-transverse}
Let $Z\subset\cM^{\mathrm{cut}}_\Delta(\mathfrak p_1)$ be a compact subset
with a neighborhood on which $S^1/\{\pm1\}$ acts freely, and let
$\mathfrak c_1,\dots,\mathfrak c_m$ be smooth configurations outside this
neighborhood. Then there are $\mathfrak q_1,\dots,\mathfrak q_\ell$ as
above, vanishing near the orbits of $\mathfrak c_1,\dots,\mathfrak c_m$,
such that the parametrized equations \eqref{eq:parametrized} are
transverse at every solution near $Z\times\{0\}$.
\end{lemma}
\begin{proof}
Let $[\hat{\mathfrak c}]\in Z$, and let $\mathcal D$ be the gauge-fixed
linearization at $\hat{\mathfrak c}$. Since $S^1/\{\pm1\}$ acts freely near
$Z$, the stabilizer of $\hat{\mathfrak c}$ in $\cG\times S^1$ is
$\{1,(-\id_E,-1,-1)\}$, which, by \eqref{eq:perturbation-target-action}, acts trivially on
$\mathcal Y^p_{E,\mathrm{ext}}$.

By Lemma~\ref{lem:target-onto} and Proposition~\ref{prop:transport-existence},
there are transport perturbations
$\mathfrak q^{\hat{\mathfrak c}}_1,\dots,\mathfrak q^{\hat{\mathfrak c}}_N$,
vanishing near $\mathcal R_\phi\cup\mathcal R_\psi$ and near the orbits of
$\mathfrak c_1,\dots,\mathfrak c_m$, such that
\[
 \im\mathcal D+\operatorname{span}\bigl\{\mathfrak q^{\hat{\mathfrak c}}_j(\hat{\mathfrak c})\bigr\}
 =L^p\bigl(X;\su(E)\oplus i\R\bigr)\oplus\mathcal Y^p_{E,\mathrm{ext}}.
\]
Since $Z$ is compact, we obtain the claim.
\end{proof}

\begin{lemma}\label{lem:empty}
There is an arbitrarily small admissible $\mathfrak p_1$ such that the
moduli spaces $\cM^{\mathrm{cut}}_\Delta(\mathfrak p_1)$ are empty for every
$\Delta>0$. For such $\mathfrak p_1$, the moduli space
$\cM^{\mathrm{cut}}_0(\mathfrak p_1)$ is compact.
\end{lemma}
\begin{proof}
Since $\|\mathfrak p_0+\mathfrak p_1\|_\infty<C_*$, points of
$\cM^{\mathrm{cut}}_\Delta(\mathfrak p_1)$ are represented by configurations on
$E_\Delta$ with $\|\mathfrak F(\mathfrak c)\|_{L^\infty}\le C_*$. By
Proposition~\ref{prop:bounds}, we have $x^2+\Delta\le C'$ for a constant
$C'$ depending only on $C_*$. Hence $\cM^{\mathrm{cut}}_\Delta(\mathfrak p_1)=\emptyset$
for $\Delta>C'-x^2$ and every admissible $\mathfrak p_1$. We make
$\cM^{\mathrm{cut}}_\Delta(\mathfrak p_1)$ empty for $\Delta>0$ in descending order of
$\Delta$, starting from $\mathfrak p_1=0$. Suppose that $\Delta>0$ and that
$\cM^{\mathrm{cut}}_{\Delta'}(\mathfrak p_1)=\emptyset$ for every $\Delta'>\Delta$.

By Lemma~\ref{lem:stability}, $\cM^{\mathrm{cut}}_\Delta(\mathfrak p_1)$ is
compact. Every type in $\mathcal T_*$ has charge $x^2$, while
$E_\Delta$ has charge $x^2+\Delta\ne x^2$. Since every $S^1$-fixed point
has type in $\mathcal T_*$ by Lemma~\ref{lem:admissible}, no point of
$\cM^{\mathrm{cut}}_\Delta(\mathfrak p_1)$ is fixed by $S^1$. Since the
action of $S^1/\{\pm1\}$ is semifree, it is free on
$\cM^{\mathrm{cut}}_\Delta(\mathfrak p_1)$.

Let $\mathfrak q_1,\dots,\mathfrak q_\ell$ be the transport perturbations of
Lemma~\ref{lem:free-transverse} with $Z=\cM^{\mathrm{cut}}_\Delta(\mathfrak p_1)$
and $m=0$. Since every $\mathfrak q_j$ vanishes near
$\mathcal R_\phi\cup\mathcal R_\psi$ and $\|\mathfrak p_1\|_\infty<\delta$, there
is a ball $D\subset\R^\ell$ around $0$ such that
$\mathfrak p_1+\sum_js_j\mathfrak q_j$ is admissible for every $s\in D$. By
Lemma~\ref{lem:stability}, applied to this family, after shrinking $D$,
we have
$\cM^{\mathrm{cut}}_{\Delta'}\bigl(\mathfrak p_1+\sum_js_j\mathfrak q_j\bigr)=\emptyset$ for
every $\Delta'>\Delta$ and $s\in D$, and the points of the parametrized
moduli space
\[
 \cM^{\mathrm{cut}}_\Delta(D):=\Bigl\{(s,[\hat{\mathfrak c}]):\ s\in D,\
 [\hat{\mathfrak c}]\in\cM^{\mathrm{cut}}_\Delta\Bigl(\mathfrak p_1+\sum_js_j\mathfrak q_j\Bigr)\Bigr\}
\]
lie near $Z\times\{0\}$. Hence, by Lemma~\ref{lem:free-transverse} and
Lemma~\ref{lem:vdim}, $\cM^{\mathrm{cut}}_\Delta(D)$ is a smooth manifold of dimension
$2-4\Delta+\dim D<\dim D$. By Sard's theorem, a generic $s\in D$ does not lie in the image of
the projection $\cM^{\mathrm{cut}}_\Delta(D)\to D$. We replace
$\mathfrak p_1$ by $\mathfrak p_1+\sum_js_j\mathfrak q_j$ for such a small
$s$. Then $\cM^{\mathrm{cut}}_{\Delta'}(\mathfrak p_1)=\emptyset$ for every
$\Delta'\ge\Delta$, which completes the induction step.

Each step changes $\mathfrak p_1$ by an arbitrarily small perturbation.
After the step for $\Delta=1$, we have $\cM^{\mathrm{cut}}_\Delta(\mathfrak p_1)=\emptyset$
for every $\Delta>0$, and
$\cM^{\mathrm{cut}}_0(\mathfrak p_1)$ is compact by Lemma~\ref{lem:stability}.
\end{proof}

\subsection{The fixed points}\label{sec:fixed-points}
Let $\mathfrak p_1$ be admissible, and let $\mathfrak t\in\mathcal T_*$. An
extended configuration $\hat{\mathfrak c}=(\mathfrak c,\zeta,\vartheta)$ has
\emph{type $\mathfrak t$} if $\mathfrak c$ has type $\mathfrak t$. At such
$\hat{\mathfrak c}$, by \eqref{eq:weights}, the extended
$\SU(2)\times\U(1)$ Seiberg--Witten map $\mathfrak F_{\mathrm{ext}}$ and the
equivariant perturbation $\mathfrak p_0+\mathfrak p_1$ take values in the
part of weight zero of $\mathcal Y^p_{E,\mathrm{ext}}$. The
\emph{invariant equations} of type $\mathfrak t$ are
\begin{equation}\label{eq:invariant}
 \mathfrak F_{\mathrm{ext}}(\hat{\mathfrak c})=(\mathfrak p_0+\mathfrak p_1)(\hat{\mathfrak c}),
 \qquad \hat{\mathfrak c}\text{ of type }\mathfrak t,
\end{equation}
with target the part of weight zero of $\mathcal Y^p_{E,\mathrm{ext}}$.

We write \eqref{eq:invariant} in the coordinates
$v=(\alpha_1,\alpha_2,\xi_1,\xi_2)$ of Section~\ref{sec:fd-family} at
$\lambda=0$. Let $\mathfrak p_R$ be the $R$-entry of the component
$\mathfrak p_A$ of $\mathfrak p_0+\mathfrak p_1$, and let $\mathfrak p_{\xi_1}$
and $\mathfrak p_{\xi_2}$ be the components of $\mathfrak p_\phi$ and
$\mathfrak p_\psi$ in $S^-\otimes\Lambda_1$ and $S^-\otimes\Lambda_2$. Set
\[
 \mathfrak p^{\mathrm{inv},\mathrm{field}}
 :=(\mathfrak p_{\nabla_1},\mathfrak p_{\nabla_2},\mathfrak p_{\xi_1},\mathfrak p_{\xi_2}),
 \qquad
 \begin{pmatrix}\mathfrak p_{\nabla_1}\\ \mathfrak p_{\nabla_2}\end{pmatrix}
 :=W_+\begin{pmatrix}\mathfrak p_R\\ \mathfrak p_a\end{pmatrix},
\]
and let $\mathfrak p^{\mathrm{inv},\mathrm{cut}}$ and
$\mathfrak p^{\mathrm{inv},\mathrm{aux}}$ be the parts of weight zero of
$\mathfrak p^{\mathrm{cut}}$ and $\mathfrak p^{\mathrm{aux}}$. By
\eqref{eq:fixed-identity}, the invariant equations of type $\mathfrak t$
read
\[
 \mathcal L_sv+\mathcal Q_s(v)=\mathfrak p^{\mathrm{inv},\mathrm{field}},\qquad
 0=\mathfrak p^{\mathrm{inv},\mathrm{cut}},\qquad
 (\zeta^q-1,\vartheta)=\mathfrak p^{\mathrm{inv},\mathrm{aux}}.
\]

\begin{lemma}\label{lem:invariant}
Let $\mathfrak p_1$ be admissible.
\begin{enumerate}
\item The zeros of the invariant equations of the types in $\mathcal T_*$
are the $S^1$-fixed points of $\cM^{\mathrm{cut}}_0(\mathfrak p_1)$.
\item For $\mathfrak t\in\mathcal T_*$, the invariant equations of type
$\mathfrak t$ have index zero.
\end{enumerate}
\end{lemma}
\begin{proof}
Let $\mathbf x\in\cM^{\mathrm{cut}}_0(\mathfrak p_1)$ be an $S^1$-fixed
point. By Lemma~\ref{lem:admissible}~(iii), its splitting type
$\mathfrak t$ lies in $\mathcal T_*$. By
Lemma \ref{lem:stabilizers} (i), choose a configuration
$\hat{\mathfrak c}=(\mathfrak c,\zeta,\vartheta)$ representing
$\mathbf x$, so that $\mathfrak c$ is of type $\mathfrak t$. At
$\hat{\mathfrak c}$, being equivariant forces the components of nonzero weight
of both $\mathfrak F_{\mathrm{ext}}$ and $\mathfrak p_0+\mathfrak p_1$ to
vanish. Thus the full equations \eqref{eq:perturbed}, with
$\mathfrak p=\mathfrak p_0+\mathfrak p_1$, reduce to the invariant
equations \eqref{eq:invariant} of type $\mathfrak t$.
Conversely, a zero $\hat{\mathfrak c}$ of \eqref{eq:invariant} of type
$\mathfrak t\in\mathcal T_*$ solves the full equations and represents
an $S^1$-fixed gauge class: the action $T_\theta$ of
Section~\ref{sec:abelian} fixes $\mathfrak c$ and acts trivially on
$(\zeta,\vartheta)$. This proves (i).

By Lemma~\ref{lem:P-index}, the system $\mathcal L_sv+\mathcal Q_s(v)=0$,
$\tau_s(v)=0$ of type $\mathfrak t$ at $\lambda=0$, over $J\times J$ modulo
$S^1\times S^1$, has index zero. By Proposition~\ref{prop:transport},
$d(\mathfrak p_0+\mathfrak p_1)$ is compact, and \eqref{eq:auxiliary} adds as
many equations as variables. Hence the invariant equations have index
zero. This proves (ii).
\end{proof}

Let $\mathfrak t\in\mathcal T_*$. For $r\in[0,1]$, we consider the equations
\[
 \mathfrak F_{\mathrm{ext}}(\hat{\mathfrak c})=r(\mathfrak p_0+\mathfrak p_1)(\hat{\mathfrak c}),\qquad
 \hat{\mathfrak c}\text{ of type }\mathfrak t.
\]
In the coordinates above, they read
\begin{equation}\label{eq:invariant-homotopy}
 \mathcal L_sv+\mathcal Q_s(v)=r\mathfrak p^{\mathrm{inv},\mathrm{field}},\qquad
 0=r\mathfrak p^{\mathrm{inv},\mathrm{cut}},\qquad
 (\zeta^q-1,\vartheta)=r\mathfrak p^{\mathrm{inv},\mathrm{aux}}.
\end{equation}
At $r=1$, these are the invariant equations of type $\mathfrak t$.

As in the definition of admissible families in Section~\ref{sec:abelian-cobordism}, we restrict $(\zeta,\vartheta)$ to closed disks $D_\C\subset\C$ and $D_\R^k\subset\R^k$. Here we take their radii $R_\C>(1+C_*)^{1/q}$ and $R_\R>C_*$, so that no solution of \eqref{eq:invariant-homotopy} lies on their boundaries.

\begin{lemma}\label{lem:homotopy-assumptions}
Let $\mathfrak p_1$ be admissible. Then the solutions of
$\mathcal L_sv+\mathcal Q_s(v)=r\mathfrak p^{\mathrm{inv},\mathrm{field}}$
with $r\in[0,1]$ and $(\zeta,\vartheta)\in D_\C\times D_\R^k$ form a
compact set disjoint from $\mathcal R_\phi\cup\mathcal R_\psi$. Every
solution of \eqref{eq:invariant-homotopy} satisfies $|\zeta|<R_\C$ and
$|\vartheta|<R_\R$.
\end{lemma}
\begin{proof}
Every solution of
$\mathcal L_sv+\mathcal Q_s(v)=r\mathfrak p^{\mathrm{inv},\mathrm{field}}$
satisfies
$\mathfrak F(\mathfrak c)=r\mathfrak p^{\mathrm{field}}(\hat{\mathfrak c})$
with $\mathfrak p=\mathfrak p_0+\mathfrak p_1$. Since $\mathfrak p_1$ is
admissible, we have $\|\mathfrak p_0+\mathfrak p_1\|_\infty<C_*$. Hence
$\|\mathfrak F(\mathfrak c)\|_{L^\infty}\le C_*$. By
Lemma~\ref{lem:abelian-compact}, every sequence of solutions with
$r\in[0,1]$ and $(\zeta,\vartheta)\in D_\C\times D_\R^k$ has a
subsequence that converges in $C^0$. By the elliptic estimate for
$\mathcal L_s$, the subsequence converges in $W^{1,p}$, and the limit is
a solution. Since $\mathfrak p_0+\mathfrak p_1$ vanishes on
$\mathcal R_\phi\cup\mathcal R_\psi$, a solution there would be a reducible
solution of $\mathfrak F=0$, which does not exist by the choice of $x$
and $\eta$.

Every solution of \eqref{eq:invariant-homotopy} satisfies
$|(\zeta^q-1,\vartheta)|\le C_*$. Therefore, we conclude
$|\zeta|^q\le1+C_*<R_\C^q$ and $|\vartheta|\le C_*<R_\R$.
\end{proof}

Let $\mathfrak p_1$ be admissible. At an $S^1$-fixed point $\mathbf x$ of
$\cM^{\mathrm{cut}}_0(\mathfrak p_1)$ at which the invariant equations are transverse, we
write $\epsilon_{\mathbf x}\in\{\pm1\}$ for the sign of $\mathbf x$ as a zero
of the invariant equations. Here, as in Section~\ref{sec:zero-classes},
the domain and the target are oriented by the orientation of $J\times J$,
the homology orientation on $\mathcal H^+_g(X;i\R)^2$ and the complex
structures of the spinor and cut-down blocks.

\begin{proposition}\label{prop:abelian-to-fixed}
Let $\mathfrak p_1$ be admissible, and suppose that the invariant
equations of every type in $\mathcal T_*$ are transverse. Then
\[
 \sum_{\mathbf x}\epsilon_{\mathbf x}=q\,\#M^{\mathrm{ab}}_0,
\]
where the sum is over the $S^1$-fixed points $\mathbf x$ of
$\cM^{\mathrm{cut}}_0(\mathfrak p_1)$, and $M^{\mathrm{ab}}_0$ is the finite
oriented set of Proposition~\ref{prop:abelian-endpoint-count}.
\end{proposition}
\begin{proof}
Fix $\mathfrak t\in\mathcal T_*$. Since $\mathfrak p_0$ and $\mathfrak p_1$
are transport perturbations, $\mathfrak p^{\mathrm{inv},\mathrm{field}}$,
$\mathfrak p^{\mathrm{inv},\mathrm{cut}}$ and
$\mathfrak p^{\mathrm{inv},\mathrm{aux}}$ are equivariant under
$S^1\times S^1$, and
$\mathcal Q_s-r\mathfrak p^{\mathrm{inv},\mathrm{field}}$ satisfies (Q1) and
(Q2). By Lemma~\ref{lem:homotopy-assumptions}, the family
\eqref{eq:invariant-homotopy}, $r\in[0,1]$, is admissible. By
Lemma~\ref{lem:P-index}, we have $\dim\mathbb A=\rank_\R\mathcal Z$.

We choose the data of Sections~\ref{sec:fd-family}
and~\ref{sec:zero-classes} so that they serve both for the deformation
family of type $\mathfrak t$, $\lambda\in[0,1]$, and for the family
\eqref{eq:invariant-homotopy}, $r\in[0,1]$. This is possible since, by
Lemmas~\ref{lem:abelian-deformation} and~\ref{lem:homotopy-assumptions},
the solutions of $\mathcal L_sv+\mathcal Q_s(v)=0$, $\lambda\in[0,1]$, and
of $\mathcal L_sv+\mathcal Q_s(v)=r\mathfrak p^{\mathrm{inv},\mathrm{field}}$,
$r\in[0,1]$, form compact sets disjoint from
$\mathcal R_\phi\cup\mathcal R_\psi$, and $\mathcal L_s$ does not depend on
$\lambda$ or $r$.

Let $f_{\mathfrak t}$ be the section of $\mathcal Z\to\mathbb A$ obtained
from the thickened Kuranishi map of the system
$\mathcal L_sv+\mathcal Q_s(v)=0$, $\tau_s(v)=0$ of type $\mathfrak t$ at
$\lambda=0$, and let $h_0$ be the small section of
Section~\ref{sec:zero-classes} with
$M^{\mathrm{ab}}_0(\mathfrak t)=(f_{\mathfrak t}+h_0)^{-1}(0)$. By
Theorem~\ref{prop:abelian-cobordism}, the signed count
$\#M^{\mathrm{ab}}_0(\mathfrak t)=\deg\mathfrak z(f_{\mathfrak t})$ does not
depend on these data. At $r=0$, the
auxiliary equations are decoupled from the other equations, so the
thickened section of the family at $r=0$ is
\[
 (f_{\mathfrak t},\ \zeta^q-1,\ \vartheta)
 \qquad\text{on }\mathbb A\times D_\C\times D_\R^k.
\]
Let $\chi$ be a cutoff function on $D_\C\times D_\R^k$ that is equal to one
near the zeros of $(\zeta^q-1,\vartheta)$ and vanishes near the boundary.
We take the small section $(\chi h_0,0,0)$ at $r=0$. Its zero set is
$M^{\mathrm{ab}}_0(\mathfrak t)\times\{\zeta^q=1\}\times\{0\}$. Since
$R_\C>1$, the function $\zeta^q-1$ has $q$ simple zeros in $D_\C$, each of
positive local degree, so this zero set has signed count
$q\,\#M^{\mathrm{ab}}_0(\mathfrak t)$.

At $r=1$, the invariant equations of type $\mathfrak t$ are transverse by
hypothesis. Hence, by Lemma~\ref{lem:cut-class}, we may take $h=0$ at
$r=1$, and the zero sets at $r=0$ and $r=1$ are joined by a compact
oriented one-dimensional cobordism, so they have the same signed count.
By Lemma~\ref{lem:invariant}, the zeros at $r=1$ are the $S^1$-fixed
points of $\cM^{\mathrm{cut}}_0(\mathfrak p_1)$ of type $\mathfrak t$. By
definition, the sign of such a point $\mathbf x$ is $\epsilon_{\mathbf x}$.
Therefore, we conclude
\[
 \sum_{\mathbf x\text{ of type }\mathfrak t}\epsilon_{\mathbf x}
 =q\,\#M^{\mathrm{ab}}_0(\mathfrak t).
\]
Summing over $\mathfrak t\in\mathcal T_*$ and using
$M^{\mathrm{ab}}_0=\coprod_{\mathfrak t\in\mathcal T_*}M^{\mathrm{ab}}_0(\mathfrak t)$,
we conclude $\sum_{\mathbf x}\epsilon_{\mathbf x}=q\,\#M^{\mathrm{ab}}_0$.
\end{proof}

Let $\mathfrak p_1$ be admissible, and let $\mathbf x$ be an $S^1$-fixed
point of $\cM^{\mathrm{cut}}_0(\mathfrak p_1)$. As in the proof of
Lemma~\ref{lem:invariant}, $\mathbf x$ is represented by an extended
configuration $\hat{\mathfrak c}$ of a type $\mathfrak t\in\mathcal T_*$,
and by Proposition~\ref{prop:transport}, we may take $\hat{\mathfrak c}$ to
be smooth.

Since $\hat{\mathfrak c}$ has type $\mathfrak t=(x+t,+)$, it is fixed by the
action
\[
 T_\theta(A,a,\phi,\psi)=(g_\theta,u_\theta)\cdot(A,a,\phi,e^{i\theta}\psi),
 \qquad
 g_\theta=\operatorname{diag}(e^{-i\theta},e^{i\theta}),\quad
 u_\theta=e^{i\theta},
\]
that is,
$(g_\theta,u_\theta,e^{i\theta})$ stabilizes $\hat{\mathfrak c}$. Since $\cG$
acts freely on $\mathcal C^\circ$, it is the only element of the
stabilizer with $S^1$-component $e^{i\theta}$. Hence the stabilizer of
$\hat{\mathfrak c}$ in $\cG\times S^1$ is
\[
 \operatorname{Stab}(\hat{\mathfrak c})
 =\bigl\{(g_\theta,u_\theta,e^{i\theta}):\theta\in\R\bigr\}.
\]
Let $\mathcal D$ be the gauge-fixed linearization at $\hat{\mathfrak c}$. The group $\operatorname{Stab}(\hat{\mathfrak c})$
acts on the domain and the target of $\mathcal D$, and $\mathcal D$ commutes
with this action. Splitting by weights, we obtain
\[
 \mathcal D=\mathcal D^{\mathrm{inv}}\oplus\mathcal D^{\mathrm{mov}},
\]
where $\mathcal D^{\mathrm{inv}}$ is the part of weight zero and
$\mathcal D^{\mathrm{mov}}$ is the part of nonzero weight. The subspace of
$\mathcal Y^p_{E,\mathrm{ext}}$ fixed by $\operatorname{Stab}(\hat{\mathfrak c})$
is its part of weight zero. By \eqref{eq:weights}, the part of weight zero of the domain of $\mathcal D$ is the tangent space of the configurations of type $\mathfrak t$. Hence $\mathcal D^{\mathrm{inv}}$ is the linearization of the invariant equations. By \eqref{eq:weights}, $S^1$
acts on the domain and the target of $\mathcal D^{\mathrm{mov}}$ with
weight $2$. We give them the complex structure of this action, so that
$\mathcal D^{\mathrm{mov}}$ is complex linear. By
Lemma~\ref{lem:invariant} and Lemma~\ref{lem:vdim}, we have
\[
 \operatorname{ind}\mathcal D^{\mathrm{inv}}=0,\qquad
 \operatorname{ind}\mathcal D=\operatorname{vdim}\cM^{\mathrm{cut}}_0=2,\qquad\text{so}\qquad
 \operatorname{ind}_\C\mathcal D^{\mathrm{mov}}=1.
\]

\begin{lemma}\label{lem:moving-onto}
Let $\mathfrak p_1$ be admissible, let $\mathbf x$ be an $S^1$-fixed point
of $\cM^{\mathrm{cut}}_0(\mathfrak p_1)$ at which the operator $\mathcal D^{\mathrm{inv}}$
is an isomorphism, and let $\mathbf x'_1,\dots,\mathbf x'_m$ be other $S^1$-fixed points of
$\cM^{\mathrm{cut}}_0(\mathfrak p_1)$. Then there is a transport perturbation
$\mathfrak q$ with the following properties.
\begin{enumerate}
\item $\mathfrak q$ vanishes at $\mathbf x$, near
$\mathcal R_\phi\cup\mathcal R_\psi$ and near the orbits of
$\mathbf x'_1,\dots,\mathbf x'_m$.
\item For every sufficiently small $s\ne0$, the gauge-fixed
linearization $\mathcal D_s$ at $\mathbf x$ of \eqref{eq:perturbed} with
$\mathfrak p=\mathfrak p_0+\mathfrak p_1+s\mathfrak q$ is onto, and
$\ker\mathcal D_s$ is a complex line in the domain of
$\mathcal D^{\mathrm{mov}}$.
\end{enumerate}
\end{lemma}
\begin{proof}
By Proposition~\ref{prop:transport} and elliptic regularity,
$K^{\mathrm{mov}}:=\ker\mathcal D^{\mathrm{mov}}$ consists of smooth
variations. By Lemma~\ref{lem:target-onto} and equivariance, the part
of $\mathcal Y^p_{E,\mathrm{ext}}$ of nonzero weight maps onto
$\operatorname{coker}\mathcal D^{\mathrm{mov}}$. Since smooth vectors are
dense in $\mathcal Y^p_{E,\mathrm{ext}}$, there is a complex complement
$\mathcal F^{\mathrm{mov}}$ of $\im\mathcal D^{\mathrm{mov}}$ spanned by
smooth vectors of $\mathcal Y^p_{E,\mathrm{ext}}$. Choose a closed
complement $K'^{\mathrm{mov}}$ of $K^{\mathrm{mov}}$ in the domain of
$\mathcal D^{\mathrm{mov}}$. Then
\[
 \mathcal D^{\mathrm{mov}}|_{K'^{\mathrm{mov}}}\colon K'^{\mathrm{mov}}
 \longrightarrow\im\mathcal D^{\mathrm{mov}}
\]
is an isomorphism. Since $\mathcal D^{\mathrm{mov}}$ has complex index
one, we have $\dim_\C K^{\mathrm{mov}}=\dim_\C\mathcal F^{\mathrm{mov}}+1$.

Choose a complex linear surjection
$\mathfrak l\colon K^{\mathrm{mov}}\to\mathcal F^{\mathrm{mov}}$. The
stabilizer $\operatorname{Stab}(\hat{\mathfrak c})$ acts on $K^{\mathrm{mov}}$
and on $\mathcal F^{\mathrm{mov}}$ by complex scalars, so $\mathfrak l$ is
stabilizer-equivariant, and its field components are smooth since
$\mathcal F^{\mathrm{mov}}$ is spanned by smooth vectors. By
Proposition~\ref{prop:transport-existence}, there is a transport perturbation
$\mathfrak q$ satisfying (i) with $d\mathfrak q|_{K^{\mathrm{mov}}}=\mathfrak l$. Since $\mathfrak q$ is
equivariant, $d\mathfrak q$ at $\mathbf x$ preserves the weights. Hence
\[
 \mathcal D_s=\bigl(\mathcal D^{\mathrm{inv}}-s\,d\mathfrak q^{\mathrm{inv}}\bigr)
 \oplus\bigl(\mathcal D^{\mathrm{mov}}-s\,d\mathfrak q^{\mathrm{mov}}\bigr).
\]
For small $s$, the first summand is an isomorphism. In the splittings
$K^{\mathrm{mov}}\oplus K'^{\mathrm{mov}}$ and
$\mathcal F^{\mathrm{mov}}\oplus\im\mathcal D^{\mathrm{mov}}$, the
second summand is
\[
 \mathcal D^{\mathrm{mov}}-s\,d\mathfrak q^{\mathrm{mov}}
 =\begin{pmatrix}
 -s\mathfrak l&-s\pi_{\mathcal F^{\mathrm{mov}}}d\mathfrak q|_{K'^{\mathrm{mov}}}\\
 0&\mathcal D^{\mathrm{mov}}|_{K'^{\mathrm{mov}}}
   -s\pi_{\im\mathcal D^{\mathrm{mov}}}d\mathfrak q|_{K'^{\mathrm{mov}}}
 \end{pmatrix}.
\]
For small $s\ne0$, the lower-right block is invertible and the
upper-left block is onto. Hence the second summand is onto. It is
complex linear of complex index one, so its kernel is a complex line.
\end{proof}

\begin{lemma}\label{lem:fixed-stable}
Let $\mathfrak p_1$ be admissible. Suppose that
$\cM^{\mathrm{cut}}_\Delta(\mathfrak p_1)=\emptyset$ for every $\Delta>0$, that the
invariant equations of every type in $\mathcal T_*$ are transverse, and
that $\mathbf x_1,\dots,\mathbf x_m$ are the $S^1$-fixed points of
$\cM^{\mathrm{cut}}_0(\mathfrak p_1)$. Let $\mathfrak q_1,\dots,\mathfrak q_\ell$ be
transport perturbations vanishing near
$\mathcal R_\phi\cup\mathcal R_\psi$ and at
$\mathbf x_1,\dots,\mathbf x_m$, and set
$\mathfrak p_1^s:=\mathfrak p_1+\sum_js_j\mathfrak q_j$. Then, for every
sufficiently small $s\in\R^\ell$, the following hold.
\begin{enumerate}
\item $\mathfrak p_1^s$ is admissible,
$\cM^{\mathrm{cut}}_\Delta(\mathfrak p_1^s)=\emptyset$ for every $\Delta>0$, and
$\cM^{\mathrm{cut}}_0(\mathfrak p_1^s)$ is compact.
\item The $S^1$-fixed points of $\cM^{\mathrm{cut}}_0(\mathfrak p_1^s)$ are
$\mathbf x_1,\dots,\mathbf x_m$, the invariant equations of every type in
$\mathcal T_*$ are transverse, and the operator $\mathcal D^{\mathrm{inv}}$ is an isomorphism at each $\mathbf x_a$.
\end{enumerate}
\end{lemma}
\begin{proof}
Since every $\mathfrak q_j$ vanishes on
$\mathcal R_\phi\cup\mathcal R_\psi$ and $\|\mathfrak p_1\|_\infty<\delta$,
$\mathfrak p_1^s$ is admissible for $s$ small. By
Lemma~\ref{lem:stability}, for $s$ small, we have
$\cM^{\mathrm{cut}}_\Delta(\mathfrak p_1^s)=\emptyset$ for $\Delta>0$,
$\cM^{\mathrm{cut}}_0(\mathfrak p_1^s)$ is compact, and every point of
$\cM^{\mathrm{cut}}_0(\mathfrak p_1^s)$ is close to a point of $\cM^{\mathrm{cut}}_0(\mathfrak p_1)$.
This proves (i).

Since being $S^1$-fixed is a closed condition, the $S^1$-fixed points of
$\cM^{\mathrm{cut}}_0(\mathfrak p_1^s)$ lie near $\mathbf x_1,\dots,\mathbf x_m$. By
Lemma~\ref{lem:invariant}, they are the zeros of the invariant equations
with $\mathfrak p_1^s$, and these equations have index zero. Since every
$\mathfrak q_j$ vanishes at $\mathbf x_a$, the point $\mathbf x_a$ is a
zero for every $s$. At $s=0$, the operator $\mathcal D^{\mathrm{inv}}$ at
$\mathbf x_a$ is onto of index zero, so it is an isomorphism, and it
remains an isomorphism for $s$ small. By the implicit function theorem,
$\mathbf x_a$ is the only zero near $\mathbf x_a$. This proves (ii).
\end{proof}

\begin{lemma}\label{lem:fixed-transverse}
There is an arbitrarily small admissible perturbation $\mathfrak p_1$
with the following properties.
\begin{enumerate}
\item $\cM^{\mathrm{cut}}_\Delta(\mathfrak p_1)=\emptyset$ for every $\Delta>0$, and
$\cM^{\mathrm{cut}}_0(\mathfrak p_1)$ is compact.
\item The invariant equations of every type in $\mathcal T_*$ are
transverse. In particular, $\cM^{\mathrm{cut}}_0(\mathfrak p_1)$ has finitely many
$S^1$-fixed points, and the operator $\mathcal D^{\mathrm{inv}}$
is an isomorphism at each of them.
\item The gauge-fixed linearization $\mathcal D$ is onto at every
$S^1$-fixed point of $\cM^{\mathrm{cut}}_0(\mathfrak p_1)$.
\end{enumerate}
\end{lemma}
\begin{proof}
Let $\mathfrak p_1$ be as in Lemma~\ref{lem:empty}. Then
$\cM^{\mathrm{cut}}_0(\mathfrak p_1)$ is compact, so its set $F$ of $S^1$-fixed points is
compact. We first make the invariant equations transverse.

Let $\mathbf x\in F$, let $\hat{\mathfrak c}$ be its smooth representative, and let $\mathcal Y^{\mathrm{inv}}$ be the subspace of
$\mathcal Y^p_{E,\mathrm{ext}}$ fixed by $\operatorname{Stab}(\hat{\mathfrak c})$.
Consider the map
\[
 \pi\colon\mathcal Y^{\mathrm{inv}}
 \longrightarrow\operatorname{coker}\mathcal D^{\mathrm{inv}},
 \qquad y\longmapsto[(0,y)].
\]
Let $z$ be in the target of $\mathcal D^{\mathrm{inv}}$. By
Lemma~\ref{lem:target-onto}, there are $y\in\mathcal Y^p_{E,\mathrm{ext}}$
and $u$ in the domain of $\mathcal D$ with $z-(0,y)=\mathcal Du$. Let
$\bar y$ and $\bar u$ be the averages of $y$ and $u$ over
$\operatorname{Stab}(\hat{\mathfrak c})$. Since
$\operatorname{Stab}(\hat{\mathfrak c})$ fixes $z$ and commutes with
$\mathcal D$, we obtain
\[
 z-(0,\bar y)=\mathcal D\bar u=\mathcal D^{\mathrm{inv}}\bar u,
 \qquad\bar y\in\mathcal Y^{\mathrm{inv}}.
\]
Hence $\pi$ is surjective.

By Proposition~\ref{prop:transport-existence}, applied to $\pi$, there are transport
perturbations $\mathfrak q^{\mathbf x}_1,\dots,\mathfrak q^{\mathbf x}_N$,
vanishing near $\mathcal R_\phi\cup\mathcal R_\psi$, such that
\[
 \im\mathcal D^{\mathrm{inv}}
 +\operatorname{span}\bigl\{(0,\mathfrak q^{\mathbf x}_j(\hat{\mathfrak c}))\bigr\}
 =\text{target of }\mathcal D^{\mathrm{inv}}.
\]
Hence the invariant equations with
$\mathfrak p_0+\mathfrak p_1+\sum_js_j\mathfrak q^{\mathbf x}_j$, as equations
in $(\hat{\mathfrak c},s)$, are transverse at $(\mathbf x,0)$, and, since
surjectivity is an open condition, at every zero near this point. Since
$F$ is compact, finitely many points $\mathbf x\in F$ suffice, and the
union of their perturbations gives
$\mathfrak q_1,\dots,\mathfrak q_\ell$.

Set $\mathfrak p_1^s:=\mathfrak p_1+\sum_js_j\mathfrak q_j$. For $s$ small,
$\mathfrak p_1^s$ is admissible. By Lemma~\ref{lem:stability}, we have
$\cM^{\mathrm{cut}}_\Delta(\mathfrak p_1^s)=\emptyset$ for $\Delta>0$, and
$\cM^{\mathrm{cut}}_0(\mathfrak p_1^s)$ is compact and lies near
$\cM^{\mathrm{cut}}_0(\mathfrak p_1)$. Since being $S^1$-fixed is a closed
condition, the $S^1$-fixed points of $\cM^{\mathrm{cut}}_0(\mathfrak p_1^s)$, which
are the zeros of the invariant equations, lie near $F$. Hence, by Sard's
theorem, for a generic small $s$, the invariant equations of every type
in $\mathcal T_*$ are transverse. We replace $\mathfrak p_1$ by
$\mathfrak p_1^s$ for such $s$. Since the invariant equations have index
zero, $\mathcal D^{\mathrm{inv}}$ is an isomorphism at their zeros, and
these zeros are isolated. Since $\cM^{\mathrm{cut}}_0(\mathfrak p_1)$ is compact,
there are finitely many of them, which we denote by
$\mathbf x_1,\dots,\mathbf x_m$.

Next we make $\mathcal D$ onto at $\mathbf x_1,\dots,\mathbf x_m$. For each
$a$, let $\mathfrak q_a$ be the transport perturbation of
Lemma~\ref{lem:moving-onto} for $\mathbf x=\mathbf x_a$ and the other
points $\mathbf x_b$, $b\ne a$. It vanishes near $\mathcal R_\phi\cup\mathcal R_\psi$,
at $\mathbf x_a$ and near $\mathbf x_b$ for $b\ne a$. We replace
$\mathfrak p_1$ by $\mathfrak p_1+s\sum_a\mathfrak q_a$ with $s\ne0$ small.
By Lemma~\ref{lem:fixed-stable}, the moduli spaces
$\cM^{\mathrm{cut}}_\Delta(\mathfrak p_1)$, $\Delta>0$, remain empty,
$\cM^{\mathrm{cut}}_0(\mathfrak p_1)$ remains compact, its $S^1$-fixed points
are still $\mathbf x_1,\dots,\mathbf x_m$, and the invariant equations
remain transverse. Near $\mathbf x_a$, the only nonzero added term is
$s\,\mathfrak q_a$, so by Lemma~\ref{lem:moving-onto}, $\mathcal D$ is onto
at $\mathbf x_a$.
\end{proof}

At a point of $\cM^{\mathrm{cut}}_0(\mathfrak p_1)$, the gauge-fixed linearization
$\mathcal D$ differs by a compact operator from the direct sum
$\mathcal D_\oplus$ of the following operators, taken in this order.
\begin{enumerate}
\item The operators $-d_A^*\oplus d_A^+$ and $-d^*\oplus d^+$. We identify
their determinant lines with those of the $\SU(2)$ ASD operator
$d_A^*\oplus d_A^+$ and of the $\U(1)$ deformation operator
$d^*\oplus d^+$ by changing the sign of the first component of the
target.
\item The Dirac operators $D_{A,a}$ and $D_{A,b}$.
\item The zero map onto the cut-down target
$(\mathbb L_{x_0}\otimes\C_{-1})^{\oplus2n}\oplus
(\mathbb L_{x_0}\otimes\C_{+1})^{\oplus(2n-1)}$.
\item The differential of $(\zeta,\vartheta)\mapsto(\zeta^q-1,\vartheta)$ on
$\C\times\R^k$.
\end{enumerate}
Through the path $\mathcal D_\oplus+r(\mathcal D-\mathcal D_\oplus)$,
$r\in[0,1]$, the determinant line of $\mathcal D$ is identified with the
tensor product of the determinant lines of these operators. We orient
the factors in (i) by the homology orientation of $X$, those in (ii) and
(iii) by their complex structures, and the factor in (iv) by the
standard orientations of $\C\times\R^k$. At a regular point, we have
$\operatorname{coker}\mathcal D=0$ and $\ker\mathcal D=T\cM^{\mathrm{cut}}_0(\mathfrak p_1)$,
so this orientation of $\det\mathcal D$ orients $\cM^{\mathrm{cut}}_0(\mathfrak p_1)$.

\begin{lemma}\label{lem:weight-sign}
Let $\mathfrak p_1$ be admissible, and let $\mathbf x$ be an $S^1$-fixed
point of $\cM^{\mathrm{cut}}_0(\mathfrak p_1)$ at which the gauge-fixed
linearization $\mathcal D$ is onto and the operator
$\mathcal D^{\mathrm{inv}}$ is an isomorphism. Then the isotropy weight
$w_{\mathbf x}$ and the sign $\epsilon_{\mathbf x}$ of $\mathbf x$ as a zero
of the invariant equations satisfy
\[
 w_{\mathbf x}=\epsilon_1\epsilon_{\mathbf x},
\]
where $\epsilon_1\in\{\pm1\}$ does not depend on $\mathbf x$ or on
$\mathfrak p_1$.
\end{lemma}
\begin{proof}
The point $\mathbf x$ has type $\mathfrak t=(x+t,+)$ for some $t\in T$. Let
$o$ be the orientation of $\det\mathcal D$ defined above, let
$o^{\mathrm{inv}}$ be the orientation of $\det\mathcal D^{\mathrm{inv}}$ used
to define $\epsilon_{\mathbf x}$, and let $o^{\mathrm{mov}}$ be the complex
orientation of $\det\mathcal D^{\mathrm{mov}}$. We compare $o$ with
$o^{\mathrm{inv}}\otimes o^{\mathrm{mov}}$. Both $\mathcal D$ and
$\mathcal D_\oplus$ commute with $\operatorname{Stab}(\hat{\mathfrak c})$, so
the path $\mathcal D_\oplus+r(\mathcal D-\mathcal D_\oplus)$, $r\in[0,1]$,
preserves the parts of weight zero and of nonzero weight. Hence it is
enough to compare the two orientations for $\mathcal D_\oplus$.

At the split connection $A=A_R\oplus A_R^{-1}$ of $\mathbf x$, we have
$\su(E)=i\R\oplus\Hom(R,R^{-1})$. Accordingly, the $\SU(2)$ ASD operator
in the factor (i) splits as
\[
 d_A^*\oplus d_A^+=(d^*\oplus d^+)\oplus D_{\mathrm{Hom}},
\]
where $d^*\oplus d^+$ acts on $i\R$-valued forms with weight zero, and
$D_{\mathrm{Hom}}$ is a complex linear operator on
$\Hom(R,R^{-1})$-valued forms with weight $2$. Let $o_{\mathrm{ASD}}$ be
the orientation of $\det(d_A^*\oplus d_A^+)$ given by the homology
orientation of $X$, and let $o_{\mathrm{split}}$ be the product of the
homology orientation of $\det(d^*\oplus d^+)$ and the complex orientation
of $\det D_{\mathrm{Hom}}$. By \cite[Proposition 3.25]{Donaldson} and
\cite[Lemmas 2.4 and 2.6]{FL}, we have
\[
 o_{\mathrm{ASD}}=\epsilon_0(-1)^{c_1(R)^2}\,o_{\mathrm{split}},
\]
where $\epsilon_0\in\{\pm1\}$ depends only on the conventions. Since $t$
is torsion, we have $c_1(R)^2=(x+t)^2=x^2$.

After this splitting, the part of weight zero of the factor (i) is the
operator $(d^*\oplus d^+)^{\oplus2}$ on pairs of $i\R$-valued forms, which
does not depend on $\mathbf x$. By the Hodge decomposition, its kernel is
$H^1(X;i\R)^2$, the tangent space of $J\times J$, and its cokernel is
$H^0(X;i\R)^2\oplus H^+(X;i\R)^2$, where $H^0(X;i\R)^2$ is the Lie algebra
of the two circles of constant gauge transformations. In $o$, these
spaces are oriented, in the variables $(A_R,a)$, by the homology
orientation of $H^1(X;\R)\oplus H^+(X;\R)$ and the standard orientation of
$H^0(X;i\R)$. In $o^{\mathrm{inv}}$, they are oriented by the conventions
of Section~\ref{sec:zero-classes}, in the variables $(\nabla_1,\nabla_2)$.
These variables are related by the coordinate change $W_+$ of
\eqref{eq:W}, which acts on each of these spaces by a fixed linear map.
Hence the two orientations of this part differ by a sign
$\epsilon_W\in\{\pm1\}$ that depends only on $W_+$, the Betti numbers of
$X$ and the orientation and ordering conventions.

The complex structure of $\mathcal D^{\mathrm{mov}}$ given by the
weight-two action of $S^1$ agrees with the given complex structures of
the summands of nonzero weight, namely the components of $\phi$ and
$\psi$ of nonzero weight, $\Hom(R,R^{-1})$ and
$\mathbb L_{x_0}\otimes\C_{+1}$. Since the factors (ii) and (iii) of $\mathcal D_\oplus$ are complex linear
and commute with $T_\theta$, and the factor (iv) has weight zero, it is
straightforward to see that these factors contribute no sign to the
comparison of $o$ with $o^{\mathrm{inv}}\otimes o^{\mathrm{mov}}$.

Combining these comparisons, we obtain
\[
 o=\epsilon_1\,o^{\mathrm{inv}}\otimes o^{\mathrm{mov}},\qquad
 \epsilon_1:=\epsilon_0(-1)^{x^2}\epsilon_W.
\]

Since $\mathcal D^{\mathrm{inv}}$ is an isomorphism and $\mathcal D$ is
onto, $\mathcal D^{\mathrm{mov}}$ is onto with kernel
$T_{\mathbf x}\cM^{\mathrm{cut}}_0(\mathfrak p_1)$. Hence
\[
 \det\mathcal D^{\mathrm{inv}}=\R,\qquad
 \det\mathcal D^{\mathrm{mov}}=\Lambda^2T_{\mathbf x}\cM^{\mathrm{cut}}_0(\mathfrak p_1).
\]
Let $o_\C$ be the orientation of $T_{\mathbf x}\cM^{\mathrm{cut}}_0(\mathfrak p_1)$
given by the complex structure of the weight-two action. Then
$o^{\mathrm{mov}}=o_\C$, and by the definition of $\epsilon_{\mathbf x}$, we
have $o^{\mathrm{inv}}=\epsilon_{\mathbf x}$ in $\det\mathcal D^{\mathrm{inv}}=\R$.
Therefore, the orientation of $T_{\mathbf x}\cM^{\mathrm{cut}}_0(\mathfrak p_1)$
given by $o$ is $\epsilon_1\epsilon_{\mathbf x}\,o_\C$.

The group $S^1/\{\pm1\}$ acts on $T_{\mathbf x}\cM^{\mathrm{cut}}_0(\mathfrak p_1)$
with weight one for the complex structure of $o_\C$, and with weight $-1$
for the conjugate complex structure. Hence
$w_{\mathbf x}=\epsilon_1\epsilon_{\mathbf x}$.
\end{proof}

\subsection{Proof of Proposition~\ref{prop:surface}}\label{sec:surface}
\begin{proof}[Proof of Proposition~\ref{prop:surface}]
Let $q$, $k$ and $\mathfrak p_0$ be as fixed in Section~\ref{sec:common},
and let $\mathfrak p_1$ be the admissible perturbation of
Lemma~\ref{lem:fixed-transverse}. Then
$\cM^{\mathrm{cut}}_\Delta(\mathfrak p_1)=\emptyset$ for every $\Delta>0$,
$\cM^{\mathrm{cut}}_0(\mathfrak p_1)$ is compact, and
$\cM^{\mathrm{cut}}_0(\mathfrak p_1)$ is regular at its finitely many
$S^1$-fixed points $\mathbf x_1,\dots,\mathbf x_m$. Since regularity is an
open condition, $\cM^{\mathrm{cut}}_0(\mathfrak p_1)$ is regular on an invariant
open neighborhood $\mathcal O'$ of these points. Choose an invariant open
neighborhood $\mathcal O$ of $\mathbf x_1,\dots,\mathbf x_m$ with
$\overline{\mathcal O}\subset\mathcal O'$, and set
$Z:=\cM^{\mathrm{cut}}_0(\mathfrak p_1)\setminus\mathcal O$, which is compact.
Since the action of $S^1/\{\pm1\}$ is semifree, it is free on a
neighborhood of $Z$.

By Lemma~\ref{lem:free-transverse}, applied to $Z$ and the points
$\mathbf x_1,\dots,\mathbf x_m$, there are transport perturbations
$\mathfrak q_1,\dots,\mathfrak q_\ell$, vanishing near
$\mathcal R_\phi\cup\mathcal R_\psi$ and near the orbits of
$\mathbf x_1,\dots,\mathbf x_m$, such that the parametrized equations
\eqref{eq:parametrized} with $\Delta=0$ are transverse at every solution
near $Z\times\{0\}$. Set
$\mathfrak p_1^s:=\mathfrak p_1+\sum_js_j\mathfrak q_j$, which is admissible
for $s$ small. By Lemma~\ref{lem:fixed-stable}, for $s$ small, we have
$\cM^{\mathrm{cut}}_\Delta(\mathfrak p_1^s)=\emptyset$ for $\Delta>0$,
$\cM^{\mathrm{cut}}_0(\mathfrak p_1^s)$ is compact, its $S^1$-fixed points are
$\mathbf x_1,\dots,\mathbf x_m$, and $\mathcal D^{\mathrm{inv}}$ is an
isomorphism at each $\mathbf x_a$. By Lemma~\ref{lem:stability},
$\cM^{\mathrm{cut}}_0(\mathfrak p_1^s)$ lies near
$\cM^{\mathrm{cut}}_0(\mathfrak p_1)=\overline{\mathcal O}\cup Z$. Since
regularity is an open condition and $\overline{\mathcal O}$ is compact,
$\cM^{\mathrm{cut}}_0(\mathfrak p_1^s)$ is regular near $\overline{\mathcal O}$ for
$s$ small. By Sard's theorem, for a generic $s$, it is also regular near
$Z$. Fix such a generic small $s$, and set
$\mathfrak p:=\mathfrak p_0+\mathfrak p_1^s$.

Since $\mathfrak p_1^s$ is admissible, $\mathfrak p$ is a transport
perturbation vanishing on $\mathcal R_\phi\cup\mathcal R_\psi$. By the
choice of $s$, we have $\cM^{\mathrm{cut}}_\Delta(\mathfrak p)=\emptyset$ for
every $\Delta>0$. This proves (i).

Since $\cM^{\mathrm{cut}}_0(\mathfrak p)$ is regular everywhere, it is a smooth manifold of dimension $\operatorname{vdim}\cM^{\mathrm{cut}}_0(\mathfrak p)=2$. Since it is also compact, it is a closed surface. We orient it by the orientation of $\det\mathcal D$ defined in Section~\ref{sec:fixed-points}. The action of $S^1/\{\pm1\}$ on it is semifree, with fixed points $\mathbf x_1,\dots,\mathbf x_m$. This proves (ii).

By Proposition~\ref{prop:abelian-to-fixed}, we have
$\sum_{a=1}^m\epsilon_{\mathbf x_a}=q\,\#M^{\mathrm{ab}}_0$. At each
$\mathbf x_a$, the gauge-fixed linearization $\mathcal D$ is onto and
$\mathcal D^{\mathrm{inv}}$ is an isomorphism, so by
Lemma~\ref{lem:weight-sign}, we have
$\epsilon_{\mathbf x_a}=\epsilon_1w_{\mathbf x_a}$. Hence
\[
 \epsilon_1\sum_{a=1}^mw_{\mathbf x_a}=q\,\#M^{\mathrm{ab}}_0.
\]
Since $q>0$ and $\#M^{\mathrm{ab}}_0\ne0$ by
Proposition~\ref{prop:abelian-endpoint-count}, the right-hand side is
nonzero. This proves (iii).
\end{proof}

\appendix
\section{Finite-dimensional reduction and lifting}\label{sec:app-approx}
This appendix contains the proofs deferred from
Section~\ref{sec:finite}, in the notation of that section.

\subsection{Linearization of the thickened Kuranishi map}\label{sec:app-linearization}
\begin{proof}[Proof of Lemma~\ref{lem:thickening-family}]
Since the statement is local in $s$, we may choose a smooth family of
closed complements $\mathcal W'_s$ of $\mathcal V_s$ in
$\ker\Pi_{\mathcal N}\cap\mathcal E^1_s$. Let $\mathrm{pr}_{\mathcal V}$ and
$\mathrm{pr}_{\mathcal W'}$ be the projections of
$\mathcal E^1_s=\mathcal N_s\oplus\mathcal V_s\oplus\mathcal W'_s$. By
\eqref{eq:abstract-inverse}, the map
\[
 \mathcal J_s\colon\mathcal Y_s\oplus\mathcal X_s\longrightarrow
 (\mathcal V_s\oplus\mathcal F_s\oplus\mathcal X_s)\oplus\mathcal W'_s,\qquad
 (y,c)\longmapsto\bigl((\mathrm{pr}_{\mathcal V}G_sy,\ \Pi_{\mathcal F}y,\ c),\
 \mathrm{pr}_{\mathcal W'}G_sy\bigr),
\]
is an isomorphism.

For $v\in\mathcal E^1_s$, set
$\Phi_s(v):=v+\Theta_s\mathcal Q^{\mathrm{bd}}_s(v)$, and write
$\Phi_s(v)=h+h'$ with $h\in\mathcal W_s$ and $h'\in\mathcal W'_s$. By
\eqref{eq:abstract-inverse}, we have $G_s\mathcal L_s=1-\Pi_{\mathcal N}$
and $\Pi_{\mathcal N}\Theta_s=0$. Hence
\[
 G_s\bigl(\mathcal L_sv+\mathcal Q^{\mathrm{bd}}_s(v)\bigr)
 =(1-\Pi_{\mathcal N})\Phi_s(v)+G^{\mathrm{fin}}_s\mathcal Q^{\mathrm{bd}}_s(v)
 =h_{\mathcal V}+G^{\mathrm{fin}}_s\mathcal Q^{\mathrm{bd}}_s(v)+h'.
\]
If $h'=0$, then $v=v_s(h)$ by \eqref{eq:abstract-graph}. By
\eqref{eq:abstract-thickening}, we conclude that
\begin{equation}\label{eq:thickening-identity}
 \mathcal J_s\bigl(\mathcal L_sv+\mathcal Q^{\mathrm{bd}}_s(v),\
 \tau_s(v)\bigr)=\bigl(F_s(h,h'),\ h'\bigr),\qquad F_s(h,0)=f_s(h),
\end{equation}
for a map $F_s$ with values in
$\mathcal V_s\oplus\mathcal F_s\oplus\mathcal X_s$.

By \eqref{eq:abstract-contraction} and the inverse function theorem, the
map $\Phi\colon(s,v)\mapsto(s,\Phi_s(v))$ is a diffeomorphism from a
neighborhood of the given solution $(s,v)$ onto a neighborhood of
$(s,w)$. Let $\mathcal D_{(s,v)}$ be the differential of
$(s,v)\mapsto\bigl(\mathcal L_sv+\mathcal Q^{\mathrm{bd}}_s(v),\tau_s(v)\bigr)$
at $(s,v)$. Since this map vanishes at $(s,v)$, differentiating
\eqref{eq:thickening-identity} gives
\[
 \mathcal J_s\,\mathcal D_{(s,v)}
 =\begin{pmatrix}df(s,w)&b\\0&1_{\mathcal W'_s}\end{pmatrix}d\Phi(s,v),
\]
where $b\colon\mathcal W'_s\to\mathcal V_s\oplus\mathcal F_s\oplus\mathcal X_s$
is bounded. Hence $\mathcal D_{(s,v)}$ is surjective if and only if
$df(s,w)$ is surjective. Replacing $b$ by $(1-r)b$, $r\in[0,1]$, we
obtain the isomorphism of the determinant lines.
\end{proof}

\subsection{Finite-rank approximation}\label{sec:app-Gfin}
Let $\mathbb F=\R$ or $\C$, and let $\mathcal U\to Y$ be a smooth bundle
of $\mathbb F$-Banach spaces over $Y=J\times J\times[0,1]$. Let
$\iota\colon Y\times\mathbb F^{m'}\to\mathcal U$ and
$\Pi_0\colon\mathcal U\to Y\times\mathbb F^{m'}$ be smooth $\mathbb F$-linear
bundle maps with $\Pi_0\iota=1$.

\begin{lemma}\label{lem:independent}
Let $\mathcal A\subset\mathcal U$ be a smooth subbundle of finite real
rank, and let $\boldsymbol\sigma_s\colon\mathbb F^M\to\mathcal U_s$ be a
smooth family of $\mathbb F$-linear maps. If
\[
 \dim_\R\mathbb F^{m'}\ge\dim Y+\dim_\R\mathbb F^M+\rank_\R\mathcal A,
\]
then there are arbitrarily small $\Upsilon\colon\mathbb F^M\to\mathbb F^{m'}$
such that $\boldsymbol\sigma_s+\iota\Upsilon\colon\mathbb F^M\to
\mathcal U_s/\mathcal A_s$ is injective for every $(s,\lambda)\in Y$.
\end{lemma}
\begin{proof}
Let $\mathcal S$ be the set of $(s,\lambda,\mathbf u,a)$ with
$(s,\lambda)\in Y$, $\mathbf u\in\mathbb F^M$, $|\mathbf u|=1$ and
$a\in\mathcal A_s$. If $\boldsymbol\sigma_s+\iota\Upsilon$ is not injective
modulo $\mathcal A_s$ for some $(s,\lambda)$, then the map
\[
 \mathcal S\longrightarrow\mathbb F^{m'},\qquad
 (s,\lambda,\mathbf u,a)\longmapsto
 \Pi_0\bigl(\boldsymbol\sigma_s\mathbf u+\iota\Upsilon\mathbf u-a\bigr)
\]
has a zero. Since $\Pi_0\iota=1$ and $\mathbf u\ne0$, its derivative in
$\Upsilon$, namely $\Upsilon'\mapsto\Upsilon'\mathbf u$, is onto. By
parametric transversality, for generic small $\Upsilon$, its zero set is
a manifold of dimension $\dim\mathcal S-\dim_\R\mathbb F^{m'}<0$, so it is
empty.
\end{proof}

In our applications, $\mathcal U$ is a single block of $\mathcal Y^p$ or of
$\mathcal E^{1,p}$, and $\iota$ is given by linearly independent smooth
sections $e_1,\dots,e_{m'}$, with $m'$ so large that the dimension
inequality of Lemma~\ref{lem:independent} holds. We set
\[
 \Pi_0:=(\iota^*\iota)^{-1}\iota^*,
\]
where $\iota^*$ is the $L^2$ adjoint of $\iota$. In a spinor block, the sections
$e_k$ are supported in a ball around $x_0$ on which the bundles
$\Lambda_{i,s}$ have a fixed trivialization, so $\iota$ depends smoothly
on $s$. In a real block of $\mathcal E^{1,p}$, the sections $e_k$ are
smooth coexact one-forms.

Let $P$ be the Hodge Laplacian on coexact one-forms, or a connection
Laplacian on a Hermitian bundle with a unitary connection over $X$. Let
$\chi_1,\chi_2,\dots$ be the $L^2$-orthonormal eigensections of $P$ with
eigenvalues $\lambda_1\le\lambda_2\le\cdots$, let $\Pi_m$ be the $L^2$
projection onto the span of $\chi_1,\dots,\chi_m$, and set
\[
 S_{r,m}:=e^{-rP}\Pi_m,\qquad r>0.
\]
The range of $S_{r,m}$ is finite-dimensional and consists of smooth
sections. On one-forms, $S_{r,m}$ preserves the coexact condition. On
sections of a Hermitian bundle, it is complex linear.

\begin{lemma}\label{lem:smoothing}
Under the above assumptions, the following identity holds:
\[
 \lim_{r\to0}\,\lim_{m\to\infty}\|1-S_{r,m}\|_{W^{1,p}\to C^0}=0.
\]
\end{lemma}
\begin{proof}
Fix $r>0$. By the Sobolev embedding $H^3(X)\hookrightarrow C^0(X)$ and
elliptic regularity for $P$, we have
\[
 \|e^{-rP}-S_{r,m}\|_{L^2\to C^0}
 \le C\,\bigl\|(1+P)^{3/2}e^{-rP}(1-\Pi_m)\bigr\|_{L^2\to L^2}
 =C\sup_{k>m}(1+\lambda_k)^{3/2}e^{-r\lambda_k},
\]
which tends to $0$ as $m\to\infty$. Since $1-S_{r,m}=(1-e^{-rP})+(e^{-rP}-S_{r,m})$, we obtain
\[
 \lim_{m\to\infty}\|1-S_{r,m}\|_{W^{1,p}\to C^0}
 =\|1-e^{-rP}\|_{W^{1,p}\to C^0}.
\]
The heat operators $e^{-rP}$, $0<r\le1$, are uniformly bounded on $C^0$
and converge strongly to $1$ as $r\to0$, so they converge uniformly on the
unit ball of $W^{1,p}$, which is relatively compact in $C^0$. Hence
$\|1-e^{-rP}\|_{W^{1,p}\to C^0}\to0$.
\end{proof}

\begin{proof}[Proof of Proposition~\ref{prop:Gfin}]
Fix $\delta>0$. We first approximate $G_s$ by operators of finite rank
with smooth range. Since $S_{r,m}$ is defined on a fixed bundle while the
spinor blocks vary with $s$, we choose a finite open cover $\{O_a\}$ of
$Y$, points $(s_a,\lambda_a)\in O_a$, smooth functions $\mathfrak w_a$
supported in $O_a$ with $\sum_a\mathfrak w_a^2=1$, and unitary
isomorphisms
\[
 \Phi_{a,s}\colon S^+\otimes\Lambda_{i,s}\longrightarrow S^+\otimes\Lambda_{i,s_a}
\]
over $O_a$, with $\Phi_{a,s}:=1$ on the real block. We take $S_{r,m}$ for
the Hodge Laplacian on the real block and for the connection Laplacian
of $\nabla_0\otimes\nabla_{i,s_a}$ on the $i$-th spinor block, and set
\[
 \widetilde G_s:=\sum_a\mathfrak w_a^2\,\Phi_{a,s}^{-1}S_{r,m}\Phi_{a,s}G_s.
\]
Since $G_s$ is uniformly bounded from $L^p$ to $W^{1,p}$ by
Lemma~\ref{lem:stabilization}, Lemma~\ref{lem:smoothing} gives $r$ and $m$
with
\[
 \sup_Y\|G_s-\widetilde G_s\|_{L^p\to C^0}<\frac{\delta}{2C_{\mathcal N}},
 \qquad
 C_{\mathcal N}:=\max\Bigl\{1,\ \sup_Y\|1-\Pi_{\mathcal N}\|_{C^0\to C^0}\Bigr\}.
\]

In each block, we have
$S_{r,m}u=\sum_{k\le m}\langle u,\chi_k\rangle e^{-rP}\chi_k$. Let
$\mathbb K$ have one real coordinate $u_{a,k}$ for each pair $(a,k)$ in
the real block and one complex coordinate $u_{a,k}$ for each pair
$(a,k)$ in each spinor block, and define
$\ell_s\colon\mathcal Y_s^p\to\mathbb K$ and
$\boldsymbol\sigma_s\colon\mathbb K\to\mathcal E_s^{1,p}$ blockwise by
\[
 (\ell_sy)_{a,k}:=\mathfrak w_a\langle\Phi_{a,s}G_sy,\chi_k\rangle,
 \qquad
 \boldsymbol\sigma_s\mathbf u:=\sum_{a,k}u_{a,k}\,
 \mathfrak w_a\Phi_{a,s}^{-1}e^{-rP}\chi_k.
\]
Then $\widetilde G_s=\boldsymbol\sigma_s\ell_s$. The maps $\ell_s$ and
$\boldsymbol\sigma_s$ are smooth over $Y$ and preserve the blocks and
their scalar structures, and the columns of $\boldsymbol\sigma_s$ are
smooth on $X$. Moreover, $\ell_s$ is uniformly bounded on $L^p$, and
$\ell_s\Pi_{\mathcal F}=0$ since $G_s\Pi_{\mathcal F}=0$. The rank of $\boldsymbol\sigma_s$ modulo
$\mathcal N_s$ may depend on the parameter. Since $\mathcal N$ splits along
the blocks, Lemma~\ref{lem:independent} with $\mathcal A=\mathcal N$,
applied in each block, gives a block-preserving map $\Upsilon$ such that
$\boldsymbol\sigma_s+\iota_s\Upsilon$ is injective modulo $\mathcal N_s$
over $Y$. Since $\Upsilon$ can be taken arbitrarily small and $\ell_s$ is
uniformly bounded on $L^p$, we may also assume
\[
 \sup_Y\|\iota_s\Upsilon\ell_s\|_{L^p\to C^0}<\frac{\delta}{2C_{\mathcal N}}.
\]

Set
\[
 \widehat{\boldsymbol\sigma}_s
 :=(1-\Pi_{\mathcal N})(\boldsymbol\sigma_s+\iota_s\Upsilon),\qquad
 \mathcal V_s:=\im\widehat{\boldsymbol\sigma}_s,\qquad
 G^{\mathrm{fin}}_s:=\widehat{\boldsymbol\sigma}_s\ell_s.
\]
By the choice of $\Upsilon$, the map $\widehat{\boldsymbol\sigma}_s$ is
injective, so $\mathcal V$ is a smooth subbundle of $\mathcal N^\perp$ of
constant rank whose sections are smooth on $X$. Properties (i) and (ii)
follow from $\ell_s\Pi_{\mathcal F}=0$ and the corresponding properties of
$\ell_s$, $\boldsymbol\sigma_s$, $\Upsilon$ and $\Pi_{\mathcal N}$. Since
$(1-\Pi_{\mathcal N})G_s=G_s$, we have
\[
 G_s-G^{\mathrm{fin}}_s
 =(1-\Pi_{\mathcal N})\bigl(G_s-\widetilde G_s-\iota_s\Upsilon\ell_s\bigr),
\]
and (iii) follows from the choices of $r$, $m$ and $\Upsilon$.
\end{proof}

\subsection{Lifting to the equations}\label{sec:app-lift}
Fix $\mathfrak t\in\mathcal T'$, and use the notation of
Section~\ref{sec:elimination}.

\begin{lemma}\label{lem:lift-zeros}
Let $(v,\zeta,\vartheta)$ be a solution of
\[
 \mathcal L_sv+\mathcal Q_s(v)=\mathfrak p^{\mathrm{field}}_{\mathfrak t},\qquad
 \tau_s(v)=\mathfrak p^{\mathrm{cut}}_{\mathfrak t},\qquad
 (\zeta^q-1,\vartheta)=\mathfrak p^{\mathrm{aux}}_{\mathfrak t}
\]
with $\|v\|_0<R_0+3$. Then
\[
 w(v)=v+\Theta_s\mathcal Q_s(v),\qquad v=v_s(w(v)),
\]
and
\begin{equation}\label{eq:lift-identity}
 f_{\mathrm{ext}}\bigl(w(v),\zeta,\vartheta\bigr)
 +\varrho(v)\,\mathfrak d\bigl(w(v),\zeta,\vartheta\bigr)=0.
\end{equation}
\end{lemma}
\begin{proof}
Since $\|v\|_0<R_0+3$, we have $\mathcal Q^{\mathrm{bd}}_s(v)=\mathcal Q_s(v)$.
By Lemma~\ref{lem:stabilization}, we have
$G_s\mathcal L_s=1-\Pi_{\mathcal N}$ and $G_s\Pi_{\mathcal F}=0$. Since
$\mathfrak d_{\mathcal V}\in\mathcal V_s\subset\mathcal N_s^\perp$, applying
$G_s$ to the first equation gives
\[
 v+\Theta_s\mathcal Q_s(v)
 =\Pi_{\mathcal N}v-G^{\mathrm{fin}}_s\mathcal Q_s(v)
 -\varrho(v)\,\mathfrak d_{\mathcal V}\in\mathcal W_s.
\]
Hence $w(v)=v+\Theta_s\mathcal Q_s(v)$, and $v=v_s(w(v))$ by the uniqueness
of the fixed point $v_s(w(v))$. In particular, the $\mathcal V$-component
$w(v)_{\mathcal V}+G^{\mathrm{fin}}_s\mathcal Q_s(v)$ of
$f_{\mathrm{ext}}(w(v),\zeta,\vartheta)$ is $-\varrho(v)\mathfrak d_{\mathcal V}$.
The other components are $\Pi_{\mathcal F}(\mathcal L_sv+\mathcal Q_s(v))$,
$\tau_s(v)$ and $(\zeta^q-1,\vartheta)$, and by the three equations they are
$-\varrho(v)\mathfrak d_{\mathcal F}$, $-\varrho(v)\mathfrak d_{\mathcal X}$
and $-\varrho(v)\mathfrak d_{\mathrm{aux}}$.
\end{proof}

\begin{proof}[Proof of Proposition~\ref{prop:deletion}]
By the choice of $q$ and $k$, Lemma~\ref{lem:finite-removal} applies to
every $\mathfrak t\in\mathcal T'$. Let $\mathfrak t\in\mathcal T'$. If the system
$\mathcal L_sv+\mathcal Q_s(v)=0$, $\tau_s(v)=0$ of type $\mathfrak t$ at
$\lambda=0$ has no solution, we take $\mathfrak p_{\mathfrak t}=0$.
Otherwise, we take $\mathfrak p_{\mathfrak t}$ to be the perturbation
\eqref{eq:physical-lift}.

Suppose that $(v,\zeta,\vartheta)$ is a solution of the system of
Lemma~\ref{lem:lift-zeros}. If $\mathfrak p_{\mathfrak t}(v,\zeta,\vartheta)=0$,
then $(v,\zeta,\vartheta)$ is a solution of
\[
 \mathcal L_sv+\mathcal Q_s(v)=0,\qquad \tau_s(v)=0,\qquad
 \zeta^q=1,\qquad \vartheta=0,
\]
so $\|v\|_0<R_0-2$ by the choice of $R_0$. Otherwise $\varrho(v)\ne0$, so
$\|v\|_0<R_0+3$. In both cases, Lemma~\ref{lem:lift-zeros} gives
\[
 w(v)=\Phi_s(v),\qquad v=v_s(w(v)),\qquad
 f_{\mathrm{ext}}\bigl(w(v),\zeta,\vartheta\bigr)
 +\varrho(v)\,\mathfrak d\bigl(w(v),\zeta,\vartheta\bigr)=0.
\]

If $\mathfrak p_{\mathfrak t}(v,\zeta,\vartheta)=0$, then $\varrho(v)=1$ and
$v\in\mathcal K^{\mathrm{ab}}$, so
$w(v)\in\mathcal K^{\mathrm{ab}}_{\mathcal W}\subset\mathbb A'$. Since
$|\zeta|=1<R_\C$ and $\vartheta=0$, we have
$(w(v),\zeta,\vartheta)\in\mathbb A'_{\mathrm{ext}}$. If
$\mathfrak p_{\mathfrak t}(v,\zeta,\vartheta)\ne0$, then
$\mathfrak d(w(v),\zeta,\vartheta)\ne0$, so
$(w(v),\zeta,\vartheta)\in\mathbb A'_{\mathrm{ext}}$. Since $\|w(v)\|_0<R_0+1$ on
$\mathbb A'$ and $\|v_s(w)-w\|_0<1$, we have
\[
 \|v\|_0=\|v_s(w(v))\|_0<\|w(v)\|_0+1<R_0+2,
\]
so $\varrho(v)=1$.

Therefore, in both cases, $(w(v),\zeta,\vartheta)$ is a zero of
$f_{\mathrm{ext}}+\mathfrak d$ in $\mathbb A'_{\mathrm{ext}}$, which
contradicts Lemma~\ref{lem:finite-removal}. This proves (i).

For (ii) and (iii), note that $\mathfrak d$ is bounded, continuous,
equivariant and supported in $\mathbb A'_{\mathrm{ext}}$, that $w$ is
continuous and equivariant, and that $\varrho$ is invariant and supported
in $\{\|v\|_0\le R_0+3\}$. It is then straightforward to see from
\eqref{eq:physical-lift} that $\mathfrak p_{\mathfrak t}$ is bounded,
continuous and equivariant and vanishes outside a bounded set. Its field
component takes values in the bundle
$(1-\Pi_{\mathcal F})\mathcal L_s(\mathcal V_s)\oplus\mathcal F_s$, which has
finite rank over $J\times J$ and consists of smooth sections. This gives
(iii).

It remains to show that $\mathfrak p_{\mathfrak t}$ vanishes near
$\mathcal R_\phi\cup\mathcal R_\psi$. Let $v\in\mathcal E^0_s$, let
$i\in\{1,2\}$, and set $v':=v-v_i$, so that $v'_i=0$. By
Lemma~\ref{lem:spinor-blocks}, we have $w(v')_i=0$. Since $w$ is
Lipschitz on $\mathcal E^0_s$, uniformly over $Y$, we obtain
\[
 r_i(w(v)_i)\le(1+\delta_r)\|w(v)_i-w(v')_i\|_0\le C\|v_i\|_0,
 \qquad C:=(1+\delta_r)\operatorname{Lip}(w).
\]
If $\|v_i\|_0<\underline r_i/C$, then $r_i(w(v)_i)<\underline r_i$, so
$w(v)\notin\mathbb A'$ and $\mathfrak p_{\mathfrak t}(v,\zeta,\vartheta)=0$.
This proves (ii).
\end{proof}

\section{Construction of transport perturbations}\label{sec:app-transport}
This appendix constructs the space $\mathcal P$ of transport
perturbations and establishes its properties.

\subsection{Transport perturbations}\label{sec:transport}
Let $\nabla=d+\omega$ be a unitary connection on a Hermitian vector
bundle $F\to X$ whose connection matrices in smooth local unitary frames
are continuous. Along a piecewise smooth path $\sigma\colon[0,1]\to X$, a
section $z$ is parallel if
\begin{equation}\label{eq:transport-ode}
 \dot z(t)+\omega_{\sigma(t)}(\dot\sigma(t))z(t)=0.
\end{equation}
We write $\mathbb T_\sigma^\nabla$ for the parallel transport along
$\sigma$, and $\operatorname{Hol}_\sigma(\nabla)$ for the holonomy.

Fix frames of $E$ and $L$ at $x_0$. Let
$\hat{\mathfrak c}=(A,a,\phi,\psi,\zeta,\vartheta)$ be a continuous extended configuration on $E$. We write $\mathbb T^{A,a}_\sigma$(resp. $\mathbb T^{A,b}_\sigma$) for the parallel transports on $S^+\otimes E\otimes L$(resp. $S^+\otimes E\otimes B$). The \emph{parallel-transport} and the \emph{holonomy} of $\hat{\mathfrak c}$ are denoted as
\[
 \mathbb T_\sigma^{A,a}\phi(\sigma(0)),\qquad
 \mathbb T_\sigma^{A,b}\psi(\sigma(0)),\qquad \operatorname{Hol}_\sigma(A),\qquad\operatorname{Hol}_\sigma(a).
\] 

Since gauge transformations act trivially
on $(\zeta,\vartheta)$, we include $(\zeta,\vartheta)$ in the
parallel-transport data. 

\begin{lemma}\label{lem:separate}
\begin{enumerate}
\item For $j=1,2$, let $\hat{\mathfrak c}_j$ be a continuous extended
configuration on an $\SU(2)$ bundle $E_j$ with frames at $x_0$. If
$\hat{\mathfrak c}_1$ and $\hat{\mathfrak c}_2$ have the same
parallel-transport data, then
\[
 \hat{\mathfrak c}_2=(g,u)\cdot\hat{\mathfrak c}_1
\]
for a $C^1$ bundle isomorphism $g\colon E_1\to E_2$ and a $C^1$ map
$u\colon X\to S^1$ with $g(x_0)=\id$ and $u(x_0)=1$ in the frames. If
$\hat{\mathfrak c}_1$ and $\hat{\mathfrak c}_2$ are of class $W^{1,p}$,
then $g$ and $u$ are of class $W^{2,p}$.
\item Let $\hat{\mathfrak c}$ be a smooth extended configuration. If a
smooth variation $\dot{\mathfrak c}$ of $\hat{\mathfrak c}$ is annihilated
by the differentials of all parallel-transport data, then
$\dot{\mathfrak c}$ is tangent to the orbit of $\hat{\mathfrak c}$ under
the group $\cG_0\subset\cG$ of gauge transformations equal to the
identity at $x_0$.
\end{enumerate}
\end{lemma}
\begin{proof}
We identify the fibers of $E_1$ and $E_2$ at $x_0$ by the frames. For
$x\in X$ and a path $\alpha$ from $x_0$ to $x$, define
\[
 g(x):=\mathbb T_\alpha^{A_2}(\mathbb T_\alpha^{A_1})^{-1},\qquad
 u(x):=\mathbb T_\alpha^{a_2}(\mathbb T_\alpha^{a_1})^{-1}.
\]
Since the holonomies of $\hat{\mathfrak c}_1$ and $\hat{\mathfrak c}_2$
agree, $g(x)$ and $u(x)$ do not depend on $\alpha$. By \eqref{eq:transport-ode}, we have
\[
 dg=gA_1-A_2g,\qquad du=u(a_1-a_2),
\]
that is, $g\cdot A_1=A_2$ and $u\cdot a_1=a_2$. In particular, $g$ and $u$
are of class $C^1$, and of class $W^{2,p}$ if $\hat{\mathfrak c}_1$ and
$\hat{\mathfrak c}_2$ are of class $W^{1,p}$. Since the transported
spinors agree, we have $(g\otimes u)\phi_1=\phi_2$ and $g\psi_1=\psi_2$.
Since $(\zeta,\vartheta)$ is part of the parallel-transport data, this
proves (i).

For (ii), we linearize the construction of (i). For $x\in X$ and a path
$\alpha$ from $x_0$ to $x$, define
\[
 \xi(x):=\frac{d}{ds}\Big|_{s=0}
 \mathbb T_\alpha^{A+s\dot A}(\mathbb T_\alpha^{A})^{-1},
 \qquad
 \nu(x):=\frac{d}{ds}\Big|_{s=0}
 \mathbb T_\alpha^{a+s\dot a}(\mathbb T_\alpha^{a})^{-1}.
\]
Since $\dot{\mathfrak c}$ is annihilated by the differentials of the
holonomies, $\xi(x)$ and $\nu(x)$ do not depend on $\alpha$, and
$\xi(x_0)=\nu(x_0)=0$. It is straightforward to see that
\[
 \dot{\mathfrak c}=\bigl(-d_A\xi,\,-d\nu,\,(\xi+\nu)\phi,\,\xi\psi,\,0,\,0\bigr),
\]
which is the infinitesimal action of $(\xi,\nu)\in\operatorname{Lie}(\cG_0)$.
\end{proof}

\begin{definition}\label{def:transport-graph}
A \emph{parallel transport graph} is a tuple
$\mathfrak G=(o;\sigma_1,\dots,\sigma_{N_\sigma};\gamma_1,\dots,\gamma_{N_\gamma})$,
where $o\in X$ is the basepoint, each $\sigma_i$ is a piecewise smooth
path ending at $o$,
and each $\gamma_j$ is a piecewise smooth loop based at $o$, such that
\[
 \{o\}\cup\bigcup_i\sigma_i([0,1])\cup\bigcup_j\gamma_j([0,1])\subset X
\]
is a finite graph with smooth embedded edges and with $o$ and the points
$\sigma_i(0)$ among its vertices. We use the same symbol $\mathfrak G$
for this subset of $X$.
\end{definition}

Let $\mathfrak G$ be a parallel transport graph with basepoint $o$. Since
$X$ is oriented and $\mathfrak G$ is one-dimensional, $TX$ is trivial
along $\mathfrak G$. Hence there are smooth vector fields
$Z_1,\dots,Z_4$ on $X$ that are linearly independent along
$\mathfrak G$. Let $\varphi_i^s$ be the time-$s$ flow of $Z_i$. Since
$Z_1(o),\dots,Z_4(o)$ are linearly independent, the map
\[
 t=(t_1,\dots,t_4)\longmapsto
 (\varphi_4^{t_4}\circ\cdots\circ\varphi_1^{t_1})(o)
\]
is a diffeomorphism from a neighborhood of $0\in\R^4$ onto a ball
$D_{\mathfrak G}$ around $o$. Let $y\mapsto t(y)$ be its inverse, and set
\[
 \Psi_y:=\varphi_4^{t_4(y)}\circ\cdots\circ\varphi_1^{t_1(y)},
 \qquad y\in D_{\mathfrak G}.
\]
Then $\{\Psi_y\}$ is a smooth family of diffeomorphisms of $X$ with
$\Psi_o=\id_X$ and $\Psi_y(o)=y$.

For $x\in\mathfrak G$, define $\Psi^x\colon D_{\mathfrak G}\to X$ by
$\Psi^x(y):=\Psi_y(x)$. Since $(d\Psi^x)_o(Z_i(o))=Z_i(x)$ and
$\mathfrak G$ is compact, after shrinking $D_{\mathfrak G}$, we have
\begin{equation}\label{eq:transport-jacobian}
 \bigl|\det(d\Psi^x)_y\bigr|\ge c_{\mathfrak G}>0,
 \qquad y\in D_{\mathfrak G},\quad x\in\mathfrak G,
\end{equation}
where the determinant is taken with respect to the Riemannian volume
form. In particular, each $\Psi^x$ is a local diffeomorphism on
$D_{\mathfrak G}$.

For $y\in D_{\mathfrak G}$, the loops $\Psi_y\circ\gamma_j$ are based at
$y$, and the paths $\Psi_y\circ\sigma_i$ end at $y$. For a continuous
extended configuration $\hat{\mathfrak c}$, define
\[
 \begin{aligned}
 \mathbf h_y(\hat{\mathfrak c}):=\Bigl(
 &\bigl(\operatorname{Hol}_{\Psi_y\circ\gamma_j}(A),
         \operatorname{Hol}_{\Psi_y\circ\gamma_j}(a)\bigr)_{j=1}^{N_\gamma},\\
 &\bigl(\mathbb T_{\Psi_y\circ\sigma_i}^{A,a}\phi(\Psi_y(\sigma_i(0))),
         \mathbb T_{\Psi_y\circ\sigma_i}^{A,b}\psi(\Psi_y(\sigma_i(0)))\bigr)_{i=1}^{N_\sigma},
   \zeta,\vartheta\Bigr).
 \end{aligned}
\]
Fix smooth unitary frames of $S^+$, $E$, $L$ and $B$ over
$D_{\mathfrak G}$, extending the frames at $x_0$ if
$x_0\in D_{\mathfrak G}$. 

In these frames, $\mathbf h_y(\hat{\mathfrak c})$ is a point of
\[
 \mathbb V_{\mathfrak G}
 :=\bigl(\operatorname{End}(\C^2)\oplus\C\bigr)^{N_\gamma}
 \oplus(\C^4\oplus\C^4)^{N_\sigma}\oplus\C\oplus\R^k,
\]
and the fiber $F_y$ of $F=L\otimes\C_{\pm1}$ or of a bundle $F$ in
\eqref{eq:field-target} is a fixed vector space. The group
$H=\SU(2)\times\U(1)\times S^1$ acts on $\mathbb V_{\mathfrak G}$ and on
$F_y$ as the values at $y$ of gauge transformations, together with $S^1$,
act on the corresponding fibers. Since parallel transport is equivariant
under gauge transformations at its endpoints, for a $C^1$ gauge
transformation $(g,u)$ and $e^{i\theta}\in S^1$, we have
\begin{equation}\label{eq:data-equivariance}
 \mathbf h_y\bigl((g,u,e^{i\theta})\cdot\hat{\mathfrak c}\bigr)
 =\bigl(g(y),u(y),e^{i\theta}\bigr)\cdot\mathbf h_y(\hat{\mathfrak c}),
\end{equation}
where $g(y)$ and $u(y)$ are written in the frames at $y$.

\begin{definition}\label{def:basic}
Let $\mathfrak G$ be a parallel transport graph, let
$\mathfrak w\in C_c^\infty(D_{\mathfrak G})$, and let
$\mathfrak f(y,\mathbf h)$ be a smooth map of $y\in D_{\mathfrak G}$ and
$\mathbf h\in\mathbb V_{\mathfrak G}$ that is $H$-equivariant in
$\mathbf h$. A \emph{basic perturbation term} is a map
$\hat{\mathfrak c}\mapsto\mathfrak q(\hat{\mathfrak c})\in
\mathcal Y_{E,\mathrm{ext}}^p$ with one nonzero component, of one of the
following forms.
\begin{enumerate}
\item A field component whose value at $y\in D_{\mathfrak G}$ is
$\mathfrak w(y)\,\mathfrak f\bigl(y,\mathbf h_y(\hat{\mathfrak c})\bigr)$
and which vanishes outside $D_{\mathfrak G}$, where
$\mathfrak f(y,\cdot)$ takes values in the fiber at $y$ of the
corresponding bundle in \eqref{eq:field-target}.
\item A component in one summand $L_{x_0}\otimes\C_{\pm1}$ of
$\mathcal X_E$, given by
\begin{equation}\label{eq:cutdown-perturbation}
 \int_{D_{\mathfrak G}}\mathfrak w(y)\,
 \mathbb T^L_{y\to x_0}(\hat{\mathfrak c})\,
 \mathfrak f\bigl(y,\mathbf h_y(\hat{\mathfrak c})\bigr)\,dy,
\end{equation}
where $\mathfrak f(y,\cdot)$ takes values in $L_y\otimes\C_{\pm1}$ and
$\mathbb T^L_{y\to x_0}(\hat{\mathfrak c})\colon L_y\to L_{x_0}$ is the
parallel transport of $a$ along a fixed smooth family of paths from $y$
to $x_0$. We write
$\mathbb T^L_{x_0\to y}:=(\mathbb T^L_{y\to x_0})^{-1}$.
\item A component in $V=\C$ or $V=\R^k$, given by
\begin{equation}\label{eq:auxiliary-perturbation}
 \int_{D_{\mathfrak G}}\mathfrak w(y)\,
 \mathfrak f\bigl(y,\mathbf h_y(\hat{\mathfrak c})\bigr)\,dy,
\end{equation}
where $\mathfrak f$ takes values in $V$.
\end{enumerate}
\end{definition}

\begin{definition}\label{def:transport}
Let $\mathfrak q$ be a finite sum of basic perturbation terms, which may
use different parallel transport graphs. Let
$\mathfrak m_1,\mathfrak m_2\colon[0,\infty)\to[0,1]$ be smooth functions,
and set
\begin{equation}\label{eq:transport-cutoff}
 \mathfrak m(\hat{\mathfrak c}):=
 \mathfrak m_1(\|\phi\|_2^2)\,\mathfrak m_2(\|\psi\|_2^2).
\end{equation}
For each fiber $V$ of the bundles in \eqref{eq:field-target}, and for
$V=\mathcal X_E$ and $V=\C\oplus\R^k$, let
\[
 \mathfrak r_V\colon V\to V,\qquad
 \mathfrak r_V(v)=r_V(|v|^2)\,v,\qquad
 \sup_V\sup_{v\in V}|\mathfrak r_V(v)|<\infty,
\]
be a smooth radial map, where, for the field fibers, $r_V$ is a smooth
function of the base point and of its argument. Let $\mathfrak r$ act on
$\mathcal Y_{E,\mathrm{ext}}^p$ by $\mathfrak r_V$ on each of these fibers
and spaces, which are the six blocks in
\eqref{eq:perturbation-uniform-norm}. A \emph{transport perturbation} is a
finite real linear combination of maps of the form
\begin{equation}\label{eq:transport-perturbation}
 \hat{\mathfrak c}\longmapsto\mathfrak r\bigl(
 \mathfrak m(\hat{\mathfrak c})\,\mathfrak q(\hat{\mathfrak c})\bigr).
\end{equation}
We denote by $\mathcal P$ the real vector space of transport
perturbations. The data in this definition do not depend on the bundle
$E$, so $\mathfrak p\in\mathcal P$ defines a map
$\mathcal C^0_{\mathrm{ext}}(E)\to\mathcal Y_{E,\mathrm{ext}}^p$ on every
$\SU(2)$ bundle $E$, which we again denote by $\mathfrak p$.
\end{definition}

\subsection{Smoothness and regularity}\label{sec:app-transport-smooth}
Fix $E$ and smooth reference connections $A_{\mathrm{ref}}$ on $E$ and
$a_{\mathrm{ref}}$ on $L$. For
$\hat{\mathfrak c}=(A,a,\phi,\psi,\zeta,\vartheta)\in
\mathcal C^0_{\mathrm{ext}}(E)$, we define the norm
\[
 \|\hat{\mathfrak c}\|_0:=\|A-A_{\mathrm{ref}}\|_\infty
 +\|a-a_{\mathrm{ref}}\|_\infty+\|\phi\|_\infty+\|\psi\|_\infty
 +|\zeta|+|\vartheta|.
\]

We need the following Lemma for the parallel transport graph.
\begin{lemma}\label{lem:data-smooth}
Let $\mathfrak G$ be a parallel transport graph.
\begin{enumerate}
\item The map $\hat{\mathfrak c}\mapsto\mathbf h_y(\hat{\mathfrak c})$ from
$\mathcal C^0_{\mathrm{ext}}(E)$ to $\mathbb V_{\mathfrak G}$ is smooth. Moreover, for every $R>0$, every derivatives of the map are bounded on $\{\|\hat{\mathfrak c}\|_0\le R\}$, uniformly in $y\in D_{\mathfrak G}$.
\item Let $m\ge1$, and let $\mathfrak w\in C^\infty_c(D_{\mathfrak G})$ be
such that every $\Psi^x$, $x\in\mathfrak G$, is injective on
$\operatorname{supp}\mathfrak w$. If $\hat{\mathfrak c}$ is of class
$W^{m,p}$, then $y\mapsto\mathfrak w(y)\mathbf h_y(\hat{\mathfrak c})$ is
of class $W^{m,p}$. If $\hat{\mathfrak c}$ is smooth, then
$y\mapsto\mathfrak w(y)\,d\mathbf h_y(\hat{\mathfrak c})[\dot{\mathfrak c}]$
is of class $W^{m,p}$ for every variation $\dot{\mathfrak c}$ of class
$W^{m,p}$.
\end{enumerate}
\end{lemma}
\begin{proof}
Let $\gamma$ be a path or loop of $\mathfrak G$, and put
$\gamma_y:=\Psi_y\circ\gamma$. Let $U_y^A(t,t')$ be the parallel transport
of $A$ along $\gamma_y$ from $t'$ to $t$. We have
\[
 dU_y^A(1,0)[\alpha]
 =-\int_0^1U_y^A(1,t)\,\alpha\bigl(\dot\gamma_y(t)\bigr)\,U_y^A(t,0)\,dt.
\]
Taking more derivatives inductively, we obtain
\[
 \bigl|d^kU_y^A(1,0)[\alpha_1,\dots,\alpha_k]\bigr|
 \le\operatorname{length}(\gamma_y)^k\,
 \|\alpha_1\|_\infty\cdots\|\alpha_k\|_\infty,
\]
which proves (i).

For (ii), a derivative of $\mathbf h_y(\hat{\mathfrak c})$ in $y$ of order
at most $m$ is a sum of iterated integrals over $t$ of transports and of
derivatives of order at most $m$ of $A$, $a$, $\phi$ and $\psi$ at the
points $\gamma_y(t)=\Psi^{\gamma(t)}(y)$. Since every $\Psi^x$ is
injective on $\operatorname{supp}\mathfrak w$, by the change of variables
formula and \eqref{eq:transport-jacobian}, we have
\[
 \int_{\operatorname{supp}\mathfrak w}\bigl|v(\Psi^x(y))\bigr|^p\,dy
 \le c_{\mathfrak G}^{-1}\|v\|_{L^p(X)}^p,
 \qquad v\in L^p(X),\quad x\in\mathfrak G.
\]
Using this estimate and the multiplication theorem for $W^{m,p}$ with
$p>4$, we conclude that $y\mapsto\mathfrak w(y)\mathbf h_y(\hat{\mathfrak c})$
is of class $W^{m,p}$. The statement for $d\mathbf h_y$ follows in the
same way.
\end{proof}

\begin{proof}[Proof of Proposition~\ref{prop:transport}]
By Definition~\ref{def:transport}, $\mathcal P$ is a real vector space,
and the data defining $\mathfrak p\in\mathcal P$ do not depend on the
bundle $E$. Since the radial maps are bounded,
$\|\mathfrak p\|_\infty<\infty$. By the construction, every transport
perturbation is equivariant. 

By Lemma~\ref{lem:data-smooth}, $\mathfrak p$ is smooth and Lipschitz on
$\|\cdot\|_0$-bounded sets, jointly in $(\hat{\mathfrak c},s)$ for a
smooth family $\{\mathfrak p_s\}_{s\in S}$. In particular, its
restriction to every $\mathcal K$ is a continuous perturbation on
$\mathcal K$. Since $p>4$, the inclusion $W^{1,p}\hookrightarrow C^0$ is
compact, so the differential of $\mathfrak p$ on a local $W^{1,p}$
Coulomb slice is compact. This proves \textup{(\ref{item:transport-space})}
and \textup{(\ref{item:transport-smooth})}.

For \textup{(\ref{item:transport-regularity})} and \textup{(\ref{item:transport-bootstrap})}, it suffices to consider a map $\mathfrak r(\mathfrak m\,\mathfrak q)$ as in \eqref{eq:transport-perturbation}. Since $\mathfrak m(\hat{\mathfrak c})$ is a number and $\mathfrak r$ acts by smooth maps on the fibers, it suffices to consider the field component of a basic term,
\[
 \mathfrak q(\hat{\mathfrak c})(y)=\mathfrak w(y)\,\mathfrak f\bigl(y,\mathbf h_y(\hat{\mathfrak c})\bigr),\qquad y\in D_{\mathfrak G}.
\]
Writing $\mathfrak w$ as a finite sum of functions with small supports, we may assume that every $\Psi^x$, $x\in\mathfrak G$, is injective on $\operatorname{supp}\mathfrak w$, as required in Lemma~\ref{lem:data-smooth}~\textup{(ii)}.

Let $\hat{\mathfrak c}$ be smooth. Then $y\mapsto\mathbf h_y(\hat{\mathfrak c})$ is smooth, so $\mathfrak q(\hat{\mathfrak c})$ is smooth. For a variation $\dot{\hat{\mathfrak c}}$ of class $W^{m,p}$, we have
\[
 d\mathfrak q(\hat{\mathfrak c})[\dot{\hat{\mathfrak c}}](y)
 =\mathfrak w(y)\,d_{\mathbf h}\mathfrak f\bigl(y,\mathbf h_y(\hat{\mathfrak c})\bigr)\,
 d\mathbf h_y(\hat{\mathfrak c})[\dot{\hat{\mathfrak c}}].
\]
By Lemma~\ref{lem:data-smooth}~\textup{(ii)}, this is of class $W^{m,p}$. This proves \textup{(\ref{item:transport-regularity})}.

For \textup{(\ref{item:transport-bootstrap})}, let $\hat{\mathfrak c}$ be a $W^{1,p}$ solution of \eqref{eq:perturbed}. After a gauge transformation, we may assume that $\hat{\mathfrak c}$ is in Coulomb gauge relative to a smooth configuration. Suppose that $\hat{\mathfrak c}$ is of class $W^{m,p}$. By Lemma~\ref{lem:data-smooth}~\textup{(ii)}, $y\mapsto\mathfrak w(y)\mathbf h_y(\hat{\mathfrak c})$ is of class $W^{m,p}$. Since $W^{m,p}$ is an algebra for $p>4$, $\mathfrak p^{\mathrm{field}}(\hat{\mathfrak c})$ is of class $W^{m,p}$. By elliptic regularity for \eqref{eq:perturbed} in Coulomb gauge, $\hat{\mathfrak c}$ is of class $W^{m+1,p}$. By induction on $m$, $\hat{\mathfrak c}$ is smooth. This proves \textup{(\ref{item:transport-bootstrap})}.
\end{proof}

\subsection{Uniform approximation}\label{sec:app-transport-approx}
Let $\mathcal K$ and $\mathfrak p_{\mathcal K}$ be as in
Proposition~\ref{prop:transport-existence}~\textup{(\ref{item:transport-approx})}. Let $F$ be one of the
bundles in \eqref{eq:field-target}, $L\otimes\C_{\pm1}$, $\C$ or $\R$, and
let $\mathfrak b$ be a continuous $\cG^1\times S^1$-equivariant map from
$\widetilde\pi^{-1}(\mathcal K)$ to the continuous sections of $F$ over an open set
$X'\subset X$.

\begin{lemma}\label{lem:local-approx}
Let $o\in X'$ and $\delta_0>0$. Then there are a parallel transport graph
$\mathfrak G$ with basepoint $o$ and a map $\mathfrak f$ as in
Definition~\ref{def:basic} with values in $F$ such that, after shrinking
$D_{\mathfrak G}$,
\[
 \bigl|\mathfrak f\bigl(y,\mathbf h_y(\hat{\mathfrak c})\bigr)
 -\mathfrak b(\hat{\mathfrak c})(y)\bigr|<\delta_0,
 \qquad \hat{\mathfrak c}\in \widetilde\pi^{-1}(\mathcal K),\quad y\in D_{\mathfrak G}.
\]
\end{lemma}
\begin{proof}
Let $\cG^1_o\subset\cG^1$ be the subgroup of gauge transformations equal
to the identity at $o$, and let $\mathcal K_o$ be the image of
$\widetilde\pi^{-1}(\mathcal K)$ in $\bigsqcup_j\mathcal C^0_{\mathrm{ext}}(E_j)/\cG^1_o$.
Since $\mathcal K$ is the image of a compact set and the values at $o$ of
gauge transformations lie in $\SU(2)\times\U(1)$, the set $\mathcal K_o$
is compact. Since $\mathcal K$ is $H$-invariant, $\mathcal K_o$ is
preserved by $\cG^1\times S^1$.

Fix unitary frames of $S^+$, $E$, $L$ and $B$ at $o$. They identify
$F_o$ with a vector space $F_0$, and $(\cG^1/\cG^1_o)\times S^1$ with $H$.
Since $\mathfrak b$ is equivariant and $\cG^1_o$ acts trivially on $F_o$,
the map
\[
 \overline P\colon\mathcal K_o\longrightarrow F_0,\qquad
 \overline P\bigl([\hat{\mathfrak c}]_o\bigr):=
 \mathfrak b(\hat{\mathfrak c})(o),
\]
is well defined, continuous and $H$-equivariant.

By Lemma~\ref{lem:separate}, the parallel-transport data based at $o$
separate the points of $\mathcal K_o$. Hence there are a parallel
transport graph $\mathfrak G$ with basepoint $o$ and a polynomial $P$ on
$\mathbb V_{\mathfrak G}$ such that
\[
 |P(\mathbf h_o)-\overline P|<\delta_0\qquad\text{on }\mathcal K_o.
\]

Let $dh$ be the Haar probability measure on $H$, and define the
$H$-equivariant polynomial
\[
 P_H(v):=\int_Hh^{-1}P(hv)\,dh,\qquad v\in\mathbb V_{\mathfrak G}.
\]
Since $\mathbf h_o$ and $\overline P$ are $H$-equivariant, $H$ acts
isometrically on $F_0$ and $\mathcal K_o$ is $H$-invariant, we also have
$|P_H(\mathbf h_o)-\overline P|<\delta_0$ on $\mathcal K_o$.

We choose the frames over $D_{\mathfrak G}$ in Section~\ref{sec:transport}
to extend the frames at $o$. Let $\iota_y\colon F_y\to F_0$ be the
resulting isometries, and set $\mathfrak f(y,v):=\iota_y^{-1}P_H(v)$. The
function
$\bigl|\mathfrak f\bigl(y,\mathbf h_y(\hat{\mathfrak c})\bigr)
-\mathfrak b(\hat{\mathfrak c})(y)\bigr|$
is gauge invariant and continuous on
$\widetilde\pi^{-1}(\mathcal K)\times D_{\mathfrak G}$, and it is less than $\delta_0$
at $y=o$. Since $\mathcal K_o$ is compact, it is less than $\delta_0$ for
$y$ in a smaller ball.
\end{proof}

\begin{proof}[Proof of Proposition~\ref{prop:transport-existence}~\textup{(\ref{item:transport-approx})}]
Put $M_0:=\|\mathfrak p_{\mathcal K}\|_{\mathcal K,\infty}$, and fix
$\delta_0>0$ with $2\delta_0<\delta$ and $M_0+\delta_0<M$. Let
$\mathfrak b$ be a component of $\mathfrak p_{\mathcal K}^{\mathrm{field}}$.
By Lemma~\ref{lem:local-approx} and the compactness of $X$, there are
finitely many balls $D_{\mathfrak G_\alpha}$ covering $X$, with maps
$\mathfrak f_\alpha$ as in Lemma~\ref{lem:local-approx}. For a
subordinate partition of unity $\{\mathfrak w_\alpha\}$, the basic terms
$\mathfrak w_\alpha\mathfrak f_\alpha$ satisfy
\[
 \Bigl|\sum_\alpha\mathfrak w_\alpha(y)\,
 \mathfrak f_\alpha\bigl(y,\mathbf h^\alpha_y(\hat{\mathfrak c})\bigr)
 -\mathfrak b(\hat{\mathfrak c})(y)\Bigr|<\delta_0,
 \qquad y\in X,
\]
where $\mathbf h^\alpha_y$ is the tuple of $\mathfrak G_\alpha$.

For a component of $\mathfrak p_{\mathcal K}^{\mathrm{cut}}$, we apply
Lemma~\ref{lem:local-approx} with $o=x_0$ to the section
$\mathfrak b(\hat{\mathfrak c})(y):=\mathbb T^L_{x_0\to y}(\hat{\mathfrak c})\,
\mathfrak p_{\mathcal K}^{\mathrm{cut}}(\hat{\mathfrak c})$
of $L\otimes\C_{\pm1}$, and integrate as in
\eqref{eq:cutdown-perturbation} against a weight $\mathfrak w\ge0$ with
$\int\mathfrak w=1$. Since $\mathbb T^L_{y\to x_0}$ is unitary, the error
is less than $\delta_0$. The components of
$\mathfrak p_{\mathcal K}^{\mathrm{aux}}$ are approximated in the same way
using \eqref{eq:auxiliary-perturbation}. Let $\mathfrak q$ be the sum of
all these basic terms. Then
$\|\mathfrak q-\mathfrak p_{\mathcal K}\|_{\mathcal K,\infty}<\delta_0$.

Since $\mathfrak p_{\mathcal K}$ vanishes on a neighborhood of
$\mathcal K\cap(\mathcal R_\phi\cup\mathcal R_\psi)$ and $\mathcal K$ is
compact, there is $\delta_1>0$ such that
$\|\mathfrak p_{\mathcal K}(\hat{\mathfrak c})\|_\infty<\delta_0$ on
$\mathcal K$ whenever $\min\{\|\phi\|_2^2,\|\psi\|_2^2\}<2\delta_1$. Choose
$\mathfrak m_1,\mathfrak m_2$ equal to zero on $[0,\delta_1]$ and to one
on $[2\delta_1,\infty)$. Then $1-\mathfrak m(\hat{\mathfrak c})\ne0$ only
if $\|\mathfrak p_{\mathcal K}(\hat{\mathfrak c})\|_\infty<\delta_0$.
Writing
$\mathfrak m\mathfrak q-\mathfrak p_{\mathcal K}
=\mathfrak m(\mathfrak q-\mathfrak p_{\mathcal K})
-(1-\mathfrak m)\mathfrak p_{\mathcal K}$, we obtain
\[
 \|\mathfrak m\mathfrak q-\mathfrak p_{\mathcal K}\|_{\mathcal K,\infty}
 <2\delta_0,\qquad
 \|\mathfrak m\mathfrak q\|_{\mathcal K,\infty}\le M_0+\delta_0.
\]
Choose each $\mathfrak r_V$ with $\mathfrak r_V(v)=v$ for
$|v|\le M_0+\delta_0$ and $|\mathfrak r_V|\le M$, and set
$\mathfrak p':=\mathfrak r(\mathfrak m\mathfrak q)\in\mathcal P$. Then
\[
 \|\mathfrak p'\|_\infty\le M,\qquad
 \|\mathfrak p'-\mathfrak p_{\mathcal K}\|_{\mathcal K,\infty}<2\delta_0<\delta.
\]
Since $\mathfrak m=0$ on
$\{\min(\|\phi\|_2^2,\|\psi\|_2^2)\le\delta_1\}$, the perturbation
$\mathfrak p'$ vanishes on this set, which is a neighborhood of
$\mathcal R_\phi\cup\mathcal R_\psi$ in $\mathcal C^0_{\mathrm{ext}}(E)$ for
every $E$.
\end{proof}

\subsection{Values and first derivatives}\label{sec:app-transport-values}
Let $\hat{\mathfrak c}$ be a smooth extended configuration outside
$\mathcal R_\phi\cup\mathcal R_\psi$, and let $K\subset H$ be the
stabilizer of $[\hat{\mathfrak c}]_{x_0}$. Let $\mathcal U$ be a
finite-dimensional $K$-invariant space of smooth variations at
$\hat{\mathfrak c}$ with
$\mathcal U\cap T_{\hat{\mathfrak c}}\bigl((\cG\times S^1)\cdot\hat{\mathfrak c}\bigr)=0$,
and let
$F$ be one of the bundles in \eqref{eq:field-target},
$L\otimes\C_{\pm1}$, $\C$ or $\R$.

\begin{lemma}\label{lem:local-jet}
Let $o\in X$. Every parallel transport graph with basepoint $o$ is
contained in a parallel transport graph $\mathfrak G$ with basepoint $o$
for which, after shrinking $D_{\mathfrak G}$, the following hold.
\begin{enumerate}
\item For every smooth $K$-invariant section $\mathfrak b$ of $F$, there
is a map $\mathfrak f$ as in Definition~\ref{def:basic} with values in
$F$ such that
\[
 \mathfrak f\bigl(y,\mathbf h_y(\hat{\mathfrak c})\bigr)=\mathfrak b(y),
 \qquad y\in D_{\mathfrak G}.
\]
\item For every smooth family of $K$-equivariant linear maps
$\mathfrak l_y\colon\mathcal U\to F_y$, there is a map $\mathfrak f$ as in
Definition~\ref{def:basic} with values in $F$ such that, for
$y\in D_{\mathfrak G}$,
\[
 \mathfrak f\bigl(y,\mathbf h_y(\hat{\mathfrak c})\bigr)=0,\qquad
 d\bigl[\mathfrak f\bigl(y,\mathbf h_y(\cdot)\bigr)\bigr]_{\hat{\mathfrak c}}(v)
 =\mathfrak l_y(v),\quad v\in\mathcal U.
\]
\end{enumerate}
In both cases, $\mathfrak f(y,\cdot)$ can be chosen to vanish outside any
given $H$-invariant neighborhood of $H\cdot\mathbf h_y(\hat{\mathfrak c})$.
\end{lemma}
\begin{proof}
For a finite tuple $\mathbf h$ of parallel-transport data based at $o$, with values in a vector space $\mathbb V_{\mathbf h}$, define
\[
 \varpi_{\mathbf h}\colon\mathcal U\oplus\operatorname{Lie}(H)
 \longrightarrow\mathbb V_{\mathbf h},\qquad
 (v,\eta)\longmapsto d\mathbf h(v)-\eta\cdot\mathbf h(\hat{\mathfrak c}).
\]
Since $K$ fixes $\mathbf h(\hat{\mathfrak c})$, we have $0\oplus\operatorname{Lie}(K)\subset\ker\varpi_{\mathbf h}$. We first find a finite tuple $\mathbf h$ with
\begin{equation}\label{eq:good-tuple}
 \ker\varpi_{\mathbf h}=0\oplus\operatorname{Lie}(K),\qquad
 \operatorname{Stab}_H\bigl(\mathbf h(\hat{\mathfrak c})\bigr)=K.
\end{equation}
Both conditions are preserved when we add parallel-transport data to $\mathbf h$. Hence it suffices to find a tuple for each condition separately.

Let $(v,\eta)\in\ker\varpi_{\mathbf h}$ for every $\mathbf h$, and let $\tilde\eta$ be a lift of $\eta$ to the Lie algebra of $\cG\times S^1$. By \eqref{eq:data-equivariance}, we have $d\mathbf h(\tilde\eta\cdot\hat{\mathfrak c})=\eta\cdot\mathbf h(\hat{\mathfrak c})$. Hence
\[
 d\mathbf h\bigl(v-\tilde\eta\cdot\hat{\mathfrak c}\bigr)=0\qquad\text{for every }\mathbf h.
\]
By Lemma~\ref{lem:separate}~\textup{(ii)}, $v-\tilde\eta\cdot\hat{\mathfrak c}$ is tangent to the $\cG_0$-orbit of $\hat{\mathfrak c}$. Hence $v$ is tangent to the $\cG\times S^1$-orbit of $\hat{\mathfrak c}$, so $v=0$. Then $\exp(t\eta)$ fixes all parallel-transport data of $\hat{\mathfrak c}$, and by Lemma~\ref{lem:separate}~\textup{(i)}, $\eta\in\operatorname{Lie}(K)$. Since $\mathcal U\oplus\operatorname{Lie}(H)$ is finite-dimensional, the first condition in \eqref{eq:good-tuple} holds for some finite tuple.

By Lemma~\ref{lem:separate}~\textup{(i)}, the elements of $H$ fixing all parallel-transport data of $\hat{\mathfrak c}$ form the group $K$. Since a descending chain of closed subgroups of the compact Lie group $H$ stabilizes, the second condition in \eqref{eq:good-tuple} holds for some finite tuple.

The conditions \eqref{eq:good-tuple} are also preserved under $C^1$-small perturbations of the paths and loops. Indeed, the first condition says that $\varpi_{\mathbf h}$ has maximal rank, which is an open condition. For the second, the stabilizer of the perturbed data contains $K$, and by the slice theorem it is contained in a conjugate of $K$. Hence it equals $K$. By general position, every parallel transport graph with basepoint $o$ is therefore contained in a parallel transport graph $\mathfrak G$ with basepoint $o$ whose data $\mathbf h_o$ satisfy \eqref{eq:good-tuple}.

Put $\mathbf a_y:=\mathbf h_y(\hat{\mathfrak c})$. We choose the frames over
$D_{\mathfrak G}$ in Section~\ref{sec:transport} by parallel transport
with respect to $\hat{\mathfrak c}$ along a fixed smooth family of paths
from $x_0$. An element of the stabilizer of $\hat{\mathfrak c}$ is
parallel with respect to $\hat{\mathfrak c}$, so in these frames its value
at $y$ equals its value at $x_0$. Hence, by
\eqref{eq:data-equivariance}, $K$ fixes $\mathbf a_y$ for every $y$. By
the slice theorem, the stabilizer of $\mathbf a_y$ is contained in a
conjugate of $K$ for $y$ near $o$. Hence it equals $K$, and the orbits
$H\cdot\mathbf a_y$ have constant orbit type. Choose an $H$-invariant
metric on $\mathbb V_{\mathfrak G}$, let $\mathbb N_y$ be the normal space
to $H\cdot\mathbf a_y$ at $\mathbf a_y$, and let
$\pi_y\colon\mathbb V_{\mathfrak G}\to\mathbb N_y$ be the orthogonal
projection. If $v\in\mathcal U$ satisfies $\pi_o\,d\mathbf h_o(v)=0$, then
$d\mathbf h_o(v)=\eta\cdot\mathbf a_o$ for some $\eta\in\operatorname{Lie}(H)$,
so $(v,\eta)\in\ker\varpi_{\mathbf h_o}$ and $v=0$. Hence the map
$\jmath_y:=\pi_y\,d\mathbf h_y|_{\mathcal U}\colon\mathcal U\to\mathbb N_y$
is injective for $y$ near $o$, and its left inverse
$\jmath_y^\dagger:=(\jmath_y^*\jmath_y)^{-1}\jmath_y^*$ is $K$-equivariant
and depends smoothly on $y$.

After shrinking $D_{\mathfrak G}$, there is $\delta_{\mathfrak G}>0$ such
that, for every $y\in D_{\mathfrak G}$, the map
\[
 H\times_K\{\mathbf n\in\mathbb N_y:|\mathbf n|<\delta_{\mathfrak G}\}
 \longrightarrow\mathbb V_{\mathfrak G},\qquad
 [\mathbf g,\mathbf n]\longmapsto\mathbf g(\mathbf a_y+\mathbf n),
\]
is a diffeomorphism onto a neighborhood of $H\cdot\mathbf a_y$, and
$\delta_{\mathfrak G}$ can be chosen arbitrarily small. Let
$\chi\colon[0,\infty)\to[0,1]$ be a smooth function equal to one near
zero and supported in $[0,\delta_{\mathfrak G})$. On this neighborhood,
define
\[
 \mathfrak f\bigl(y,\mathbf g(\mathbf a_y+\mathbf n)\bigr)
 :=\mathbf g\Bigl(\chi(|\mathbf n|)\bigl(\mathfrak b(y)
 +\mathfrak l_y(\jmath_y^\dagger\mathbf n)\bigr)\Bigr),
\]
and extend $\mathfrak f$ by zero. Since $\mathfrak b(y)$ is $K$-invariant
and $\mathfrak l_y$ and $\jmath_y^\dagger$ are $K$-equivariant, it is
straightforward to check that $\mathfrak f$ is well defined, smooth and
$H$-equivariant.

With $\mathfrak l_y=0$, we have $\mathfrak f(y,\mathbf a_y)=\mathfrak b(y)$,
which proves (i). With $\mathfrak b=0$, the map $\mathfrak f(y,\cdot)$
vanishes on $H\cdot\mathbf a_y$, so its differential at $\mathbf a_y$
vanishes on the orbit tangent. Since $\chi=1$ near zero and
$\jmath_y^\dagger\pi_y\,d\mathbf h_y=\id$ on $\mathcal U$, we conclude that
\[
 d\bigl[\mathfrak f\bigl(y,\mathbf h_y(\cdot)\bigr)\bigr]_{\hat{\mathfrak c}}(v)
 =\mathfrak l_y\bigl(\jmath_y^\dagger\pi_y\,d\mathbf h_y(v)\bigr)
 =\mathfrak l_y(v),\qquad v\in\mathcal U,
\]
which proves (ii).
\end{proof}

\begin{proof}[Proof of Proposition~\ref{prop:transport-existence}~\textup{(\ref{item:transport-values})} and~\textup{(\ref{item:transport-derivatives})}]
Let $\hat{\mathfrak c}_1,\dots,\hat{\mathfrak c}_N$ be given. The
perturbation is also required to vanish near finitely many other smooth
orbits, and we choose points $\hat{\mathfrak c}_{N+1},\dots,\hat{\mathfrak c}_{N'}$
on them. It suffices to construct, for each $i\le N$,
a transport perturbation $\mathfrak p'_i$ with
\[
 \mathfrak p'_i(\hat{\mathfrak c}_i)=0,\qquad
 d\mathfrak p'_{i,\hat{\mathfrak c}_i}|_{\mathcal U_i}=\mathfrak l_i,
\]
which vanishes near the orbits of $\hat{\mathfrak c}_j$ for all $j\ne i$.
Then $\mathfrak p':=\sum_{i\le N}\mathfrak p'_i$ has the required
properties.

Fix $i\le N$ and $o\in X$. By Lemma~\ref{lem:separate}, there is a parallel transport graph $\mathfrak G$ with basepoint $o$, as in Lemma~\ref{lem:local-jet} for $\hat{\mathfrak c}_i$, such that
\[
 \mathbf h_y(\hat{\mathfrak c}_j)\notin H\cdot\mathbf h_y(\hat{\mathfrak c}_i),\qquad j\ne i,\quad y\in D_{\mathfrak G}.
\]
Hence, in Lemma~\ref{lem:local-jet}, we may choose $\mathfrak f(y,\cdot)$ to vanish near $\mathbf h_y(\hat{\mathfrak c}_j)$ for $j\ne i$.

We apply Lemma~\ref{lem:local-jet}~\textup{(ii)} to each component of $\mathfrak l_i$. For the field components, we take $\mathfrak l_y(v):=\bigl(\mathfrak l_i^{\mathrm{field}}(v)\bigr)(y)$. For the cut-down components, we take
\[
 \mathfrak l_y:=\mathbb T^L_{x_0\to y}(\hat{\mathfrak c}_i)\,\mathfrak l_i^{\mathrm{cut}}
\]
in \eqref{eq:cutdown-perturbation}. Summing the resulting basic terms over finitely many basepoints $o$, we obtain a sum of basic terms with value zero and derivative $\mathfrak l_i$ on $\mathcal U_i$ at $\hat{\mathfrak c}_i$. Choosing $\mathfrak m_1,\mathfrak m_2$ equal to one near $\hat{\mathfrak c}_i$ and the radial maps equal to the identity near zero, we obtain $\mathfrak p'_i$. This proves \textup{(\ref{item:transport-derivatives})}.

For \textup{(\ref{item:transport-values})}, let $\mathcal Y_{\hat{\mathfrak c}}\subset\mathcal Y_{E,\mathrm{ext}}^p$ be the subspace fixed by the stabilizer of $\hat{\mathfrak c}$. By Lemma~\ref{lem:local-jet}~\textup{(i)} and the same construction, every $\mathfrak b\in\mathcal Y_{\hat{\mathfrak c}}$ with smooth field components is the value $\mathfrak p'(\hat{\mathfrak c})$ of some $\mathfrak p'\in\mathcal P$. Such $\mathfrak b$ are dense in $\mathcal Y_{\hat{\mathfrak c}}$. Hence $\{\pi(\mathfrak p'(\hat{\mathfrak c})):\mathfrak p'\in\mathcal P\}$ is a dense linear subspace of the finite-dimensional space $Z$, so it equals $Z$. This proves \textup{(\ref{item:transport-values})}.
\end{proof}

\subsection{Continuity under bubbling}\label{sec:transport-reg}
\begin{definition}\label{def:convergence-away}
Let $\Xi\subset X$ be finite, and let
$\hat{\mathfrak c}_\ell=(A_\ell,a_\ell,\phi_\ell,\psi_\ell,\zeta_\ell,\vartheta_\ell)$
be continuous extended configurations on $\SU(2)$ bundles $E_\ell$. Let
$\hat{\mathfrak c}_\infty=(A_\infty,a_\infty,\phi_\infty,\psi_\infty,
\zeta_\infty,\vartheta_\infty)$, where $a_\infty$ is a continuous
connection on $L$ and $(A_\infty,\phi_\infty,\psi_\infty)$ is a continuous
configuration on an $\SU(2)$ bundle over $X\setminus\Xi$. We say that
$\hat{\mathfrak c}_\ell$ \emph{converges away from $\Xi$} to
$\hat{\mathfrak c}_\infty$ if
$\sup_\ell(\|\phi_\ell\|_\infty+\|\psi_\ell\|_\infty)<\infty$ and, after
bundle identifications and gauge transformations over $X\setminus\Xi$
and gauge transformations of $L$ over $X$,
\[
 \begin{gathered}
 (A_\ell,\phi_\ell,\psi_\ell)\longrightarrow(A_\infty,\phi_\infty,\psi_\infty)
 \quad\text{in }C^0_{\mathrm{loc}}(X\setminus\Xi),\\
 a_\ell\longrightarrow a_\infty\quad\text{in }C^0(X),\qquad
 (\zeta_\ell,\vartheta_\ell)\longrightarrow(\zeta_\infty,\vartheta_\infty).
 \end{gathered}
\]
\end{definition}

\begin{lemma}\label{lem:transport-reg}
Let $\{\mathfrak p_s\}_{s\in S}$ be a smooth family of transport
perturbations, let $s_\ell\to s_\infty$ in $S$, and let
$\hat{\mathfrak c}_\ell$ converge away from a finite set $\Xi$ to
$\hat{\mathfrak c}_\infty$. Then the formulas of
Definitions~\ref{def:basic} and~\ref{def:transport} define
$\mathfrak p_{s_\infty}(\hat{\mathfrak c}_\infty)$, with field components
defined almost everywhere on $X$. Moreover, the following hold.
\begin{enumerate}
\item Under the bundle identifications over $X\setminus\Xi$, the field
components of $\mathfrak p_{s_\ell}(\hat{\mathfrak c}_\ell)$ converge to
those of $\mathfrak p_{s_\infty}(\hat{\mathfrak c}_\infty)$ in $L^r$ for
every $1\le r<\infty$, and the cut-down and auxiliary components
converge. If
$\|\mathfrak p_{s_\ell}(\hat{\mathfrak c}_\ell)\|_\infty\le C$ for every
$\ell$, then
$\|\mathfrak p_{s_\infty}(\hat{\mathfrak c}_\infty)\|_\infty\le C$.
\item If, after gauge transformations over $X\setminus\Xi$, the limit
$\hat{\mathfrak c}_\infty$ extends to a continuous extended
configuration on an $\SU(2)$ bundle over $X$, then
$\mathfrak p_{s_\infty}(\hat{\mathfrak c}_\infty)$ is the value of
$\mathfrak p_{s_\infty}$ at the extended configuration.
\end{enumerate}
\end{lemma}
\begin{proof}
We follow \cite[Lemma 10 and Proposition 11]{Kronheimer}. Let
$\mathfrak G$ be the parallel transport graph of a basic term. Since each
$\Psi^x$ is a local diffeomorphism and $\Xi$ is finite, it is
straightforward to see that the set $D'_{\mathfrak G}$ of
$y\in D_{\mathfrak G}$ with $\Psi_y(\mathfrak G)\cap\Xi=\emptyset$ has full
measure. For $y\in D'_{\mathfrak G}$, the tuple
$\mathbf h_y(\hat{\mathfrak c}_\infty)$ is defined. Hence
$\mathfrak p_{s_\infty}(\hat{\mathfrak c}_\infty)$ is defined.

For $y\in D'_{\mathfrak G}$, we have
$\mathbf h_y(\hat{\mathfrak c}_\ell)\to\mathbf h_y(\hat{\mathfrak c}_\infty)$,
and these tuples lie in a compact set $Q_{\mathfrak G}$ independent of
$\ell\le\infty$ and $y$. Moreover, $\|\phi_\ell\|_2\to\|\phi_\infty\|_2$,
$\|\psi_\ell\|_2\to\|\psi_\infty\|_2$, and the transports
$\mathbb T^L_{y\to x_0}$ converge. By the dominated convergence theorem,
$\mathfrak p_{s_\infty}(\hat{\mathfrak c}_\ell)$ converges to
$\mathfrak p_{s_\infty}(\hat{\mathfrak c}_\infty)$, in $L^r$ in the field
components. Since the family $\{\mathfrak p_s\}$ depends smoothly on $s$,
uniformly on $Q_{\mathfrak G}$, we also have
$\|\mathfrak p_{s_\ell}(\hat{\mathfrak c}_\ell)
-\mathfrak p_{s_\infty}(\hat{\mathfrak c}_\ell)\|_\infty\to0$. This proves
the convergence in \textup{(i)}. The bound persists in the limit, since a
subsequence of the field components converges almost everywhere.

For \textup{(ii)}, let $\hat{\mathfrak c}$ be the continuous extension of
$\hat{\mathfrak c}_\infty$. By equivariance, we may assume that
$\hat{\mathfrak c}=\hat{\mathfrak c}_\infty$ on $X\setminus\Xi$. Then
$\hat{\mathfrak c}$ and $\hat{\mathfrak c}_\infty$ have the same tuples
$\mathbf h_y$ for $y\in D'_{\mathfrak G}$, the same transports
$\mathbb T^L_{y\to x_0}$ and the same $L^2$ norms of the spinors. Hence
$\mathfrak p_{s_\infty}(\hat{\mathfrak c})
=\mathfrak p_{s_\infty}(\hat{\mathfrak c}_\infty)$.
\end{proof}

\nocite{OT}
\makeatletter
\renewcommand{\@defaultbiblabelstyle}[1]{[#1]}
\makeatother
\bibliographystyle{amsplain}
\bibliography{references}
\end{document}